\documentclass[10pt]{amsart}

\pdfoutput=1

\usepackage[text={420pt,660pt},centering]{geometry}
\usepackage{graphicx}
\usepackage{MnSymbol}
\usepackage{mathtools}
\usepackage[colorlinks=true, pdfstartview=FitV, linkcolor=blue, citecolor=blue, urlcolor=blue,pagebackref=false]{hyperref}
\hypersetup{
    pdftitle={The convex structure of the Crisanti--Sommers formula for multi-species spin glasses},
    pdfauthor={Hong-Bin Chen, Victor Issa, and Jean-Christophe Mourrat},
    pdfkeywords={spin glasses, spherical spin glasses, multi-species models, Parisi formula, Hamilton--Jacobi equations, Crisanti--Sommers formula}
}
\usepackage{orcidlink}
\usepackage[expansion=false]{microtype}

\usepackage{bm}
\usepackage{dsfont}
\usepackage{mathrsfs}
\usepackage{xcolor}
\usepackage{tikz}
\usetikzlibrary{decorations.markings,arrows.meta}
\usepackage{float}

\newtheorem{proposition}{Proposition}
\newtheorem{theorem}[proposition]{Theorem}
\newtheorem{lemma}[proposition]{Lemma}
\newtheorem{corollary}[proposition]{Corollary}

\theoremstyle{remark}
\newtheorem{remark}[proposition]{Remark}

\newtheorem{example}[proposition]{Example}
\theoremstyle{definition}
\newtheorem{definition}[proposition]{Definition}

\numberwithin{equation}{section}
\numberwithin{proposition}{section}
\numberwithin{table}{section}

\newcommand{\N}{\mathbb{N}}

\newcommand{\R}{\mathbb{R}}

\newcommand{\E}{\mathbb{E}}
\renewcommand{\P}{\mathbb{P}}

\newcommand{\ep}{\varepsilon}
\newcommand{\eps}{\varepsilon}

\renewcommand{\le}{\leqslant}
\renewcommand{\ge}{\geqslant}
\renewcommand{\leq}{\leqslant}
\renewcommand{\geq}{\geqslant}

\renewcommand{\subset}{\subseteq}
\renewcommand{\bar}{\overline}
\renewcommand{\tilde}{\widetilde}

\renewcommand{\hat}{\widehat}

\newcommand{\Ll}{\left}
\newcommand{\Rr}{\right}
\renewcommand{\d}{\mathrm{d}}
\newcommand{\dr}{\partial}
\newcommand{\1}{\mathds{1}}

\newcommand{\mcl}{\mathcal}
\newcommand{\msf}{\mathsf}
\newcommand{\mfk}{\mathfrak}
\newcommand{\al}{\alpha}

\newcommand{\de}{\delta}
\newcommand{\si}{\sigma}

\DeclareMathOperator{\supp}{supp}

\newcommand{\la}{\left\langle}
\newcommand{\ra}{\right\rangle}

\newcommand{\D}{{D}}

\newcommand{\fR}{\mathfrak{R}}

\newcommand{\upa}{\uparrow}
\newcommand{\s}{d}
\newcommand{\sS}{[D]}
\newcommand{\spindist}{{\boldsymbol{\pi}}}

\newcommand{\scdot}{{\,\cdot\,}} \newcommand{\sq}{{\mathsf{q}}}
\renewcommand{\sp}{{\mathsf{p}}}
\newcommand{\cL}{{\mcl L}}

\begin{document}

\raggedbottom

\author[H.-B.\ Chen]{Hong-Bin Chen\,\orcidlink{0000-0001-6412-0800}}
\address[Hong-Bin Chen]{NYU-ECNU Institute of Mathematical Sciences, NYU Shanghai, China}
\email{\href{mailto:hongbin.chen@nyu.edu}{hongbin.chen@nyu.edu}}

\author[V.\ Issa]{Victor Issa\,\orcidlink{0009-0009-1304-046X}}
\address[Victor Issa]{Department of Mathematics, ENS Lyon, Lyon, France}
\email{\href{mailto:victor.issa@ens-lyon.fr}{victor.issa@ens-lyon.fr}}

\author[J.-C.\ Mourrat]{Jean-Christophe Mourrat\,\orcidlink{0000-0002-2980-725X}}
\address[Jean-Christophe Mourrat]{Department of Mathematics, ENS Lyon and CNRS, Lyon, France}
\email{\href{mailto:jean-christophe.mourrat@ens-lyon.fr}{jean-christophe.mourrat@ens-lyon.fr}}

\title[The convex structure of the Crisanti--Sommers formula]{The convex structure of the Crisanti--Sommers formula for multi-species spin glasses}

\begin{abstract}
We consider mean-field multi-species spin glasses, and mostly focus on spherical models. For such models, we observe that the Crisanti--Sommers formula is equivalent, after a simple change of variables, to the Hopf formula arising from the Hamilton--Jacobi approach. Since the latter has been recently identified as the limit free energy, this shows the validity of the Crisanti--Sommers formula for all spherical models, including those with non-convex covariance functions. For convex models, this point of view also yields a transparent proof that the Crisanti--Sommers and Parisi formulas coincide. Finally, we show that the Parisi formula (for convex models) and the Crisanti--Sommers formula (for all models) can be recast as concave optimization problems, and thereby obtain the uniqueness of the maximizer.
\end{abstract}

\maketitle

\begingroup
\hypersetup{linkcolor=black, citecolor=black}
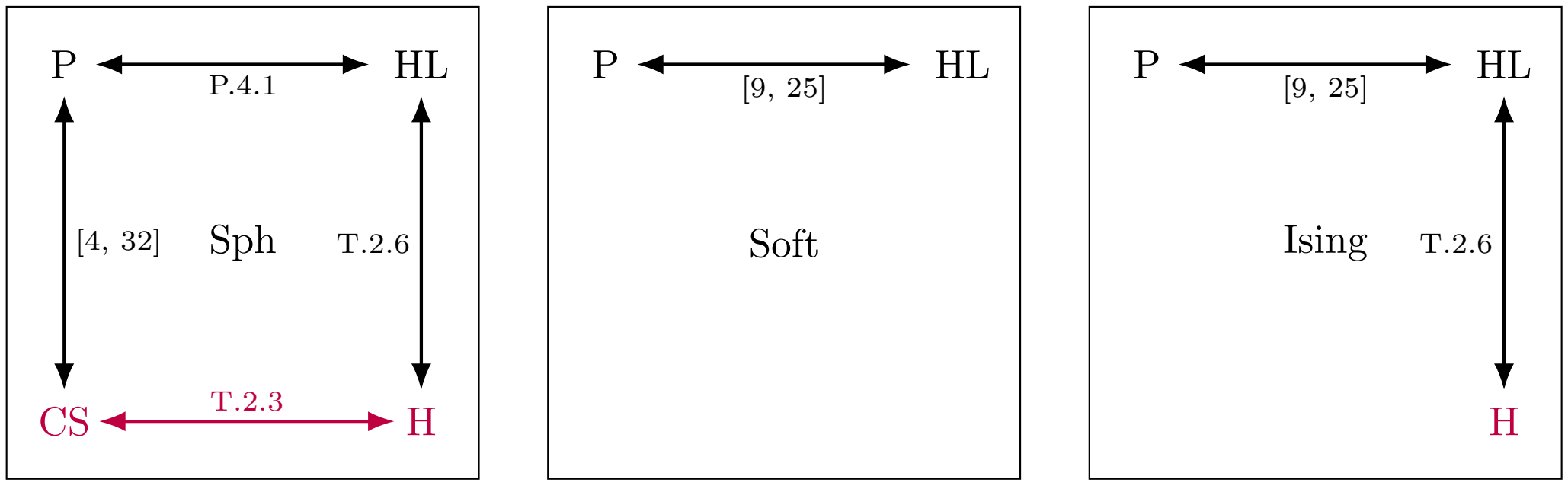
\begin{figure}[H]
\centering
\begin{tikzpicture}[
    arr/.style={<->, >=Latex, line width=.8pt},
    redarr/.style={arr, black},
    box/.style={draw, minimum width=4.1cm, minimum height=4.1cm, inner sep=0pt}
]
\begin{scope}
        \node[box] at (0,0) {};
        \node at (-1.55,1.55) {\hyperref[e.parisi]{\textcolor{black}{P}}};
        \node at (1.55,1.55) {\hyperref[e.Hopf-Lax]{\textcolor{black}{HL}}};
        \node at (-1.55,-1.55) {\hyperref[e.C-S]{\textcolor{purple}{CS}}};
        \node at (1.55,-1.55) {\hyperref[e.Hopf]{\textcolor{purple}{H}}};
        \node at (0,0) {\hyperref[e.spherical_P_N]{Sph}};
        \draw[redarr] (-1.28,1.55) -- (1.10,1.55)
            node[midway, below=-1pt, xshift=2.6pt, text=black] {\scriptsize \hyperref[p.sph-relaxed-parisi-unique]{P.\ref*{p.sph-relaxed-parisi-unique}}};
        \draw[redarr] (-1.55,1.28) -- (-1.55,-1.28)
            node[midway, right=-1pt, text=black] {\scriptsize \cite{bates2022crisanti,tal.sph}};
        \draw[redarr] (1.55,1.28) -- (1.55,-1.28)
            node[midway, left=-1pt, text=black] {\scriptsize \hyperref[t.Hopf-Lax=Hopf]{T.\ref*{t.Hopf-Lax=Hopf}}};
        \draw[arr, purple] (-1.25,-1.55) -- (1.32,-1.55)
            node[midway, above=-1pt, text=black] {\scriptsize \hyperref[t.CS=Hopf]{\textcolor{purple}{T.\ref*{t.CS=Hopf}}}};
    \end{scope}

\begin{scope}[xshift=4.7cm]
        \node[box] at (0,0) {};
        \node at (-1.55,1.55) {\hyperref[e.parisi]{\textcolor{black}{P}}};
        \node at (1.55,1.55) {\hyperref[e.Hopf-Lax]{\textcolor{black}{HL}}};
        \node at (0,0) {\hyperref[e.P_N_soft]{Soft}};
        \draw[redarr] (-1.28,1.55) -- (1.10,1.55)
            node[midway, below=-1pt, xshift=2.6pt, text=black] {\scriptsize \cite{chen2025convex,mourrat2022parisi}};
    \end{scope}

\begin{scope}[xshift=9.4cm]
        \node[box] at (0,0) {};
        \node at (-1.55,1.55) {\hyperref[e.parisi]{\textcolor{black}{P}}};
        \node at (1.55,1.55) {\hyperref[e.Hopf-Lax]{\textcolor{black}{HL}}};
        \node at (1.55,-1.55) {\hyperref[e.Hopf]{\textcolor{purple}{H}}};
        \node at (0,0) {Ising};
        \draw[redarr] (-1.28,1.55) -- (1.10,1.55)
            node[midway, below=-1pt, xshift=2.6pt, text=black] {\scriptsize \cite{chen2025convex,mourrat2022parisi}};
        \draw[redarr] (1.55,1.28) -- (1.55,-1.28)
            node[midway, left=-1pt, text=black] {\scriptsize \hyperref[t.Hopf-Lax=Hopf]{T.\ref*{t.Hopf-Lax=Hopf}}};
    \end{scope}
\end{tikzpicture}
\caption{Relations among the Parisi (P), Hopf--Lax (HL), Crisanti--Sommers (CS), and Hopf (H) formulas in the spherical (Sph), soft-spin (Soft), and centered Ising (Ising) settings. The centered Ising setting is a special case of the soft-spin setting. Each formula shown in a given setting is known to characterize the limit free energy, and the arrows indicate equivalences between the formulas. The black formulas and arrows require convexity of $\xi$, whereas the purple ones do not. The new equivalences in this paper are given in Theorem~\ref{t.Hopf-Lax=Hopf} (T.\ref*{t.Hopf-Lax=Hopf}), Theorem~\ref{t.CS=Hopf} (T.\ref*{t.CS=Hopf}), and Proposition~\ref{p.sph-relaxed-parisi-unique} (P.\ref*{p.sph-relaxed-parisi-unique}).}
\label{f.variational-diagram-models}
\end{figure}
\endgroup

\section{Introduction}

In this paper, we study the relationships between various variational formulas for the limit free energy of mean-field spin glasses with multiple species. We also establish uniqueness results for the optimizers of these formulas. Our main emphasis is on spherical models, but many of our results are also valid in the case when the reference measure is of product form. 

To set up the notation, we fix an integer $\D\ge 1$, and write $\sS=\{1,\dots,\D\}$ to denote the set of different species of spins.
For each $N\in\N$, we fix a partition $(I_{N,\s})_{\s\in\sS}$ of $\{1,\dots,N\}$, and interpret each $I_{N,\s}$ as the set of indices that belong to the $\s$-th species. For any two configurations $\si,\si' \in \R^N$ and $\s \in \sS$, we define the overlap for the $\s$-th species as
\begin{equation}  R_{N,\s}(\sigma,\sigma') = \frac 1 N \sum_{n \in I_{N,\s}} \si_n \si'_{n},
\end{equation}
and we set
\begin{equation}  R_N(\sigma,\sigma') = (R_{N,\s}(\sigma,\sigma'))_{\s \in \sS}.
\end{equation}
We fix a function $\xi : \R^D \to \R$ and a centered Gaussian field $(H_N(\sigma))_{\sigma\in \R^N}$ with covariance
\begin{align}\label{e.def H_N}
    \E\Ll[ H_N(\sigma)H_N(\sigma')\Rr] = N\xi\Ll(R_N(\sigma,\sigma')\Rr).
\end{align}
Throughout, we assume that $\xi$ has the power-series expansion
\begin{equation}
\label{e.model-covariance-expansion}
    \xi(x)=\sum_{k\ge1}\sum_{s_1,\ldots,s_k\in\sS}\Delta^2_{s_1,\ldots,s_k}\prod_{j=1}^k x_{s_j},
    \qquad \Delta^2_{s_1,\ldots,s_k}\ge0,
\end{equation}
with absolute convergence on compact subsets of $\R^D$ (in particular, $\xi(0)=0$). Since the coefficients in~\eqref{e.model-covariance-expansion} are nonnegative, each partial derivative of $\xi$ is nonnegative and nondecreasing in each coordinate on $\R_+^D$.
We emphasize that we \emph{do not} assume that the function $\xi$ is convex on $\R_+^D$ unless explicitly specified.

The definitions of the free energy and Gibbs measure of the spin glass require that we also choose a reference probability measure $P_N$ on configurations $\sigma$ of size $N$. 
We consider the following two cases.
First, for $k\ge1$, let
\begin{equation}
\label{e.surface_measure_def}
S_k:=\{u\in\R^k:|u|^2=k\},
\qquad
\boldsymbol{\mu}_k:=\text{the normalized surface measure on }S_k.
\end{equation}
Then, independently for each $\s \in\sS$, we sample $(\sigma_n)_{n\in I_{N,\s}}$ from $\boldsymbol{\mu}_{|I_{N,\s}|}$. Namely, we consider
\begin{equation*}
\label{e.spherical_P_N}
\d P_N(\sigma):=\bigotimes_{\s\in\sS}\d \boldsymbol{\mu}_{|I_{N,\s}|}\Ll((\sigma_n)_{n\in I_{N,\s}}\Rr). \tag{Sph}
\end{equation*}
The second case is as follows.
For each species $\s \in \sS$, we fix a probability measure~$\spindist_\s$ with support in $[-1,1]$ that is not a Dirac mass, and consider
\begin{equation*}\label{e.P_N_soft}
\d P_N(\sigma) = \bigotimes_{\s \in \sS} \bigotimes_{n \in I_{N,\s}} \d \spindist_\s(\si_n). \tag{Soft}
\end{equation*}
In words, when $\sigma = (\si_1,\ldots, \si_N)$ is sampled according to $P_N$, the coordinates of $\sigma$ are independent, and the law of $\si_n$ is $\spindist_\s$ if $n$ belongs to~$I_{N,\s}$. For each $\s \in \sS$, the proportion of spins that belong to the $\s$-th species is given by 
\begin{equation}
\label{e.def.lambda_Nd}
\lambda_{N,\s} = |I_{N,\s}|/N, \quad \text{ and we set }  \lambda_N=\Ll(\lambda_{N,\s}\Rr)_{\s\in\sS}.
\end{equation} 
We assume throughout that for some $\lambda_\infty = (\lambda_{\infty,\s})_{\s \in \sS} \in (0,1]^D$, we have 
\begin{equation}
\label{e.lambda_infty}
    \lim_{N\to\infty} \lambda_N =\lambda_\infty.
\end{equation}
We also fix $h=(h_\s)_{\s\in\sS}\in \R^\D$ as the parameter for the deterministic external field.
The main objects of study in this paper are representations of the limiting value, as $N \to +\infty$, of the free energy defined for every $t \geq 0$ by 
\begin{equation}
\label{e.def.FN.delta0}
   \bar F_N(t,0) := - \frac{1}{N} \E \log \int \exp \left( \sqrt{2t} H_N(\sigma) - Nt\xi \left( R_N(\sigma,\sigma)\right) +\sum_{\s\in\sS}h_\s\sum_{n\in I_{N,\s}}\sigma_n  \right)\d P_N(\sigma).
\end{equation}
The term $-Nt\xi \left( R_N(\sigma,\sigma) \right)$ is introduced as a convenience to simplify the expression of the limit.

In the case of~\eqref{e.P_N_soft}, the external field can be absorbed into the reference measure. Indeed, for each $\s \in \sS$, let $\tilde \spindist_\s$ be the probability measure proportional to $e^{h_\s \sigma} \, \d \spindist_\s(\sigma)$, which is also supported in $[-1,1]$ and is not a Dirac mass. The free energy in~\eqref{e.def.FN.delta0} is then equal to the free energy of the model with reference measures $(\tilde \spindist_\s)_{\s \in \sS}$ and no external field, minus the constant $\sum_{\s \in \sS} \lambda_{N,\s} \log \int e^{h_\s \sigma} \, \d \spindist_\s(\sigma)$; the same holds for the enriched free energy introduced below. In particular, results on~\eqref{e.P_N_soft} that are stated in the literature without an external field, such as those of~\cite{chen2025convex}, apply with an arbitrary~$h$.

We write $\R_+ := [0,+\infty)$, and denote by $\mcl Q$ the set of càdlàg increasing maps $\sq:[0,1)\to\R_+$. Here and throughout, the words ``increasing'' and ``decreasing'' are understood in the sense of non-strict inequalities. For each $p\in[1,\infty]$, we set $\mcl Q_p := \mcl Q\cap L^p([0,1);\R)$. We write $\mcl Q^D$ and $\mcl Q_p^D$ for the corresponding $D$-fold products, identified with the sets of $\R_+^D$-valued paths whose coordinates belong to $\mcl Q$ and $\mcl Q_p$, respectively. By the monotonicity of $\nabla \xi$ noted below~\eqref{e.model-covariance-expansion}, for every $\sp \in \mcl Q_\infty^D$, the path $\nabla \xi(\sp) := \nabla \xi \circ \sp$ also belongs to $\mcl Q_\infty^D$.

In order to study the limit of the free energy, it is convenient to introduce an additional term in the exponential on the right side of \eqref{e.def.FN.delta0}, which encodes an interaction between the different species vectors $(\sigma_n)_{n \in I_{N,d}}$ and external random fields with an ultrametric structure. This ultrametric structure is encoded by an element of $\mcl Q_1^D$. This yields an extension of the quantity in \eqref{e.def.FN.delta0} to $\bar F_N : \R_+ \times \mcl Q_1^D \to \R$; we refer to Appendix~\ref{s.def.enriched} for a precise definition. 

An important role is played by the quantity $\bar F_N(0,\sq)$ where the complicated interaction term $H_N(\sigma)$ is absent. For each $\sq \in \mcl Q_1^D$, we set
\begin{align*}
    \hat\psi(\sq) := \lim_{N\to\infty} \bar F_N(0,\sq);
\end{align*}
we refer to $\hat\psi$ as the cascade transform of $(P_N)_{N \ge 1}$.

Simple heuristic calculations (see e.g.\ \cite{HJbook, mourrat2025spinglasses}) suggest that $\bar F_N$ converges to the solution $f = f(t,\sq) : \R_+ \times \mcl Q_2^D \to \R$ of the Hamilton--Jacobi equation
\begin{equation}  
\label{e.hj}
\begin{cases}
\dr_t f - \int_0^1 \xi(\dr_\sq f) = 0 & \qquad \text{on } \R_+ \times \mcl Q_2^D, \\
f(0,\cdot) = \hat\psi & \qquad \text{on } \mcl Q_2^D,
\end{cases}
\end{equation}
where $\dr_\sq f$ is such that, for every $\sq, \sq' \in \mcl Q_2^D$,
\begin{equation*}  f(t,(1-\ep)\sq + \ep \sq') =  f(t,\sq) + \ep\int_0^1 \dr_\sq f(t,\sq,u) \cdot (\sq'- \sq)(u) \, \d u + o(\ep) \qquad (\ep \to 0),
\end{equation*}
and in \eqref{e.hj}, we understand that $\int_0^1 \xi(\dr_\sq f) = \int_0^1 \xi(\dr_\sq f(t,\sq,u)) \, \d u$. 

As was shown in \cite{chen2022hamilton}, there are two main situations in which the solution to \eqref{e.hj} admits a variational representation. 

$\bullet$ The first case is when the function $\xi$ is convex on $\R_+^D$. In this case, the solution to \eqref{e.hj} can be written according to the Hopf--Lax formula
\begin{equation}
\label{e.hopf-lax.0}
f(t,\sq) = \sup_{\sq' \in \sq + \mcl Q_\infty^D} \inf_{\sp \in \mcl Q_\infty^D} \Ll\{\hat\psi(\sq') + \la \sq - \sq', \sp \ra_{L^2} + t \int_0^1 \xi(\sp)\Rr\},
\end{equation}
where we write $\la \sq, \sp \ra_{L^2} = \int_0^1 \sq(u) \cdot  \sp(u) \, \d u$ for the scalar product of two paths with values in $\R^D$ (we also use this notation for real-valued paths), and $\int_0^1 \xi(\sp) = \int_0^1 \xi(\sp(u)) \, \d u$.
In the case of \eqref{e.P_N_soft}, it was observed in \cite{chen2025convex, mourrat2022parisi} that this formula is related to the classical Parisi formula by a simple change of variables, and the latter is known to be the limit free energy \cite{pan, pan.multi}. Below, we will give a number of reformulations of this expression, and confirm that the same relationship between \eqref{e.hopf-lax.0} and the Parisi formula also holds in the spherical case \eqref{e.spherical_P_N}. In the case of \eqref{e.P_N_soft}, the variational formula \eqref{e.hopf-lax.0} is known to have a unique maximizer \cite{chen2025convex}, and here we will extend this result to the spherical case.

$\bullet$ The second situation in which \eqref{e.hj} is known to admit a variational formula is when the initial condition $\hat\psi$ is convex (regardless of whether $\xi$ is convex or not). In this case, the solution to \eqref{e.hj} can be written according to the Hopf formula
\begin{equation}
\label{e.hopf.0}
f(t,\sq) = \sup_{\sp \in \mcl Q_\infty^D} \inf_{\sq' \in \mcl Q_\infty^D} \Ll\{\hat\psi(\sq') + \la \sq - \sq', \sp \ra_{L^2} + t \int_0^1 \xi(\sp)\Rr\}.
\end{equation}
In the case of \eqref{e.P_N_soft}, there exist reference measures $(\spindist_\s)_{d \in [D]}$ for which the cascade transform $\hat\psi$ is not convex, and this rules out the possibility for \eqref{e.hopf.0} to be valid. Yet, if $\spindist_d = \frac 1 2 \de_{-1} + \frac 1 2 \de_1$ and $h_d = 0$ for every $d \in [D]$ (henceforth called the centered Ising case), then this initial condition is convex \cite{chen2026ising, ho2026concavity}, and in this case, the limit free energy is indeed given by the variational formula in \eqref{e.hopf.0} \cite{chen2026ising}. In the spherical case, the initial condition $\hat \psi$ is always convex, and the formula \eqref{e.hopf.0} indeed gives the limit free energy \cite{chen2026spherical}. In this paper, we observe that in the spherical case, the formula \eqref{e.hopf.0} turns out to be directly related to the Crisanti--Sommers formula, via a simple change of variables. Combined with \cite{chen2026spherical}, this establishes the validity of the Crisanti--Sommers formula for all spherical models. We also give a number of reformulations of the expression in \eqref{e.hopf.0}, and show that it admits a unique maximizer in the spherical case \eqref{e.spherical_P_N} with $h=0$ and also in the centered Ising case. Uniqueness in the spherical case with $h \neq 0$ can also be obtained after a slight modification of the formula in \eqref{e.hopf.0}. 

$\bullet$ When both $\xi$ and $\hat\psi$ are convex, we present here a simple argument of convex analysis showing the identity between the variational formulas in \eqref{e.hopf-lax.0} and in \eqref{e.hopf.0}. In a nutshell, the argument is an infinite-dimensional generalization of the elementary proof of \cite[Proposition~3.18]{HJbook}. 
The relationship between the Parisi formula and the Crisanti--Sommers formula for \eqref{e.spherical_P_N} had so far been rather mysterious. Talagrand stated at the very end of~\cite[Section~4]{tal.sph} that the arguments in that section ``\textit{unfortunately do not explain how Crisanti and Sommers discovered their remarkable formula, and, more importantly, whether equally remarkable formulas could be discovered in other situations}''. We believe that our results fully resolve this mystery, and we now view \eqref{e.hopf.0} as the right generalization of the Crisanti--Sommers formula.

The classical approach to the proof of the Crisanti--Sommers formula in \cite{bates2022crisanti, bates2022free, tal.sph} is to first show a Parisi formula for the free energy, and then to show that this formula coincides with the Crisanti--Sommers formula via a detailed analysis of the optimizers. As remarked by Talagrand in~\cite{tal.sph}, ``\textit{it requires a rather significant amount of work to show that these formulas are equivalent}''. Once rewritten as \eqref{e.hopf-lax.0} and \eqref{e.hopf.0} respectively, the proof becomes much simpler. Finally, recent works \cite{chen2026ising,chen2026spherical} show that the limit free energy can be identified directly through the Hopf formula even when the function $\xi$ is non-convex (and thus in cases when the Parisi formula is invalid), for centered Ising spins and spherical spins, respectively.
Earlier computations of the limiting free energy for non-convex spherical models include the bipartite spherical Sherrington--Kirkpatrick model~\cite{baik2020free} and, under an assumption of convergence of certain free energies, pure multi-species spherical models~\cite{subag2023tap2,subag2025tap1}.

For completeness, we mention that a further ``uninverted'' formula is discussed in~\cite{boursier2026free, chen2025convex, issa2024hopflike,  mourrat2025spinglasses, mourrat2025uninverting}; for spherical models, a closely related work is \cite{jagannath2018bounds}. Since its nature is very different from that of the formulas discussed here, and since we feel that our understanding of it is less mature, we prefer to leave it out of the scope of the present paper.

\section{Precise statements of the main results}
\label{s.statements}

In order to state the different variational formulas for the limit of \eqref{e.def.FN.delta0}, we introduce further notation. We let $\mcl P(\R_+^D)$ denote the set of probability measures on $\R_+^D$. We say that $\mu \in \mcl P(\R_+^D)$ is \emph{monotone} when there exists a $\msf q \in \mcl Q^D$ such that $ \mu = \mathrm{Law}(\msf q(U))$ with $U$ a uniform random variable in $[0,1]$. 
We denote by $\mcl P^\upa(\R_+^D)$ the collection of monotone probability measures on $\R_+^D$.
For every $p \geq 1$, we denote by $\mcl P_p(\R_+^D)$ the set of probability measures with finite $p$-th moment, by $\mcl P_\infty(\R_+^D)$ the set of compactly supported probability measures on $\R_+^D$, and we set $\mcl P^\upa_p(\R_+^D) = \mcl P^\upa(\R_+^D) \cap \mcl P_p(\R_+^D)$. For any $\sq \in \mcl Q^D$, we write
\begin{align}\label{e.L_q=}
    \cL_\sq = \mathrm{Law}(\sq(U)) \in \mcl P^\upa(\R_+^D).
\end{align}
We use the same notation $\cL_\sq$ for a scalar path $\sq\in\mcl Q$. It is clear that $\sq\mapsto \cL_\sq$ is a bijection from $\mcl Q^D$ to $\mcl P^\upa(\R_+^D)$, and also from $\mcl Q_p^D$ to $\mcl P^\upa_p(\R_+^D)$. In this notation, for any measurable $g:\R^\D\to\R$ such that both sides below are finite, we have
\begin{align}
    \int g \,\d \cL_\sq = \int_0^1 g(\sq(s))\,\d s.
\end{align}
By \cite[Corollary~5.26]{HJbook}, for $\msf q = (\msf q_d)_{1 \leq d \leq D} \in \mcl Q_1^D$, we have the decomposition
\begin{equation}  
\label{e.decomp.psi}
\hat\psi(\sq) = \sum_{d=1}^D \lambda_{\infty,d} \, \hat\psi_d (\sq_d),
\end{equation}
where $\hat\psi_d : \mcl Q_1 \to \R$ is the cascade transform of $(\boldsymbol{\mu}_{|I_{N,\s}|})_{N \geq 1}$ or of $\left( \bigotimes_{n \in I_{N,\s}} \spindist_d\right)_{N \geq 1}$.

We define $\psi : \mcl P_1^\upa(\R^D_+) \to \R$ and $\psi_d : \mcl P_1(\R_+) \to \R$ via 
\begin{align}\label{e.hatpsi=}
    \hat\psi(\sq) = \psi(\cL_{\sq}), \qquad \hat\psi_\s(\sq_\s)= \psi_\s(\cL_{\sq_\s}).\end{align}
Given $\nu \in \mcl P(\R^D_+)$ we let $\nu_1,\dots,\nu_D \in \mcl P(\R_+)$ denote the marginals of $\nu$ (i.e. the images of $\nu$ through the maps $x \mapsto x_d$, for $1 \le d \le D$). It follows from \eqref{e.decomp.psi} that for every $\nu \in \mcl P_1^\upa(\R^D_+)$, we have
\begin{equation}  
\label{e.decomp.psi.2}
 \psi(\nu) = \sum_{d=1}^D \lambda_{\infty,d} \, \psi_d (\nu_d).
\end{equation}
This allows us to extend $\psi$ to a function $\mcl P_1(\R^D_+) \to \R$. 
Finally, the functions $\psi_1, \ldots, \psi_D$ are each concave over $\mcl P_1(\R_+)$, and strictly concave over $\mcl P_\infty(\R_+)$: in the case of~\eqref{e.P_N_soft}, this follows from \cite{auffinger2015parisi}, see Lemma~\ref{l.psi is concave} below; and in the case of~\eqref{e.spherical_P_N}, see Lemma~\ref{l.scalar-concavity} below. Therefore, $\psi : \mcl P_1(\R^D_+) \to \R$ is a concave (but not strictly concave) function.

In what follows we slightly abuse notation and write for $\mu \in \mcl P_1^\upa(\R^D_+)$, $\bar F_N(t,\mu)$ in place of $\bar F_N(t,\mcl L^{-1}(\mu))$.

\subsection{The Parisi formula}

For every $y \in \R^D$, we set
\begin{equation}\label{e.theta=}
\theta(y) = y \cdot \nabla \xi(y) - \xi(y),
\end{equation}
\begin{equation}  
\label{e.def.chi.*}
\xi^*(y) = \sup_{x \in \R^D_+} \{x \cdot y -  \xi(x)\},
\end{equation}
and similarly for $(t\xi)^*$ for any $t \ge 0$. We note that for every $t > 0$, we have $(t\xi)^*  = t \, \xi^* \Ll( \scdot/t \Rr)$.

For every $t\geq0$ and $\mu\in\mcl P^\upa_\infty(\R_+^D)$, let $\sq \in \mcl Q_\infty^D$ satisfy $\mu= \mcl L_{\sq}$; the Parisi formula at $(t,\mu)$ is
\begin{align}\label{e.parisi}
    \sup_{\sp \in \mcl Q_\infty^D} \Ll\{ \hat\psi\Ll(\sq+t\nabla\xi(\sp)\Rr)- t \int_0^1 \theta(\sp(s)) \, \d s \Rr\}. \tag{Parisi}
\end{align}
When $\xi$ is convex on $\R^D_+$, \eqref{e.parisi} is known to be the limit free energy, see \cite{barra2015multi, chen2025free, gue03,pan, pan.multi, Tpaper} for~\eqref{e.P_N_soft} and~\cite{bates2022free,chen2013aizenman,ko2019crisanti,tal.sph} for~\eqref{e.spherical_P_N}, namely, 
\begin{align}\label{e.limF_N=parisi}
    \text{$\xi$ is convex on $\R^D_+$}\qquad\Longrightarrow\qquad\lim_{N \to +\infty} \bar F_N(t,\mu) = \eqref{e.parisi}.
\end{align}
In the case of~\eqref{e.spherical_P_N}, the works cited above only consider $\mu = \delta_0$; for general $\mu$, the identity in~\eqref{e.limF_N=parisi} follows from \cite[Theorem~1.1]{chen2026spherical} together with Theorems~\ref{t.CS=Hopf} and~\ref{t.Hopf-Lax=Hopf} below.
The more classical and familiar form is at $\mu=\delta_0$, namely,
\begin{align}\label{e.parisi.usual}
\begin{split}
    \eqref{e.parisi}\big|_{\mu=\delta_0} &= \sup_{\sp \in \mcl Q_\infty^D} \Ll\{ \hat\psi\Ll(t\nabla\xi(\sp)\Rr)- t \int \theta(\sp(s)) \, \d s \Rr\}
    \\
    &= \sup_{\nu \in \mcl P^\upa_\infty(\R_+^D)} \Ll\{ \psi((t \nabla \xi)(\nu))- t \int \theta \, \d \nu \Rr\},
\end{split}
\end{align}
where $(t\nabla \xi)(\nu)$ denotes the image of the measure $\nu$ through the mapping $x \mapsto t \nabla \xi(x)$.

We will also consider three other variational formulas. For every $t \ge 0$ and $\mu\in\mcl P^\upa_\infty(\R_+^D)$, with $\sq \in \mcl Q_\infty^D$ such that $\mu = \cL_\sq$, these are
\begin{align}
    & \sup_{\sq' \in \mcl Q_\infty^D} \Ll\{ \hat\psi\Ll(\sq+\sq'\Rr)-\int_0^1  (t\xi)^*\Ll(\sq'(s)\Rr) \,\d s  \Rr\}, \label{e.alt_parisi_1}
    \\
    & \sup_{\sq'' \in \mcl Q_\infty^D} \Ll\{ \hat\psi\Ll(\sq''\Rr)-\int_0^1  (t\xi)^*\Ll(\sq''(s)-\sq(s)\Rr) \,\d s  \Rr\}, \label{e.Hopf-Lax} \tag{H--L}
    \\
    & \sup_{\nu \in \mcl P_\infty(\R_+^D)} \left\{ \psi(\nu) - \mcl T_t(\mu,\nu) \right\}, \label{e.alt_parisi_2}
\end{align}
where the quantity $\mcl T_t(\mu,\nu)$ is defined as follows. For every $\mu,\nu \in \mcl P(\R_+^D)$, we denote by $\Pi(\mu,\nu)$ the set of all probability measures on $\R_+^D \times \R_+^D$ with first marginal $\mu$ and second marginal $\nu$, and for each $t \ge 0$, we set
\begin{align}\label{e.T_t=}
    \mcl T_t(\mu,\nu) = \inf_{\pi\in\Pi(\mu,\nu)}\int (t\xi)^*(y-x)\d \pi(x,y).
\end{align}
We call~\eqref{e.Hopf-Lax} the Hopf--Lax formula at $(t,\mu)$.

Under the assumption that $\xi$ is convex on $\R^D_+$, we have $\eqref{e.parisi}=\eqref{e.alt_parisi_1}=\eqref{e.Hopf-Lax}=\eqref{e.alt_parisi_2}$. For~\eqref{e.P_N_soft}, the identities between~\eqref{e.parisi} and~\eqref{e.alt_parisi_1}--\eqref{e.Hopf-Lax}, and between~\eqref{e.parisi} and~\eqref{e.alt_parisi_2}, are proved in~\cite[Proposition~7.7 and Theorem~1.3]{chen2025convex} respectively. For~\eqref{e.spherical_P_N}, we prove them in Proposition~\ref{p.sph-relaxed-parisi-unique} below.

A path $\sp \in\mcl Q_\infty^D$ or a measure $\nu \in \mcl P^\upa_\infty(\R_+^D)$ that realizes the supremum in \eqref{e.parisi.usual} is usually called a Parisi measure; this measure can often be interpreted as the asymptotic law of the overlap under the Gibbs measure (see \cite[Corollary~8.7]{chen2025free} or \cite[Theorem~1.4]{chen2024free} for precise statements). The existence of a Parisi measure can be obtained via coercivity and compactness arguments. 
For uniqueness, we have the following result.

\begin{theorem}[Unique maximizer of~\eqref{e.Hopf-Lax}/\eqref{e.parisi}]\label{t.uniq_Parisi}
Assume that $\xi$ is convex on $\R^D_+$, and let $t>0$ and $\mu=\cL_\sq$. For both~\eqref{e.spherical_P_N} and~\eqref{e.P_N_soft}, the formulas~\eqref{e.alt_parisi_1} and~\eqref{e.Hopf-Lax} each have a unique maximizer, denoted by $\sq'$ and $\sq''$ respectively, and these satisfy $\sq''=\sq+\sq'$.

Moreover, the maximizers $\sp\in\mcl Q_\infty^D$ of~\eqref{e.parisi} are exactly those satisfying
\begin{equation}\label{e.Parisi-fiber-statement}
    t\nabla\xi(\sp)=\sq'
    \qquad\text{Lebesgue-a.e.\ on }[0,1).
\end{equation}
In particular, if $\nabla\xi$ is injective on the range of the maximizers, for instance if $\xi$ is strictly convex on $\R_+^D$, then~\eqref{e.parisi} also has a unique maximizer.
\end{theorem}

Uniqueness in single-species models ($\D=1$) was proved in~\cite{auffinger2015parisi}. More recently, the uniqueness assertion for~\eqref{e.P_N_soft} was proved in~\cite[Proposition~7.8]{chen2025convex}. Hence, the only part of Theorem~\ref{t.uniq_Parisi} we need to prove here is the uniqueness assertion for~\eqref{e.spherical_P_N}.

\subsection{The Crisanti--Sommers formula}

We recall the multi-species Crisanti--Sommers formula from~\cite{bates2022crisanti} for~\eqref{e.spherical_P_N}; see also \cite{crisanti1992spherical}.
For $x=(x_\s)_{\s\in\sS}\in[0,1]^D$, we define
\begin{equation}
\label{e.cs.normalized_covariance}
    \xi_{\lambda_\infty}(x):=\xi({\lambda_\infty}\odot x),
    \qquad\text{where }
    ({\lambda_\infty}\odot x)_\s:=\lambda_{\infty,\s}x_\s.
\end{equation}
More generally, we write $x\odot y:=(x_\s y_\s)_{\s\in\sS}$ for the coordinatewise product of $x,y\in\R^D$, and $x^{\odot 2}:=x\odot x$. For a path $\sq\in\mcl Q^D$ and a vector $x\in\R_+^D$, we write $\sq+x$ for the path $r\mapsto\sq(r)+x$.

\begin{definition}[$\lambda_\infty$-admissible pair] 
\label{d.cs.lambda_admissible_pair}
Let $\Phi=(\Phi_\s)_{\s\in\sS}$ be a map from $[0,1]$ to $[0,1]^D$. We say that $\Phi$ is \emph{$\lambda_\infty$-admissible} when each coordinate $\Phi_\s$ is nondecreasing, continuous, and satisfies
\begin{equation}
\label{e.cs.lambda_admissibility}
    \sum_{\s\in\sS}\lambda_{\infty,\s}\Phi_\s(a)=a,
    \qquad a\in[0,1].
\end{equation}
Let $\zeta$ be a Borel probability measure on $[0,1]$. We say that $(\zeta,\Phi)$ is a \emph{$\lambda_\infty$-admissible pair} when $\Phi$ is $\lambda_\infty$-admissible. We denote the set of $\lambda_\infty$-admissible pairs by $\mcl A_{\lambda_\infty}$. 
\end{definition}

Let $(\zeta,\Phi)\in\mcl A_{\lambda_\infty}$. The identity \eqref{e.cs.lambda_admissibility} implies that $\Phi_\s(1)=1$ for every $\s\in\sS$ and that each $\Phi_\s$ is $\lambda_{\infty,\s}^{-1}$-Lipschitz. Hence the derivatives $(\Phi_\s)'$ and $(\xi_{\lambda_\infty}\circ\Phi)'$ exist Lebesgue-a.e.\ and belong to $L^\infty([0,1])$. 
We say that $(\zeta,\Phi)$ satisfies the \emph{terminal condition} if there exists $a_*\in[0,1)$ such that
\begin{equation}
\label{e.cs.terminal_condition}
    \zeta([0,a_*])=1,
    \qquad
    \Phi_\s(a_*)<1\quad\text{for every }\s\in\sS.
\end{equation}
If \eqref{e.cs.terminal_condition} holds, we define
\begin{equation}
\label{e.cs.delta_def}
    \Delta_{\zeta,\Phi}^\s(a):=\int_a^1(\Phi_\s)'(b)\zeta([0,b])\,\d b,
    \qquad a\in[0,1],\quad \s\in\sS.
\end{equation}
For $t\ge0$, we define the Crisanti--Sommers functional by
\begin{equation}
\label{e.cs.functional}
\begin{aligned}
    \mathscr B_t(\zeta,\Phi):={}&\sum_{\s\in\sS}\frac{\lambda_{\infty,\s}}{2}\left((h_\s)^2\Delta_{\zeta,\Phi}^\s(0)+\int_0^{a_*}\frac{(\Phi_\s)'(a)}{\Delta_{\zeta,\Phi}^\s(a)}\d a+\log\Delta_{\zeta,\Phi}^\s(a_*)\right) \\
    &\quad +t\int_0^1(\xi_{\lambda_\infty}\circ\Phi)'(a)\zeta([0,a])\,\d a.
\end{aligned}
\end{equation}
If \eqref{e.cs.terminal_condition} fails, we set $\mathscr B_t(\zeta,\Phi):=+\infty$. By \cite[Remark~2.1]{bates2022crisanti}, the value in \eqref{e.cs.functional} does not depend on the choice of $a_*$ satisfying \eqref{e.cs.terminal_condition}. The functional \eqref{e.cs.functional} is that in \cite[Equations~(2.1)--(2.3)]{bates2022crisanti} for the covariance function $2t\xi_{\lambda_\infty}$.

For $\sq\in\mcl Q_2^D$ and $(\zeta,\Phi)\in\mcl A_{\lambda_\infty}$, we define
\begin{equation}
\label{e.cs.q_tilt_def}
    \mathscr L_\sq(\zeta,\Phi):=\int_0^1\sq(r)\cdot\Ll(\lambda_\infty\odot\Phi(Q_\zeta(r))\Rr)\d r,
\end{equation}
where $Q_\zeta(r):=\inf\{a\in[0,1]:\zeta([0,a])>r\}$ for $r\in[0,1)$ is the right-continuous quantile function of $\zeta$.

For every $t\geq0$ and $\mu\in\mcl P^\upa_\infty(\R_+^D)$, let $\sq \in \mcl Q_\infty^D$ satisfy $\mu= \mcl L_{\sq}$; the Crisanti--Sommers formula at $(t,\mu)$ is
\begin{align}\label{e.C-S}
    \sup_{(\zeta,\Phi)\in\mcl A_{\lambda_\infty}}\left\{t\xi(\lambda_\infty)-\mathscr B_t(\zeta,\Phi)+\mathscr L_\sq(\zeta,\Phi)\right\}. \tag{C--S}
\end{align}
As was shown in \cite{bates2022crisanti}, in the case~\eqref{e.spherical_P_N}, we have
\begin{align}\label{e.xi_convex_CS}
\text{$\xi$ is convex on $\R^D_+$}\quad\Longrightarrow\quad
\begin{split}
    \lim_{N \to +\infty} \bar F_N(t,\delta_0) &= \eqref{e.C-S}\big|_{\mu=\delta_0} 
    \\
    &= \sup_{(\zeta,\Phi)\in\mcl A_{\lambda_\infty}}\left\{t\xi(\lambda_\infty)-\mathscr B_t(\zeta,\Phi)\right\}
\end{split}
\end{align}
where $\mathscr L_\sq(\zeta,\Phi)=0$ for $\sq=0$. The additional term $t\xi(\lambda_\infty)$ comes from $t\xi(R_N(\sigma,\sigma))=t\xi(\lambda_N)$ as $R_N(\sigma,\sigma)=\lambda_N$ under~\eqref{e.spherical_P_N}.

Next, we introduce another variational formula of interest, the Hopf formula. We define
\begin{equation}
\label{e.cs.psi_conjugate}
    \hat\psi^*(\sp):=\sup_{\sq'\in\mcl Q_\infty^D}\{\la \sq',\sp\ra_{L^2}-\hat\psi(\sq')\},
    \qquad \sp\in\mcl Q_\infty^D.
\end{equation}
For every $t\geq0$ and $\mu\in\mcl P^\upa_\infty(\R_+^D)$, let $\sq \in \mcl Q_\infty^D$ satisfy $\mu= \mcl L_{\sq}$; the Hopf formula at $(t,\mu)$ is
\begin{align}\label{e.Hopf}
    \sup_{\sp\in\mcl Q_\infty^D}\left\{\la \sq,\sp\ra_{L^2}-\hat\psi^*(\sp)+t\int_0^1\xi(\sp(s))\d s\right\}. \tag{Hopf}
\end{align}
One of our main results is that~\eqref{e.C-S} and~\eqref{e.Hopf} are related. More precisely, we prove the following theorem.

\begin{theorem}[$\eqref{e.C-S}=\eqref{e.Hopf}$]\label{t.CS=Hopf}
For~\eqref{e.spherical_P_N}, for every $t>0$ and $\mu\in\mcl P^\upa_\infty(\R^D_+)$, we have $\eqref{e.C-S}=\eqref{e.Hopf}$.
\end{theorem}

For~\eqref{e.spherical_P_N} with $h=0$, the proof follows from the change of variables $\sp = \lambda_\infty \odot (\Phi\circ Q_\zeta)$ and an explicit computation of $\hat\psi^*$. The general external-field case is then reduced to the case $h=0$ by the translation in Lemma~\ref{l.spherical-field-absorption}.

\begin{remark}[\eqref{e.C-S} for non-convex models]\label{r.CS-nonconvex} 
It was proved in~\cite[Theorem~1.1]{chen2026spherical} that, for~\eqref{e.spherical_P_N}, $\lim_{N\to\infty}\bar F_N$ is given by~\eqref{e.Hopf} for every $\xi$ satisfying~\eqref{e.model-covariance-expansion}, without any convexity assumption, and for arbitrary external field $h$. Combining this result with Theorem~\ref{t.CS=Hopf} shows that~\eqref{e.C-S} gives the limit for the full class of multi-species spherical models considered here. Thus, unlike~\eqref{e.parisi}, whose validity generally requires convexity of $\xi$, \eqref{e.C-S} continues to describe $\lim_{N\to\infty}\bar F_N$ for non-convex $\xi$. In particular, the proof in~\cite{chen2026spherical}, combined with Theorem~\ref{t.CS=Hopf}, can be viewed as a direct proof of \eqref{e.C-S} that does not pass through~\eqref{e.parisi}, even when $\xi$ is convex. This gives a different approach already in the one-species spherical setting treated in~\cite{tal.sph}; a more constructive approach is in \cite{huang2023constructive}.
\end{remark}

\begin{remark}[Generalization of~\eqref{e.C-S}]\label{r.gen_CS}
In view of Theorem~\ref{t.CS=Hopf}, the formula \eqref{e.Hopf} seems to be a natural generalization of~\eqref{e.C-S}. Indeed, it was recently proved in~\cite{chen2026ising} that, in the multi-species models with centered Ising spins (i.e.\ \eqref{e.P_N_soft} with $\spindist_\s = \frac{1}{2}(\delta_{-1}+\delta_{+1})$ and $h_\s=0$ for every $\s$), the limiting free energy is given by~\eqref{e.Hopf}. However, it should be noted that the representation~\eqref{e.Hopf} requires the initial condition $\hat\psi$ to be convex, a property that is known to fail for Ising spins with a sufficiently strong external field; see \cite[Section~6]{mourrat2021nonconvex} or \cite[Exercise 6.7 and solution]{HJbook}, as well as \cite{boursier2026free} for how to identify the limit free energy in this case. 
\end{remark}

As recalled in the introduction, the approach used to prove~\eqref{e.xi_convex_CS} in~\cite{bates2022crisanti, bates2022free}, and before that in~\cite{tal.sph} for one-species models, is first to show that the limiting free energy is described by \eqref{e.parisi}, and then to show its equivalence to~\eqref{e.C-S} by a delicate analysis of the optimizers. Once rewritten as~\eqref{e.Hopf-Lax} and~\eqref{e.Hopf}, however, the equivalence follows from simple convex-analysis manipulations.

\begin{theorem}[$\eqref{e.Hopf-Lax}=\eqref{e.Hopf}$ for convex $\xi$, $\hat\psi$]\label{t.Hopf-Lax=Hopf}
Suppose that $\xi$ is convex on $\R^D_+$ and that the function $\sq'\mapsto \hat\psi(\sq')$ is convex on $\mcl Q_\infty^D$. For every $t>0$ and $\mu\in\mcl P^\upa_\infty(\R^D_+)$, we have $\eqref{e.Hopf-Lax}=\eqref{e.Hopf}$.

As a consequence, for~\eqref{e.spherical_P_N}, assuming that $\xi$ is convex on $\R^D_+$, we have $\eqref{e.parisi}=\eqref{e.C-S}$.
\end{theorem}

In the one-species case of~\eqref{e.spherical_P_N} (that is, $D=1$), the identity~\eqref{e.cs.lambda_admissibility} forces $\Phi$ to be the identity map, and~\eqref{e.C-S} becomes a supremum over $\zeta$ alone. One can then verify directly that the functional of $\zeta$ is strictly concave and thus deduce the uniqueness of the maximizer (see~\cite{tal.sph}). When $D>1$, this joint concavity in $(\zeta,\Phi)$ does not seem to hold and thus uniqueness of maximizers was not known previously. 

\begin{theorem}[Unique maximizer of~\eqref{e.Hopf}]\label{t.unique_max_hopf}
We consider either~\eqref{e.spherical_P_N} with $h=0$ or the centered Ising case of~\eqref{e.P_N_soft}, namely,
\begin{equation*}
\label{e.Ising}
  h_\s=0\text{ and }\spindist_\s=\tfrac12(\delta_{-1}+\delta_{+1})
  \text{ for every }\s\in\sS.
\tag{Ising}
\end{equation*}
For every $t>0$ and $\mu\in\mcl P^\upa_\infty(\R^D_+)$, there is a unique maximizer $\sp$ of~\eqref{e.Hopf}.
\end{theorem}

\begin{remark}\label{r.hopf-nonzero-field}
For~\eqref{e.spherical_P_N}, we write $\mathrm{Hopf}_h(t,\sq)$ for the value of~\eqref{e.Hopf} with external field $h$. Lemma~\ref{l.spherical-field-absorption} below gives
\begin{equation}\label{e.hopf-field-translation-remark}
    \mathrm{Hopf}_h(t,\sq)
    =\mathrm{Hopf}_0\left(t,\sq+\tfrac{h^{\odot 2}}{2}\right)
    -\tfrac12\lambda_\infty\cdot h^{\odot 2}.
\end{equation}
Theorem~\ref{t.unique_max_hopf} gives a unique optimizer for the translated problem on the right. However, the original problem on the left may have several optimizers. Appendix~\ref{s.hopf-field} gives an example at $h\neq 0$ with non-unique optimizers and sufficient conditions for uniqueness.
\end{remark}

\begin{corollary}\label{c.unique_max_CS}
We consider~\eqref{e.spherical_P_N} with arbitrary $h\in\R^D$, and let $t>0$ and $\mu\in\mcl P^\upa_\infty(\R^D_+)$. A pair $(\zeta,\Phi)\in\mcl A_{\lambda_\infty}$ maximizes~\eqref{e.C-S} if and only if
\begin{equation}\label{e.CS-unique-path-statement}
    \zeta=\cL_{\bar a}
    \qquad\text{and}\qquad
    \lambda_\infty\odot\Phi(\bar a(r))=\bar\sp(r)
    \quad\text{for every }r\in[0,1),
\end{equation}
where $\bar\sp$ is the unique maximizer, given by Theorem~\ref{t.unique_max_hopf}, of~\eqref{e.Hopf} with $h=0$ at $\sq+h^{\odot 2}/2$, and where $\bar a:=\sum_{\s\in\sS}\bar\sp_\s$. Such pairs exist.

In particular, for arbitrary $h$, the measure $\zeta$ is the same for all maximizers of~\eqref{e.C-S}, and so is the restriction of $\Phi$ to the support of $\zeta$.
\end{corollary}

\begin{remark}[Models with mixed soft and spherical spins]
Although the main results are stated for models in which all spins are either soft or spherical, our main results that are valid for both cases still hold for models in which certain species take soft spins and others take spherical spins. Indeed, the dependence on the spin type enters only through $\psi_\s$ in~\eqref{e.decomp.psi}. More precisely, Theorems~\ref{t.uniq_Parisi} and~\ref{t.Hopf-Lax=Hopf}, as stated for both models, remain valid for the mixed-type model. Theorem~\ref{t.unique_max_hopf} also holds for the mixed-type model in which the spins in each species are either spherical with $h_d=0$, or centered Ising spins with $h_d=0$ as in~\eqref{e.Ising}.
\end{remark}

\medskip

\noindent \textbf{Organization of the paper.} Section~\ref{s.psi} collects the properties of the functions $\psi$ and $\hat\psi$ that are used in the rest of the paper; for~\eqref{e.spherical_P_N}, these include the convexity of $\hat\psi$ and the fact that the external field can be absorbed into a translation of the path~$\sq$. Section~\ref{s.uniq_Parisi} contains the proof of Theorem~\ref{t.uniq_Parisi} on the uniqueness of the maximizers of~\eqref{e.Hopf-Lax} and~\eqref{e.parisi}. Sections~\ref{s.CS=Hopf-proof} and~\ref{s.Hopf-Lax=Hopf-proof} are devoted to the proofs of Theorems~\ref{t.CS=Hopf} and~\ref{t.Hopf-Lax=Hopf}, which relate~\eqref{e.Hopf} to~\eqref{e.C-S} and to~\eqref{e.Hopf-Lax} respectively. Section~\ref{s.scalar-dual-strict-convexity} establishes the strict convexity of the dual of $\psi_d$ for~\eqref{e.spherical_P_N} with $h=0$ and for~\eqref{e.Ising}, and Section~\ref{s.unique-max-hopf-proof} uses it to prove Theorem~\ref{t.unique_max_hopf} and Corollary~\ref{c.unique_max_CS} on the uniqueness of the maximizers of~\eqref{e.Hopf} and~\eqref{e.C-S}. Finally, Appendix~\ref{s.def.enriched} gives the precise definition of the enriched free energy, and Appendix~\ref{s.hopf-field} discusses the uniqueness of the maximizers of~\eqref{e.Hopf} for~\eqref{e.spherical_P_N} with $h\neq 0$.

\medskip

\noindent \textbf{Statement of AI use.} The main results presented here were obtained around June--July 2026, with assistance from ChatGPT 5.5 and 5.6. All the statements and proofs have been checked manually, and we polished the paper with assistance from ChatGPT 6 Astra and Claude Fable~5.2.

\medskip 

\noindent \textbf{Acknowledgements.} HBC acknowledges funding from the NYU Shanghai Start-Up Fund and support from the NYU--ECNU Institute of Mathematical Sciences at NYU Shanghai. VI acknowledges support from the FSMP postdoctoral program. JCM acknowledges support from the MSCA grant SLOHD (101203974).

\section{Properties of  \texorpdfstring{$\psi$}{ψ}}
\label{s.psi}

In this section, we collect the properties of the function $\psi$ that are used in the rest of the paper. 

\begin{proposition}[Properties of the multi-species initial condition]\label{p.multispecies-properties}
The following holds for both~\eqref{e.P_N_soft} and~\eqref{e.spherical_P_N}.
The function $\psi$ in \eqref{e.decomp.psi.2} is $1$-Lipschitz on $\mcl P_1(\R_+^D)$ for the weighted $W_1$ distance associated with $|x|_{\lambda}=\sum_{d\in\sS}\lambda_{\infty,d}|x_d|$, and it is concave. 
For every $\nu\in\mcl P_1(\R_+^D)$, there is a function $\chi_\nu:\R_+^D\to\R$ of the form
\begin{equation}\label{e.multispecies-chi}
\chi_\nu(x)=\sum_{d\in\sS}\lambda_{\infty,d}\chi_{\nu_d}(x_d),
\end{equation}
such that, for every $\nu'\in\mcl P_1(\R_+^D)$, we have
\begin{align}
    \frac{\d}{\d\eps}\psi\Ll((1-\eps)\nu+\eps\nu'\Rr)\Big|_{\eps=0} =  \int_{\R^\D_+} \chi_\nu\, \d \Ll(\nu'-\nu\Rr).
\end{align}
Each one-dimensional component in \eqref{e.multispecies-chi} vanishes at zero and is increasing, convex, and $1$-Lipschitz. If $\nu,\nu'\in\mcl P_\infty^\upa(\R_+^D)$ are distinct and $s\in(0,1)$, then
\begin{equation}\label{e.strict-monotone-concavity}
\psi((1-s)\nu+s\nu')>(1-s)\psi(\nu)+s\psi(\nu').
\end{equation}
\end{proposition}

To prove the strict concavity, we need the following characterization of monotone measures.

\begin{lemma}[Monotone measures characterized by marginals]\label{l.monotone-marginals}
Let $\nu,\nu' \in \mcl P^\upa(\R_+^D)$. We have $\nu = \nu'$ if and only if $\nu_\s = \nu'_\s$ for all $\s \in \sS$.
\end{lemma}

\begin{proof}
By the definition of monotone measures (see the beginning of Section~\ref{s.statements}), there are two increasing maps $\sq,\sq':[0,1)\to \R^D_+$ such that $\nu = \mathrm{Law}(\sq(U))$ and $\nu'=\mathrm{Law}(\sq'(U))$ where $U$ is a uniform random variable in $[0,1]$. Then, $\nu_\s=\nu'_\s$ is equivalent to $\sq_\s=\sq'_\s$ a.e.\ on $[0,1)$. The desired result follows from the simple observation that $\sq=\sq'$ if and only if $\sq_\s=\sq'_\s$ for all $\s\in\sS$.
\end{proof}

\begin{proof}[Proof of Proposition~\ref{p.multispecies-properties}]
We apply~\eqref{e.enriched-L1-Lipschitz} at $t=0$ to the one-species model defining $\hat\psi_d$. Passing to the limit in its definition and using the $L^1$ extension in Appendix~\ref{s.def.enriched}, the scalar quantile representation of $W_1$ gives
\begin{equation}\label{e.scalar-W1-Lipschitz}
    |\psi_d(\rho)-\psi_d(\rho')|
    \le \|\sq_\rho-\sq_{\rho'}\|_{L^1}
    =W_1(\rho,\rho'),
    \qquad \rho,\rho'\in\mcl P_1(\R_+),
\end{equation}
where $\sq_\rho$ denotes the quantile path of $\rho$. For any $\nu,\nu'\in\mcl P_1(\R_+^D)$ and any coupling $\pi$ of them,~\eqref{e.decomp.psi.2} therefore yields
\begin{align*}
    |\psi(\nu)-\psi(\nu')|
    \le \sum_{d\in\sS}\lambda_{\infty,d}W_1(\nu_d,\nu'_d)\le \int_{\R_+^D\times\R_+^D}|x-y|_\lambda\,\d\pi(x,y).
\end{align*}
Taking the infimum over $\pi$ proves the claimed weighted $W_1$ bound.

Since taking marginals commutes with convex combinations, concavity follows from~\eqref{e.decomp.psi.2} and Lemmas~\ref{l.psi is concave} and~\ref{l.scalar-concavity} below. Applying Lemmas~\ref{l.d/dpsi=} and~\ref{l.scalar-derivative} to the same finite sum gives the derivative formula and all stated properties of~\eqref{e.multispecies-chi}; the integrals are finite since $0\le\chi_\nu(x)\le |x|_\lambda$.

Finally, distinct monotone laws have distinct marginals in at least one coordinate by Lemma~\ref{l.monotone-marginals}. Strict concavity of that scalar component, concavity of the others, and $\lambda_{\infty,d}>0$ prove~\eqref{e.strict-monotone-concavity}.
\end{proof}

\subsection{Properties of \texorpdfstring{$\psi_d$}{ψ\_d} for~(\ref{e.P_N_soft})}
We fix $\s\in\sS$.
For $\nu_\s\in \mcl P(\R_+)$, we denote by $t\mapsto \nu_\s(t)= \nu_\s([0,t])$ its cumulative distribution function, which is a right-continuous increasing function taking values in $[0,1]$.
When $\nu_\s \in \mcl P_\infty(\R_+)$, we denote by
\begin{align*}
    \nu_\s^{-1}(1) = \inf\{t\in\R_+:\: 1\leq \nu_\s(t)\}
\end{align*}
the right endpoint of the support of $\nu_\s$.
For $\nu_\s \in \mcl P_\infty(\R_+)$, we consider the backward parabolic equation
\begin{align}\label{e.Phi_nu_eqn}
-    \partial_t\Phi_{\nu_\s}(t,x) =  \partial_x^2 \Phi_{\nu_\s}(t,x) + \nu_\s(t) \Ll(\partial_x \Phi_{\nu_\s}\Rr)^2(t,x)  \qquad 
\end{align}
with $(t,x)$ ranging in $[0,\nu_\s^{-1}(1)] \times  \R$, and with the terminal condition
\begin{align}\label{e.Psi_nu(nu^-1(1))=}
    \Phi_{\nu_\s}(\nu_\s^{-1}(1),x)= \log\int\exp\Ll((x+h_\s)\sigma - \nu_\s^{-1}(1)\sigma^2\Rr)\d \spindist_\s(\sigma),\quad\forall x \in\R.
\end{align}
We call the equation \eqref{e.Phi_nu_eqn} the \emph{Parisi PDE} associated with $\nu_\s$. 
The fact that the function $\Phi_{\nu_\s}$ is well-defined can be found in \cite{jagannath2016dynamic}. When the support of $\nu_\s$ is finite, one can use the Cole--Hopf transform to solve~\eqref{e.Phi_nu_eqn} on each time sub-interval of $[0,\nu_\s^{-1}(1))$ on which $\nu_\s(\cdot)$ is constant; and then one can argue by continuity to build $\Phi_{\nu_\s}$ for arbitrary $\nu_\s$ (see for instance \cite[Section~6.5]{HJbook}).
We extend $\Phi_{\nu_\s}$ to $\R_+\times \R$ by setting
\begin{align}\label{e.Phi_nu_trivial}
    \Phi_{\nu_\s}(t,x) 
    = \log \int \exp\Ll((x+h_\s)\sigma -t\sigma^2\Rr)\d \spindist_\s(\sigma), \quad\forall (t,x) \in [\nu_\s^{-1}(1),\infty)\times \R.
\end{align}
A simple computation reveals that this extension also satisfies the equation~\eqref{e.Phi_nu_eqn} on $[\nu_\s^{-1}(1),\infty)\times \R$.
We call $\Phi_{\nu_\s}:\R_+\times\R\to\R$ the \emph{Parisi PDE solution} associated with $\nu_\s \in \mcl P_\infty(\R_+)$.
If $\nu_\s$ is finitely supported, its quantile path takes finitely many values and~\eqref{e.soft-discrete-cascade} expresses $\psi_\s(\nu_\s)$ through a discrete cascade. The classical cascade recursion is exactly the Cole--Hopf recursion for~\eqref{e.Phi_nu_eqn}, and therefore gives
\begin{align}\label{e.hatpsi=Phi}
    \psi_\s(\nu_\s) = -\Phi_{\nu_\s}(0,0).
\end{align}
The general case at $\nu_\s\in\mcl P_\infty(\R_+)$ follows from standard approximation. We refer to \cite{auffinger2015parisi,chen2023parisi} for details.

The following is~\cite[Lemma~3.2]{chen2025convex}.
\begin{lemma}[Concavity of $\psi_\s$]
\label{l.psi is concave}
The function $\psi_\s:\mcl P_1(\R_+)\to \R$ is concave; that is, for every $\nu_\s, \nu'_\s \in \mcl P_1(\R_+)$ and $\lambda \in [0,1]$, we have $\psi_\s((1-\lambda)\nu_\s + \lambda \nu'_\s) \geq (1-\lambda)\psi_\s(\nu_\s) + \lambda\psi_\s(\nu'_\s)$.

The restriction of $\psi_\s$ to $\mcl P_\infty(\R_+)$ is strictly concave; that is, for every distinct $\nu_\s, \nu'_\s \in \mcl P_\infty(\R_+)$ and $\lambda \in (0,1)$, we have $\psi_\s((1-\lambda)\nu_\s + \lambda \nu'_\s) > (1-\lambda)\psi_\s(\nu_\s) + \lambda\psi_\s(\nu'_\s)$.
\end{lemma}

The following combines~\cite[Lemmas~3.3 and 3.4]{chen2025convex}. We also record the adjoint representation of the derivative, in the form used below.

\begin{lemma}[Derivative of $\psi_\s$]
\label{l.d/dpsi=}
Let $\nu_\s,\nu'_\s\in \mcl P_1(\R_+)$ and let $\nu_{\s,\eps} = (1-\eps) \nu_\s + \eps \nu'_\s$ for $\eps\in [0,1]$. We have
\begin{align}\label{e.l.d/dpsi=}
    \frac{\d}{\d\eps}\psi_\s(\nu_{\s,\eps}) \big|_{\eps=0} = \int_0^\infty \chi_{\nu_\s}(t) \d (\nu'_\s-\nu_\s)(t)
\end{align}
for an increasing, $1$-Lipschitz, and convex function $\chi_{\nu_\s}:\R_+\to\R$ with $\chi_{\nu_\s}(0)=0$.

If $\nu_\s\in\mcl P_\infty(\R_+)$, this representative may be chosen as follows. Let $\Phi_{\nu_\s}$ be the solution of the Parisi PDE in \eqref{e.Phi_nu_eqn}--\eqref{e.Phi_nu_trivial}. Let $u_{\nu_\s}(t,\d x)$ be the solution of the forward adjoint equation
\begin{equation}\label{e.soft-adjoint-equation}
    \partial_t u_{\nu_\s}
    =\partial_x^2 u_{\nu_\s}
      -2\partial_x\left(\nu_\s(t)\partial_x\Phi_{\nu_\s}(t,x)u_{\nu_\s}\right),
    \qquad
    u_{\nu_\s}(0,\d x)=\delta_0(\d x).
\end{equation}
Then
\begin{equation}\label{e.soft-derivative-adjoint-representation}
    \chi_{\nu_\s}(t)
    =\int_0^t\int_\R \left(\partial_x\Phi_{\nu_\s}(r,x)\right)^2u_{\nu_\s}(r,\d x)\,\d r,
    \qquad t\ge0.
\end{equation}
In particular, its right derivative at $0$ is given by
\begin{equation}\label{e.soft-boundary-derivative-adjoint}
    \chi_{\nu_\s}'(0+)=\left(\partial_x\Phi_{\nu_\s}(0,0)\right)^2.
\end{equation}
\end{lemma}

\subsection{Properties of \texorpdfstring{$\psi_d$}{ψ\_d} for~(\ref{e.spherical_P_N})}

Unlike the soft-spin setting in the previous subsection, the spherical scalar component has an explicit formula. In the $\s$-th species, the scalar external field is $h_\s$. For $h\in\R$, $\nu\in\mcl P_\infty(\R_+)$, and any $T\ge\max\supp\nu$, we define
\begin{equation}\label{e.scalar-psi}
\begin{aligned}
&\psi_{\mathrm{sph},h}(\nu)
\\
&:=
\sup_{b>2\int_0^T\nu([0,u])\,\d u}\bigg\{T-\frac12\bigg(b-1-\log b
+\frac{h^2}{b-2\int_0^T\nu([0,u])\,\d u}
+2\int_0^T\frac{\d r}{b-2\int_r^T\nu([0,u])\,\d u}\bigg)\bigg\}.
\end{aligned}
\end{equation}
When $h$ is fixed, we often suppress it from the notation and write $\psi_{\mathrm{sph}}=\psi_{\mathrm{sph},h}$; when the field has to be emphasized, as in Lemma~\ref{l.spherical-field-absorption} below, we write $\psi_{\mathrm{sph},h}$. By~\cite[Proposition~2.11]{chen2026spherical}, for~\eqref{e.spherical_P_N}, we have
\begin{equation}\label{e.psi_d(nu_d)=sph}
    \psi_\s(\nu_\s)=\psi_{\mathrm{sph},h_\s}(\nu_\s),
    \qquad \s\in\sS.
\end{equation}
The infimum formula for $T-\psi_{\mathrm{sph},0}(\nu)$ was originally proved in~\cite[Proposition~3.1]{tal.sph}. Here, the sign change is due to the additional minus sign in~\eqref{e.def.FN.delta0}, and $T$ arises from the same kind of correction term as $-Nt\xi(R_N(\sigma,\sigma))$ in~\eqref{e.def.FN.delta0}. The extension from compactly supported measures to $\mcl P_1(\R_+)$ is obtained by the $W_1$-Lipschitz estimate in Lemma~\ref{l.scalar-derivative} below. The content of Lemma~\ref{l.finite-horizon}, the Lipschitz estimate and the characterization of $c_\nu$ in Lemma~\ref{l.scalar-derivative}, and Lemma~\ref{l.convex_hat_psi_sph} can also be found, in the language of paths, in~\cite[Lemmas~2.4, 2.5 and~2.9 and Proposition~2.8]{chen2026spherical}.

\begin{lemma}\label{l.finite-horizon}
Let $\nu\in\mcl P_\infty(\R_+)$ and let $T\ge\max\supp\nu$. For fixed $h$, the right side of \eqref{e.scalar-psi} does not depend on the choice of $T$. The supremum is attained at a unique point $b_{\nu,T}=b_{\nu,T,h}$, which satisfies
\begin{equation}\label{e.scalar-first-order}
\frac{h^2}{\left(b_{\nu,T}-2\int_0^T\nu([0,u])\,\d u\right)^2}
+2\int_0^T\frac{\d r}{\left(b_{\nu,T}-2\int_r^T\nu([0,u])\,\d u\right)^2}=1-\frac1{b_{\nu,T}}.
\end{equation}
Moreover, if $T'=T+\Delta$, then $b_{\nu,T'}=b_{\nu,T}+2\Delta$.
\end{lemma}

\begin{proof}
Let $\Gamma_{\nu,T}(b)$ denote the expression inside the braces in \eqref{e.scalar-psi}. The domain is the open interval $(2\int_0^T\nu([0,u])\,\d u,\infty)$. On this interval,
\begin{equation}\label{e.scalar-b-second}
\partial_b^2\Gamma_{\nu,T}(b)=-\frac1{2b^2}-\frac{h^2}{\left(b-2\int_0^T\nu([0,u])\,\d u\right)^3}-2\int_0^T\frac{\d r}{\left(b-2\int_r^T\nu([0,u])\,\d u\right)^3}<0.
\end{equation}
Also $\Gamma_{\nu,T}(b)\to-\infty$ at the two ends of the domain, with the evident interpretation when $T=0$. Hence the maximizer exists and is unique. The identity \eqref{e.scalar-first-order} is the first-order condition $\partial_b\Gamma_{\nu,T}(b_{\nu,T})=0$.

It remains to check independence of $T$. Let $T'=T+\Delta$ and $b'=b+2\Delta$. For $0\le r\le T$,
\begin{equation}\label{e.T-shift-denominator}
b'-2\int_r^{T'}\nu([0,u])\,\d u=b-2\int_r^T\nu([0,u])\,\d u,
\end{equation}
while for $T\le r\le T'$ 
we have 
\begin{equation*}
    b' - 2 \int_r^{T'} \nu([0,u]) \d u = b' - 2(T'-r).
\end{equation*}
Therefore, 
\begin{equation*}
    2 \int_0^{T'} \frac{\d r}{b' - 2 \int_r^{T'} \nu([0,u]) \d u} = 2 \int_0^T \frac{\d r}{b - 2 \int_r^T \nu([0,u]) \d u } + \log b' - \log b,
\end{equation*}
and substitution in \eqref{e.scalar-psi} gives $\Gamma_{\nu,T'}(b+2\Delta)=\Gamma_{\nu,T}(b)$. This proves both the independence of $T$ and the transformation rule for the maximizer.
\end{proof}

\begin{lemma}[Derivative and Lipschitz continuity]\label{l.scalar-derivative}
The function in \eqref{e.scalar-psi} is $1$-Lipschitz on $\mcl P_\infty(\R_+)$ for the Wasserstein-$1$ distance and has a unique $1$-Lipschitz extension to $\mcl P_1(\R_+)$, still denoted by $\psi_{\mathrm{sph}}$.

For $\nu\in\mcl P_1(\R_+)$, we set $m_\nu=\int_0^\infty y\,\d\nu(y)$. There is a unique $c_\nu>-2m_\nu$ such that
\begin{equation}\label{e.scalar-c-equation}
\frac{h^2}{(c_\nu+2m_\nu)^2}
+2\int_0^\infty\frac{\d r}{\left(c_\nu+2\int_0^\infty(y\vee r)\,\d\nu(y)\right)^2}=1.
\end{equation}
We define, for every $x\in\R_+$,
\begin{equation}\label{e.chi-definition}
\chi_\nu(x)=\frac{h^2x}{(c_\nu+2m_\nu)^2}
+2\int_0^x\int_0^u\frac{\d r\,\d u}{\left(c_\nu+2\int_0^\infty(y\vee r)\,\d\nu(y)\right)^2}.
\end{equation}
Then, for every $\nu,\nu'\in\mcl P_1(\R_+)$,
\begin{equation}\label{e.directional-derivative}
\frac{\d}{\d s}\Big|_{s=0}\psi_{\mathrm{sph}}((1-s)\nu+s\nu')=\int_{\R_+}\chi_\nu\,\d(\nu'-\nu).
\end{equation}
Moreover, for every $x\in\R_+$,
\begin{align}
\chi_\nu'(x)&=\frac{h^2}{(c_\nu+2m_\nu)^2}+2\int_0^x\frac{\d r}{\left(c_\nu+2\int_0^\infty(y\vee r)\,\d\nu(y)\right)^2},\label{e.chi-prime}\\
\chi_\nu''(x)&=\frac2{\left(c_\nu+2\int_0^\infty(y\vee x)\,\d\nu(y)\right)^2}.\label{e.chi-second}
\end{align}
In particular, $\chi_\nu(0)=0$, and $\chi_\nu$ is increasing, convex, and $1$-Lipschitz. The extension $\psi_{\mathrm{sph}}$ is increasing for the stochastic order.
\end{lemma}

\begin{proof}
For $\nu\in\mcl P_1(\R_+)$ and $c>-2m_\nu$, let the left side of \eqref{e.scalar-c-equation}, with $c$ in place of $c_\nu$, be $K_\nu(c)$. It is continuous and strictly decreasing in $c$, and it tends to $0$ as $c\to+\infty$. To see its behavior at the other endpoint, we write $c=-2m_\nu+\delta$. Since
\begin{equation*}
\int_0^\infty(y\vee r)\,\d\nu(y)-m_\nu
=\int_0^\infty(r-y)_+\,\d\nu(y)\le r,
\end{equation*}
the integral term in $K_\nu(-2m_\nu+\delta)$ is at least $1/\delta$. Thus $K_\nu(c)\to+\infty$ as $c\downarrow-2m_\nu$, which proves the existence and uniqueness of $c_\nu$.

Suppose now that $\nu\in\mcl P_\infty(\R_+)$ and $T\ge\max\supp\nu$. For $0\le r\le T$, integration by parts gives
\begin{equation}\label{e.scalar-compact-denominator}
c+2\int_0^\infty(y\vee r)\,\d\nu(y)
=c+2T-2\int_r^T\nu([0,u])\,\d u.
\end{equation}
For $c=b_{\nu,T}-2T$, the first-order condition \eqref{e.scalar-first-order} and
\begin{equation*}
2\int_T^\infty\frac{\d r}{(c+2r)^2}=\frac1{b_{\nu,T}}
\end{equation*}
show that $K_\nu(c)=1$. Hence
\begin{equation}\label{e.scalar-c-compact}
c_\nu=b_{\nu,T}-2T.
\end{equation}

We choose $T$ containing the supports of $\nu$ and $\nu'$, and set $\nu_s=(1-s)\nu+s\nu'$. By the envelope theorem applied to \eqref{e.scalar-psi},
\begin{align}
\frac{\d}{\d s}\Big|_{s=0}\psi_{\mathrm{sph}}(\nu_s)&=-\frac{h^2\int_0^T(\nu'([0,u])-\nu([0,u]))\,\d u}{\left(b_{\nu,T}-2\int_0^T\nu([0,u])\,\d u\right)^2} -2\int_0^T\frac{\int_r^T(\nu'([0,u])-\nu([0,u]))\,\d u}{\left(b_{\nu,T}-2\int_r^T\nu([0,u])\,\d u\right)^2}\,\d r\label{e.derivative-finite-first}\\
&=-\int_0^T(\nu'([0,u])-\nu([0,u]))\chi_\nu'(u)\,\d u\stackrel{\mathrm{IBP}}{=}\int_{\R_+}\chi_\nu\,\d(\nu'-\nu),\label{e.derivative-finite-second}
\end{align}
where \eqref{e.scalar-compact-denominator}--\eqref{e.scalar-c-compact} identify the derivative of \eqref{e.chi-definition} with the finite-horizon expression. This proves \eqref{e.directional-derivative} for compactly supported measures. Differentiating \eqref{e.chi-definition} gives \eqref{e.chi-prime}--\eqref{e.chi-second}, and \eqref{e.scalar-c-equation} gives $0\le\chi_\nu'\le1$.

For compactly supported $\nu,\nu'$, we apply \eqref{e.directional-derivative} along $\nu_s=(1-s)\nu+s\nu'$. Since $\chi_{\nu_s}$ is $1$-Lipschitz, Kantorovich--Rubinstein duality gives $|\frac{\d}{\d s}\psi_{\mathrm{sph}}(\nu_s)|\le W_1(\nu,\nu')$. Integrating in $s$ proves the Lipschitz estimate on $\mcl P_\infty(\R_+)$. Since compactly supported measures are dense in $\mcl P_1(\R_+)$ for $W_1$, the extension is unique.

It remains to prove \eqref{e.directional-derivative} for arbitrary measures in $\mcl P_1(\R_+)$. We first record the continuity of the derivative representative. If $\nu_n\to\nu$ in $W_1$, then $m_{\nu_n}\to m_\nu$ and
\begin{equation}\label{e.scalar-max-W1}
\sup_{r\ge0}\left|\int_0^\infty(y\vee r)\,\d(\nu_n-\nu)(y)\right|\le W_1(\nu_n,\nu).
\end{equation}
We fix $\delta\in(0,c_\nu+2m_\nu)$. Strict monotonicity gives $K_\nu(c_\nu-\delta)>1>K_\nu(c_\nu+\delta)$. By \eqref{e.scalar-max-W1} and dominated convergence, the same inequalities hold with $\nu_n$ in place of $\nu$ for all sufficiently large $n$. Hence $c_\nu-\delta<c_{\nu_n}<c_\nu+\delta$, and therefore $c_{\nu_n}\to c_\nu$. Equations \eqref{e.chi-definition}--\eqref{e.chi-prime} then give
\begin{equation}\label{e.scalar-chi-continuity}
\lim_{n\to\infty}\|\chi_{\nu_n}-\chi_\nu\|_{C^1([0,R])}=0,
\qquad R<+\infty.
\end{equation}

Let $\tau_M(y)=y\wedge M$, $\nu^M=(\tau_M)_\#\nu$, $\nu'^M=(\tau_M)_\#\nu'$, and
\begin{equation*}
\nu_s=(1-s)\nu+s\nu',
\qquad
\nu_s^M=(1-s)\nu^M+s\nu'^M.
\end{equation*}
The compactly supported case gives
\begin{equation}\label{e.scalar-integrated-derivative}
\psi_{\mathrm{sph}}(\nu_s^M)-\psi_{\mathrm{sph}}(\nu^M)
=\int_0^s\int_{\R_+}\chi_{\nu_r^M}\,\d(\nu'^M-\nu^M)\,\d r.
\end{equation}
For each $r\in[0,1]$, we have $\nu_r^M\to\nu_r$ in $W_1$. By \eqref{e.scalar-chi-continuity}, the normalization $\chi_{\nu_r^M}(0)=0$, and the uniform $1$-Lipschitz bound,
\begin{equation*}
\lim_{M\to\infty}\int_{\R_+}\chi_{\nu_r^M}\,\d(\nu'^M-\nu^M)
=\int_{\R_+}\chi_{\nu_r}\,\d(\nu'-\nu).
\end{equation*}
The absolute values of these integrals are bounded by $W_1(\nu^M,\nu'^M)\le W_1(\nu,\nu')$. We may therefore let $M\to\infty$ in \eqref{e.scalar-integrated-derivative} to obtain
\begin{equation}\label{e.scalar-integrated-derivative-P1}
\psi_{\mathrm{sph}}(\nu_s)-\psi_{\mathrm{sph}}(\nu)
=\int_0^s\int_{\R_+}\chi_{\nu_r}\,\d(\nu'-\nu)\,\d r.
\end{equation}
As $r\downarrow0$, \eqref{e.scalar-chi-continuity} and the uniform $1$-Lipschitz bound show that the inner integral on the right converges to $\int\chi_\nu\,\d(\nu'-\nu)$. Dividing \eqref{e.scalar-integrated-derivative-P1} by $s$ and letting $s\downarrow0$ proves \eqref{e.directional-derivative} on $\mcl P_1(\R_+)$. If $\nu\le_{\mathrm{st}}\nu'$, the right side of \eqref{e.scalar-integrated-derivative-P1} is nonnegative because every $\chi_{\nu_r}$ is increasing. This proves stochastic monotonicity of the extension.
\end{proof}

\begin{lemma}[Concavity]\label{l.scalar-concavity}
For each fixed $h\in\R$, the function $\psi_{\mathrm{sph},h}$ is concave on $\mcl P_1(\R_+)$ and strictly concave on $\mcl P_\infty(\R_+)$. Moreover, $\psi_{\mathrm{sph},0}(\delta_0)=0$.
\end{lemma}

\begin{proof}
We fix a common $T$ containing the supports of two compactly supported measures. For the duration of this proof, we write $D_\nu(r)=2\int_r^T\nu([0,u])\,\d u$ and
\begin{equation*}
    A_{\nu,T}(b)=\frac12\bigg(b-1-\log b+\frac{h^2}{b-D_\nu(0)}+2\int_0^T\frac{\d r}{b-D_\nu(r)}\bigg),
\end{equation*}
so that $\psi_{\mathrm{sph}}(\nu)=T-\inf_b A_{\nu,T}(b)$ by~\eqref{e.scalar-psi}. The map $\nu\mapsto D_\nu$ is affine, $z\mapsto z^{-1}$ is strictly convex on $(0,\infty)$, and $b\mapsto b-\log b$ is strictly convex. Consequently, $(\nu,b)\mapsto A_{\nu,T}(b)$ is jointly strictly convex: equality along a nontrivial segment first forces the two $b$-coordinates to agree and then forces $D_\nu$, hence $\nu$, to agree. Since the minimizing $b$ is unique by Lemma~\ref{l.finite-horizon}, the map $\nu\mapsto\inf_b A_{\nu,T}(b)$ is strictly convex. Formula \eqref{e.scalar-psi} proves strict concavity on $\mcl P_\infty(\R_+)$. Concavity on $\mcl P_1(\R_+)$ follows by approximating with the truncations $(x\mapsto x\wedge M)_\#\nu$ and using the $W_1$-continuity from Lemma~\ref{l.scalar-derivative}. Finally, when $h=0$ and $\nu=\delta_0$, the maximizer in \eqref{e.scalar-psi} is $b=2T+1$, and direct substitution gives $\psi_{\mathrm{sph},0}(\delta_0)=0$.
\end{proof}

Similar to~\eqref{e.hatpsi=}, for a one-dimensional path $\sq$, we define $\hat\psi_{\mathrm{sph},h}(\sq)=\psi_{\mathrm{sph},h}(\cL_\sq)$.

\begin{lemma}\label{l.convex_hat_psi_sph}
For each fixed $h\in\R$, the function $\sq\mapsto \hat\psi_{\mathrm{sph},h}(\sq)$ is convex.
\end{lemma}
\begin{proof}
By Lemma~\ref{l.scalar-derivative}, the map
$\sq\mapsto\hat\psi_{\mathrm{sph},h}(\sq)$ is continuous for the
$L^1$ topology on $\mcl Q_1$. 
It is therefore enough to prove convexity for finite-step paths, since such
paths are dense in $\mcl Q_1$.

We fix a partition
\begin{equation*}
    0=m_0<m_1<\cdots<m_k<m_{k+1}=1
\end{equation*}
of $[0,1)$, and consider a finite-step path of the form
\begin{equation*}
    \sq(r)=x_i\qquad\text{for }r\in[m_i,m_{i+1}),\quad 0\le i\le k,
\end{equation*}
where $0\le x_0\le\cdots\le x_k$; we allow equal adjacent values, since this is what happens after refining partitions. We set
\begin{equation*}
    t_0=x_0,
    \qquad t_i=x_i-x_{i-1}\quad(1\le i\le k),
    \qquad T=x_k=\sum_{i=0}^k t_i.
\end{equation*}
For $\nu=\cL_\sq$, the distribution function $u\mapsto\nu([0,u])$ is equal
to $m_i$ on the interval $[x_{i-1},x_i)$ for $1\le i\le k$, and is equal
to $0=m_0$ on $[0,x_0)$. Hence
\begin{equation*}
    C_\sq:=\int_0^T\nu([0,u])\,\d u=
    \sum_{i=0}^k m_i t_i.
\end{equation*}
In the supremum in~\eqref{e.scalar-psi}, we write
\begin{equation*}
    \ell_0=b-2C_\sq>0,
    \qquad
    R_i=\ell_0+2\sum_{\ell=0}^{i-1}m_\ell t_\ell,
    \qquad 0\le i\le k+1.
\end{equation*}
Then $R_0=R_1=\ell_0$ and $R_{k+1}=b$. Moreover, for
$u\in[x_{i-1},x_i)$, the denominator in the last integral in
\eqref{e.scalar-psi} is
\begin{equation*}
    b-2\int_u^T\nu([0,v])\,\d v
    =\ell_0+2\int_0^u\nu([0,v])\,\d v.
\end{equation*}
Therefore
\begin{equation*}
    \int_0^T\frac{\d u}{b-2\int_u^T\nu([0,v])\,\d v}
    =\frac{t_0}{\ell_0}
    +\sum_{i=1}^k\frac{\log R_{i+1}-\log R_i}{2m_i}.
\end{equation*}
Substituting this identity into~\eqref{e.scalar-psi} gives
\begin{equation*}
    \hat\psi_{\mathrm{sph},h}(\sq)=\sup_{\ell_0>0}\{-J_{\ell_0,h}(t)\},
\end{equation*}
where $t=(t_0,\ldots,t_k)$ and
\begin{equation*}
\begin{aligned}
J_{\ell_0,h}(t)= {}&
    \frac{h^2}{2\ell_0}
    +\frac{t_0}{\ell_0}
    +\sum_{i=1}^k\frac{\log R_{i+1}-\log R_i}{2m_i}
    +\frac12(R_{k+1}-1-\log R_{k+1})
    -\sum_{i=0}^k t_i .
\end{aligned}
\end{equation*}
If $k=0$, then, for fixed $\ell_0$, the function
$-J_{\ell_0,h}$ is affine in $t_0$, and the supremum over $\ell_0>0$ is
convex. We now assume that $k\ge1$.

For fixed $\ell_0>0$, the term $h^2/(2\ell_0)$ is independent of $t$, and
each $R_j$ is a positive affine function of $t$. Collecting the logarithmic
terms in $J_{\ell_0,h}$ gives
\begin{equation*}
\begin{aligned}
J_{\ell_0,h}(t)= {}&
    \sum_{j=2}^k\left(\frac1{2m_{j-1}}-\frac1{2m_j}\right)\log R_j
    +\left(\frac1{2m_k}-\frac12\right)\log R_{k+1}
    +\text{affine terms in }t .
\end{aligned}
\end{equation*}
The coefficients displayed above are nonnegative, because
$0<m_1<\cdots<m_k<1$. Since the logarithm is concave and each $R_j$ is
positive and affine in $t$, the function $J_{\ell_0,h}$ is concave in $t$.
Thus $-J_{\ell_0,h}$ is convex in $t$, and taking the supremum over
$\ell_0>0$ preserves convexity.

This proves convexity for finite-step paths that are constant on the fixed
partition. Any two finite-step paths admit a common refinement of their jump
partitions, so the preceding argument gives convexity for arbitrary
finite-step paths. The $L^1$-continuity at the beginning of the proof then
extends the convexity to all of $\mcl Q_1$.
\end{proof}

We record a biconjugation statement on $\mcl Q_\infty^D$. Besides convexity and continuity, it uses monotonicity with respect to the dual cone
\begin{align}\label{e.Q2-dual}
    (\mcl Q_2^D)^*:=\left\{z\in L^2([0,1);\R^D):
    \la z,\mathsf u\ra_{L^2}\ge0\ \text{for every }\mathsf u\in\mcl Q_2^D\right\}.
\end{align}

\begin{lemma}[Biconjugation on the monotone path cone]
\label{l.HL-Hopf-biconjugate}
Assume that the function $\sq'\mapsto\hat\psi(\sq')$ is convex on $\mcl Q_\infty^D$. For every $\sq''\in\mcl Q_\infty^D$, we have
\begin{equation}
\label{e.HL-Hopf-biconjugate}
    \hat\psi(\sq'')=\sup_{\sp\in\mcl Q_\infty^D}\left\{\la\sq'',\sp\ra_{L^2}-\hat\psi^*(\sp)\right\}.
\end{equation}
\end{lemma}

\begin{proof}
The inequality $\ge$ follows from the definition~\eqref{e.cs.psi_conjugate}. We prove the reverse inequality.
We first check dual-cone monotonicity (for~\eqref{e.spherical_P_N}, this is~\cite[Lemma~5.1]{chen2026spherical}). Let $\sq^0,\sq^1\in\mcl Q_2^D$ satisfy $\sq^1-\sq^0\in(\mcl Q_2^D)^*$. We set $\nu^i:=\cL_{\sq^i}$. The concavity tangent inequality at $\nu^1$ from Proposition~\ref{p.multispecies-properties}, followed by convexity of each $\chi_{\nu^1_\s}$, gives
\begin{align*}
    \hat\psi(\sq^1)-\hat\psi(\sq^0)
    &\ge\sum_{\s\in\sS}\lambda_{\infty,\s}\int_0^1
      \left(\chi_{\nu^1_\s}(\sq^1_\s(r))-\chi_{\nu^1_\s}(\sq^0_\s(r))\right)\,\d r\\
    &\ge\sum_{\s\in\sS}\lambda_{\infty,\s}\int_0^1
      \chi_{\nu^1_\s}'(\sq^0_\s(r)+)(\sq^1_\s(r)-\sq^0_\s(r))\,\d r\ge0.
\end{align*}
The last inequality holds because the right derivatives are nonnegative, nondecreasing, and bounded by $1$, so the path with coordinates $\lambda_{\infty,\s}\chi_{\nu^1_\s}'(\sq^0_\s+)$ belongs to $\mcl Q_2^D$.

Let us explain the finite-dimensional approximation in the notation of the present paper. 
For a partition $j=(t_1,\ldots,t_n)$ of $[0,1)$ with $0=t_0<t_1<\cdots<t_n=1$, the projection in \cite[Equations~(3.4)--(3.5)]{chen2022hamilton} is the conditional expectation
\begin{equation}
\label{e.HL-Hopf-partition-projection}
    \sq^{(j)}(r)=\sum_{k=1}^n\1_{[t_{k-1},t_k)}(r)\frac{1}{t_k-t_{k-1}}\int_{t_{k-1}}^{t_k}\sq(u)\,\d u.
\end{equation}
The corresponding finite cone $\mcl C^j$ is the set of paths of the form~\eqref{e.HL-Hopf-partition-projection}; equivalently, after identifying such a path with $(x_1,\ldots,x_n)\in(\R_+^D)^n$, it is the finite-dimensional cone $0\le x_1\le\cdots\le x_n$, with the inner product inherited from $L^2$. Since $\hat\psi$ is convex by assumption and continuous on bounded subsets by Proposition~\ref{p.multispecies-properties}, its restriction to each finite cone is convex and lower semicontinuous. 
The same argument on finite-step paths shows that it is $(\mcl C^j)^*$-increasing, since the derivative path used above then also belongs to $\mcl C^j$.
Therefore \cite[Proposition~B.1]{chen2022hamilton} gives, on each finite cone,
\begin{equation}
\label{e.HL-Hopf-finite-biconjugate}
    \hat\psi(\sq''^{(j)})=\sup_{\sp\in\mcl C^j}\inf_{\sq'\in\mcl C^j}\left\{\hat\psi(\sq')+\la\sq''^{(j)}-\sq',\sp\ra_{L^2}\right\}.
\end{equation}
This is the finite-dimensional Hopf formula appearing in the hypothesis of \cite[Proposition~3.14]{chen2022hamilton} with $t=0$ and $\mathsf H=0$. Along a generating sequence of partitions, $\sq''^{(j)}\to\sq''$ in $L^1$. Since all these paths are bounded by the same constant, this convergence is also in $L^2$, because
\begin{equation}
\label{e.HL-Hopf-L1-L2}
    \|\sq''^{(j)}-\sq''\|_{L^2}^2\le 2M\|\sq''^{(j)}-\sq''\|_{L^1}
\end{equation}
whenever the Euclidean norms of $\sq''^{(j)}(r)$ and $\sq''(r)$ are at most $M$ for a.e.\ $r$; a uniform such bound is preserved by conditional expectation. The $W_1$-continuity from Proposition~\ref{p.multispecies-properties} gives $\hat\psi(\sq''^{(j)})\to\hat\psi(\sq'')$. Thus \cite[Proposition~3.14 and Remark~3.15]{chen2022hamilton} yield the path-cone identity
\begin{equation}
\label{e.HL-Hopf-path-biconjugate}
    \hat\psi(\sq'')=\sup_{\sp\in\mcl Q_\infty^D}\inf_{\sq'\in\mcl Q_\infty^D}\left\{\hat\psi(\sq')+\la\sq''-\sq',\sp\ra_{L^2}\right\}.
\end{equation}
The inner infimum in~\eqref{e.HL-Hopf-path-biconjugate} is $\la\sq'',\sp\ra_{L^2}-\hat\psi^*(\sp)$ by~\eqref{e.cs.psi_conjugate}. This proves~\eqref{e.HL-Hopf-biconjugate}.
\end{proof}

The next lemma shows that, for~\eqref{e.spherical_P_N}, the external field can be absorbed into a translation of the path $\sq$. Heuristically, this can be understood from the definition of the enriched free energy in Appendix~\ref{s.def.enriched}. For each $\s\in\sS$, adding the constant $h_\s^2/2$ to $\sq_\s$ amounts to adding to the Hamiltonian in~\eqref{e.H^t,q_N=} the random field $h_\s\sum_{n\in I_{N,\s}}z_n\sigma_n$, where $(z_n)_{n\in I_{N,\s}}$ are independent standard Gaussian random variables, together with the constant $-N\lambda_{N,\s}h_\s^2/2$. Since the model is invariant under rotations of $(\sigma_n)_{n\in I_{N,\s}}$, the free energy does not change if we replace this random field by the deterministic field $h_\s\sum_{n\in I_{N,\s}}\sigma_n$ multiplied by $\big(|I_{N,\s}|^{-1}\sum_{n\in I_{N,\s}}z_n^2\big)^{1/2}$, and this factor converges to $1$ as $N$ tends to infinity.

\begin{lemma}\label{l.spherical-field-absorption} 
For~\eqref{e.spherical_P_N}, let $\hat\psi_h$ denote the initial condition corresponding to the external field $h$, and let $\mathrm{CS}_h(t,\sq)$ and $\mathrm{Hopf}_h(t,\sq)$ denote the values of~\eqref{e.C-S} and~\eqref{e.Hopf}, respectively, with external field $h$. Then, for every $\sq\in\mcl Q_\infty^D$ and $t\ge0$,
\begin{align}
    \hat\psi_h(\sq)
    &=\hat\psi_0\left(\sq+\tfrac{h^{\odot 2}}{2}\right)
    -\tfrac12\lambda_\infty\cdot h^{\odot 2},
    \label{e.spherical-field-absorption-psi}\\
    \mathrm{CS}_h(t,\sq)
    &=\mathrm{CS}_0\left(t,\sq+\tfrac{h^{\odot 2}}{2}\right)
    -\tfrac12\lambda_\infty\cdot h^{\odot 2},
    \label{e.spherical-field-absorption-CS}\\
    \mathrm{Hopf}_h(t,\sq)
    &=\mathrm{Hopf}_0\left(t,\sq+\tfrac{h^{\odot 2}}{2}\right)
    -\tfrac12\lambda_\infty\cdot h^{\odot 2}.
    \label{e.spherical-field-absorption-Hopf}
\end{align}
\end{lemma}

\begin{proof}
We first prove~\eqref{e.spherical-field-absorption-psi}. In the scalar formula~\eqref{e.scalar-psi}, let $\nu_h$ be the translation of $\nu$ by $h^2/2$. If $T\ge\max\supp\nu$, then $T+h^2/2\ge\max\supp\nu_h$ and
\begin{equation*}
    \nu_h([0,u])=
    \begin{cases}
        0,&0\le u<h^2/2,\\
        \nu([0,u-h^2/2]),&u\ge h^2/2.
    \end{cases}
\end{equation*}
Consequently, for every admissible $b$,
\begin{align*}
&2\int_0^{T+h^2/2}\frac{\d r}{b-2\int_r^{T+h^2/2}\nu_h([0,u])\,\d u}=\frac{h^2}{b-2\int_0^T\nu([0,u])\,\d u}
+2\int_0^T\frac{\d r}{b-2\int_r^T\nu([0,u])\,\d u}.
\end{align*}
Substitution in~\eqref{e.scalar-psi} yields $\psi_{\mathrm{sph},0}(\nu_h)=\psi_{\mathrm{sph},h}(\nu)+h^2/2$ for compactly supported $\nu$, and the $W_1$-continuity from Lemma~\ref{l.scalar-derivative} extends the identity to $\mcl P_1(\R_+)$. Summing over the species using~\eqref{e.decomp.psi} gives~\eqref{e.spherical-field-absorption-psi}.

We next prove~\eqref{e.spherical-field-absorption-CS}. For every admissible pair $(\zeta,\Phi)$, integration by parts and the quantile representation give
\begin{equation}\label{e.spherical-field-absorption-delta}
    \Delta_{\zeta,\Phi}^\s(0)
    +\int_0^1\Phi_\s(Q_\zeta(r))\,\d r
    =1,
    \qquad \s\in\sS.
\end{equation}
The field-dependent part of $\mathscr B_t$ is $\frac12\sum_\s\lambda_{\infty,\s}h_\s^2\Delta_{\zeta,\Phi}^\s(0)$, whereas~\eqref{e.spherical-field-absorption-delta} implies
\begin{equation*}
    \mathscr L_{\sq+h^{\odot 2}/2}(\zeta,\Phi)
    =\mathscr L_\sq(\zeta,\Phi)
    +\tfrac12\lambda_\infty\cdot h^{\odot 2}
    -\frac12\sum_{\s\in\sS}\lambda_{\infty,\s}h_\s^2\Delta_{\zeta,\Phi}^\s(0).
\end{equation*}
Thus the objective in~\eqref{e.C-S} at $(h,\sq)$ is the objective with $h=0$ at $\sq+h^{\odot 2}/2$ minus $\frac12\lambda_\infty\cdot h^{\odot 2}$, pair by pair. Taking the supremum proves~\eqref{e.spherical-field-absorption-CS}.

For~\eqref{e.spherical-field-absorption-Hopf}, we argue directly by convex duality.
The scalar Lipschitz estimate~\eqref{e.scalar-W1-Lipschitz} and~\eqref{e.decomp.psi} imply that $\hat\psi_0^*(\mathsf r)$ is finite only if $0\le\mathsf r\le\lambda_\infty$: otherwise, testing with large multiples of a terminal-interval indicator in one coordinate makes the conjugate infinite. The set of such monotone paths is compact in $L^2$ by Helly's theorem and dominated convergence. We claim that, for $\sp\in\mcl Q_\infty^D$,
\begin{align}\label{e.field-conj}
    \hat\psi_h^*(\sp)
    =\min_{\substack{\mathsf r\in\mcl Q_\infty^D\\
                     \mathsf r-\sp\in(\mcl Q_2^D)^*}}
    \left\{\hat\psi_0^*(\mathsf r)
    -\left\langle\tfrac{h^{\odot 2}}2,\mathsf r\right\rangle_{L^2}
    +\tfrac12\lambda_\infty\cdot h^{\odot 2}\right\}.
\end{align}
Indeed, denote the right side by $g(\sp)$, now for $\sp\in L^2$, with value $+\infty$ if there is no finite competitor. It is proper, convex, and lower semicontinuous; compactness of the containing path set and lower semicontinuity of $\hat\psi_0^*$ give lower semicontinuity and attainment whenever the value is finite. Writing $\sp=\mathsf r-z$ with $z\in(\mcl Q_2^D)^*$, its ordinary conjugate is
\begin{align*}
    g^*(\mathsf u)
    =\begin{cases}
      \hat\psi_0(\mathsf u+\tfrac{h^{\odot 2}}2)
        -\tfrac12\lambda_\infty\cdot h^{\odot 2}
        =\hat\psi_h(\mathsf u),&\mathsf u\in\mcl Q_2^D,\\
      +\infty,&\mathsf u\notin\mcl Q_2^D.
    \end{cases}
\end{align*}
Here we used the bipolar identity for the closed cone $\mcl Q_2^D$, Lemma~\ref{l.HL-Hopf-biconjugate}, and~\eqref{e.spherical-field-absorption-psi}. Biconjugation and the defining suprema extend from $\mcl Q_\infty^D$ to $\mcl Q_2^D$ by truncation and the $L^1$ continuity of $\hat\psi_h$. The ordinary Fenchel--Moreau theorem now proves~\eqref{e.field-conj}.

If $\mathsf r-\sp\in(\mcl Q_2^D)^*$, then
\begin{align*}
    \la\sq,\mathsf r\ra_{L^2}+t\int_0^1\xi(\mathsf r(r))\,\d r
    \ge \la\sq,\sp\ra_{L^2}+t\int_0^1\xi(\sp(r))\,\d r.
\end{align*}
Indeed, this follows by integrating the derivative along the segment from $\sp$ to $\mathsf r$: the path $\sq+t\nabla\xi((1-\theta)\sp+\theta\mathsf r)$ belongs to $\mcl Q_\infty^D$ for every $\theta\in[0,1]$, by~\eqref{e.model-covariance-expansion}. Thus~\eqref{e.field-conj} bounds the objective at $\sp$ by the translated objective at its minimizing $\mathsf r$. This proves the upper bound in~\eqref{e.spherical-field-absorption-Hopf}. Conversely, taking $\mathsf r=\sp$ in~\eqref{e.field-conj} gives the reverse bound after taking suprema.
\end{proof}

\section{Uniqueness of the optimizers for (Parisi): Proof of Theorem~\ref{t.uniq_Parisi}}
\label{s.uniq_Parisi}

In this section, we prove Theorem~\ref{t.uniq_Parisi}. As explained below its statement, it suffices to consider~\eqref{e.spherical_P_N}. The main step is the following proposition, which is the spherical counterpart of the variational statements in~\cite[Theorem~1.3 and Propositions~7.7--7.8]{chen2025convex}.

\begin{proposition}[Spherical case of the relaxed Parisi problem]
\label{p.sph-relaxed-parisi-unique}
Assume that $\xi$ is convex on $\R_+^D$ and that the reference measure is~\eqref{e.spherical_P_N}. Let $t>0$ and $\mu=\cL_\sq$ with $\sq\in\mcl Q_\infty^D$. Then
\begin{equation}\label{e.sph-relaxed-parisi-value}
\eqref{e.parisi}=\eqref{e.alt_parisi_1}=\eqref{e.Hopf-Lax}=\sup_{\nu\in\mcl P_\infty(\R_+^D)}\left\{\psi(\nu)-\mcl T_t(\mu,\nu)\right\}.
\end{equation}
Moreover, the supremum on the right side of~\eqref{e.sph-relaxed-parisi-value} admits a maximizer in $\mcl P_\infty^\upa(\R_+^D)$, and this maximizer is unique in $\mcl P_\infty^\upa(\R_+^D)$. The formulas~\eqref{e.alt_parisi_1} and~\eqref{e.Hopf-Lax} each have a unique maximizer, denoted by $\sq'$ and $\sq''$ respectively. These maximizers satisfy
\begin{equation}\label{e.uniq-qprime-qdoubleprime}
\sq''=\sq+\sq'.
\end{equation}
\end{proposition}

\begin{proof}
The argument is purely variational; in particular, it does not use~\eqref{e.limF_N=parisi}. For every $\eps\ge0$, we set $\xi_\eps(x):=\xi(x)+\frac\eps2|x|^2$, and we denote by $\theta_\eps$, $(t\xi_\eps)^*$, and $\mcl T^\eps_t$ the quantities defined in~\eqref{e.theta=}, \eqref{e.def.chi.*}, and~\eqref{e.T_t=} with $\xi$ replaced by $\xi_\eps$. We also set, for every $\sp\in\mcl Q_\infty^D$,
\begin{equation*}
    \mathscr P_\eps(\sp):=\hat\psi\Ll(\sq+t\nabla\xi_\eps(\sp)\Rr)-t\int_0^1\theta_\eps(\sp(s))\,\d s
    \qquad\text{and}\qquad
    V_\eps:=\sup_{\nu\in\mcl P_1(\R_+^D)}\left\{\psi(\nu)-\mcl T^\eps_t(\mu,\nu)\right\},
\end{equation*}
and we write $\sup\mathscr P_\eps:=\sup_{\sp\in\mcl Q_\infty^D}\mathscr P_\eps(\sp)$. When $\eps=0$, we drop the subscript $\eps$ from the notation; in particular, $\sup\mathscr P$ is the value of~\eqref{e.parisi}. Each function $\xi_\eps$ is of the form~\eqref{e.model-covariance-expansion}, and it is strongly convex on $\R_+^D$ when $\eps>0$.

\noindent\emph{Step 1.} We show that, for every $\eps>0$,
\begin{equation}\label{e.sph-strongly-convex}
    V_\eps=\sup_{\nu\in\mcl P_\infty^\upa(\R_+^D)}\left\{\psi(\nu)-\mcl T^\eps_t(\mu,\nu)\right\}=\sup\mathscr P_\eps,
\end{equation}
and that the last supremum is attained at some $\sp_\eps\in\mcl Q_\infty^D$ satisfying $|\sp_\eps|\le1$ on $[0,1)$. For~\eqref{e.P_N_soft}, this is~\cite[Proposition~7.1]{chen2025convex} applied with $\xi_\eps$ in place of $\xi$; the bound on $\sp_\eps$ follows from~\cite[(7.24)]{chen2025convex} and the approximation in Step~5 of the proof of~\cite[Proposition~7.1]{chen2025convex}. This proof, together with the results of~\cite[Sections~5 and~6 and Lemmas~7.2 and~7.4]{chen2025convex} on which it relies, uses the strong convexity of the covariance function and the structure~\eqref{e.model-covariance-expansion}, and it uses the function $\psi$ only through the following properties: $\psi$ is Lipschitz with respect to $W_1$ and concave on $\mcl P_1(\R_+^D)$, and, at every $\nu\in\mcl P_1(\R_+^D)$, its derivative is a function of the form~\eqref{e.multispecies-chi} whose components vanish at zero and are increasing, convex, and $1$-Lipschitz. (The monotonicity of $\psi$ used in Step~1 of the proof of~\cite[Proposition~7.1]{chen2025convex} can be derived from these properties, as noted there.) By Proposition~\ref{p.multispecies-properties}, these properties also hold for~\eqref{e.spherical_P_N}, and the claim follows.

\noindent\emph{Step 2.} We show that
\begin{equation}\label{e.sph-relaxed-chain}
    \eqref{e.parisi}\le\eqref{e.alt_parisi_1}\le\eqref{e.Hopf-Lax}\le\sup_{\nu\in\mcl P_\infty(\R_+^D)}\left\{\psi(\nu)-\mcl T_t(\mu,\nu)\right\}\le V.
\end{equation}
Since $\xi$ is convex and differentiable on $\R_+^D$, for every $x\in\R_+^D$, the supremum defining $(t\xi)^*(t\nabla\xi(x))$ in~\eqref{e.def.chi.*} is achieved at $x$, that is,
\begin{equation}\label{e.ttheta-fenchel-proof}
(t\xi)^*(t\nabla\xi(x))=tx\cdot\nabla\xi(x)-t\xi(x)\stackrel{\eqref{e.theta=}}{=}t\theta(x).
\end{equation}
For every $\sp\in\mcl Q_\infty^D$, we have $t\nabla\xi(\sp)\in\mcl Q_\infty^D$ by~\eqref{e.model-covariance-expansion}, and~\eqref{e.ttheta-fenchel-proof} shows that the value of $t\nabla\xi(\sp)$ in~\eqref{e.alt_parisi_1} is equal to the value of $\sp$ in~\eqref{e.parisi}. For every $\sq'\in\mcl Q_\infty^D$, the value of $\sq+\sq'\in\mcl Q_\infty^D$ in~\eqref{e.Hopf-Lax} is equal to the value of $\sq'$ in~\eqref{e.alt_parisi_1}. For every $\sq''\in\mcl Q_\infty^D$, the law of $(\sq(U),\sq''(U))$, with $U$ a uniform random variable on $[0,1]$, belongs to $\Pi(\mu,\cL_{\sq''})$, so the value of $\sq''$ in~\eqref{e.Hopf-Lax} is at most $\psi(\cL_{\sq''})-\mcl T_t(\mu,\cL_{\sq''})$. Since $\mcl P_\infty(\R_+^D)\subseteq\mcl P_1(\R_+^D)$, this proves~\eqref{e.sph-relaxed-chain}.

\noindent\emph{Step 3.} We show that all the inequalities in~\eqref{e.sph-relaxed-chain} are equalities, which proves~\eqref{e.sph-relaxed-parisi-value}. Let $\eps>0$. Since $\xi_\eps\ge\xi$ on $\R_+^D$, we have $(t\xi_\eps)^*\le(t\xi)^*$, and thus $\mcl T^\eps_t\le\mcl T_t$ and $V\le V_\eps$. By Proposition~\ref{p.multispecies-properties}, and since the law of $(\mathsf a(U),\mathsf b(U))$ is a coupling of $\cL_{\mathsf a}$ and $\cL_{\mathsf b}$, we have
\begin{equation}\label{e.sph-hatpsi-L1}
    \Ll|\hat\psi(\mathsf a)-\hat\psi(\mathsf b)\Rr|\le\int_0^1|\mathsf a(s)-\mathsf b(s)|_\lambda\,\d s,
    \qquad \mathsf a,\mathsf b\in\mcl Q_\infty^D.
\end{equation}
For every $\sp\in\mcl Q_\infty^D$, we have $\nabla\xi_\eps(\sp)=\nabla\xi(\sp)+\eps\sp$ and $\theta_\eps(\sp)=\theta(\sp)+\frac\eps2|\sp|^2$, so~\eqref{e.sph-hatpsi-L1} yields
\begin{equation*}
    \mathscr P_\eps(\sp)\le\mathscr P(\sp)+t\eps\int_0^1\sum_{\s\in\sS}\Ll(\lambda_{\infty,\s}\sp_\s(s)-\tfrac12\sp_\s(s)^2\Rr)\d s
    \le\mathscr P(\sp)+\frac{t\eps}2\sum_{\s\in\sS}\lambda_{\infty,\s}^2.
\end{equation*}
Combining this with $V\le V_\eps$ and~\eqref{e.sph-strongly-convex}, we obtain
\begin{equation}\label{e.sph-eps-sandwich}
    V\le V_\eps=\mathscr P_\eps(\sp_\eps)=\sup\mathscr P_\eps\le\sup\mathscr P+\frac{t\eps}2\sum_{\s\in\sS}\lambda_{\infty,\s}^2.
\end{equation}
Letting $\eps\to0$ gives $V\le\sup\mathscr P$, and therefore all the inequalities in~\eqref{e.sph-relaxed-chain} are equalities.

\noindent\emph{Step 4.} We show the existence of maximizers. Since the paths $\sp_\eps$ are increasing and bounded uniformly in~$\eps$, Helly's selection theorem gives a sequence $\eps_n\to0$ and a path $\sp\in\mcl Q_\infty^D$ such that $\sp_{\eps_n}\to\sp$ a.e.\ on $[0,1)$. By dominated convergence, $\nabla\xi_{\eps_n}(\sp_{\eps_n})$ converges to $\nabla\xi(\sp)$ in $L^1$, and $\int_0^1\theta_{\eps_n}(\sp_{\eps_n}(s))\,\d s$ converges to $\int_0^1\theta(\sp(s))\,\d s$, so~\eqref{e.sph-hatpsi-L1} gives that $\mathscr P_{\eps_n}(\sp_{\eps_n})$ converges to $\mathscr P(\sp)$. By~\eqref{e.sph-eps-sandwich} and the equality $V=\sup\mathscr P$, we also have that $\mathscr P_{\eps_n}(\sp_{\eps_n})$ converges to $\sup\mathscr P$, so $\sp$ is a maximizer of~\eqref{e.parisi}. By Steps~2 and~3, the paths $\sq':=t\nabla\xi(\sp)$ and $\sq'':=\sq+\sq'$ are maximizers of~\eqref{e.alt_parisi_1} and~\eqref{e.Hopf-Lax}, respectively, and $\cL_{\sq''}\in\mcl P_\infty^\upa(\R_+^D)$ is a maximizer of the right side of~\eqref{e.sph-relaxed-parisi-value}.

\noindent\emph{Step 5.} We show uniqueness. Since convex combinations of couplings are couplings, the mapping $\nu\mapsto\mcl T_t(\mu,\nu)$ is convex. If $\nu\neq\nu'$ are two maximizers in $\mcl P_\infty^\upa(\R_+^D)$ of the right side of~\eqref{e.sph-relaxed-parisi-value}, then this convexity and~\eqref{e.strict-monotone-concavity} with $s=\frac12$ show that $\frac12(\nu+\nu')\in\mcl P_\infty(\R_+^D)$ achieves a strictly larger value, which is a contradiction. If $\sq''$ is a maximizer of~\eqref{e.Hopf-Lax}, then by Step~2 and~\eqref{e.sph-relaxed-parisi-value}, the measure $\cL_{\sq''}\in\mcl P_\infty^\upa(\R_+^D)$ is a maximizer of the right side of~\eqref{e.sph-relaxed-parisi-value}, so $\cL_{\sq''}$, and hence $\sq''$, is uniquely determined. Finally, if $\sq'$ is a maximizer of~\eqref{e.alt_parisi_1}, then by Step~2 and~\eqref{e.sph-relaxed-parisi-value}, the path $\sq+\sq'$ is a maximizer of~\eqref{e.Hopf-Lax}, so $\sq'$ is unique and satisfies~\eqref{e.uniq-qprime-qdoubleprime}.
\end{proof}

\begin{proof}[Proof of Theorem~\ref{t.uniq_Parisi}]
We consider~\eqref{e.spherical_P_N}. Proposition~\ref{p.sph-relaxed-parisi-unique} gives the unique maximizers $\sq'$ and $\sq''$ of~\eqref{e.alt_parisi_1} and~\eqref{e.Hopf-Lax}, respectively, and gives the identity $\sq''=\sq+\sq'$.

It remains to identify the maximizers of~\eqref{e.parisi}. As shown in Step~2 of the proof of Proposition~\ref{p.sph-relaxed-parisi-unique}, for every $\sp\in\mcl Q_\infty^D$, the path $t\nabla\xi(\sp)$ belongs to $\mcl Q_\infty^D$, and its value in~\eqref{e.alt_parisi_1} is equal to the value of $\sp$ in~\eqref{e.parisi}. Since $\eqref{e.parisi}=\eqref{e.alt_parisi_1}$ by~\eqref{e.sph-relaxed-parisi-value}, a path $\sp\in\mcl Q_\infty^D$ is a maximizer of~\eqref{e.parisi} if and only if $t\nabla\xi(\sp)$ is a maximizer of~\eqref{e.alt_parisi_1}, that is, if and only if $t\nabla\xi(\sp)=\sq'$. This is the characterization in~\eqref{e.Parisi-fiber-statement}. Such a path exists by Step~4 of the proof of Proposition~\ref{p.sph-relaxed-parisi-unique}. If $\nabla\xi$ is injective on the range of the maximizers, then at most one path satisfies~\eqref{e.Parisi-fiber-statement}, and thus~\eqref{e.parisi} has a unique maximizer.
\end{proof}

\section{Equivalence between (Hopf) and (C--S): Proof of Theorem~\ref{t.CS=Hopf}}
\label{s.CS=Hopf-proof}

In this section, we prove Theorem~\ref{t.CS=Hopf} for~\eqref{e.spherical_P_N}. We write $\mcl Q^D(\lambda_\infty)$ for the set of paths $\sp\in\mcl Q_\infty^D$ satisfying $\sp(r)\in\prod_{\s\in\sS}[0,\lambda_{\infty,\s}]$ for every $r\in[0,1)$. The proof is a change of variables in the path $\sp$ in~\eqref{e.Hopf}. 

For the calculation below with $h=0$, for one-dimensional paths we use the notation
\begin{equation}\label{e.CS.Hopf.scalar-path-conjugate}
\hat\psi_{\mathrm{sph},0}^*(\sp):=\sup_{\sq\in\mcl Q_\infty}\left\{\la \sq,\sp\ra_{L^2}-\hat\psi_{\mathrm{sph},0}(\sq)\right\}.
\end{equation}

\begin{lemma}\label{l.CS.Hopf.psi*}
Let $\sp\in\mcl Q_\infty$ be one-dimensional. If $0\le\sp\le1$, then
\begin{equation}\label{e.CS.Hopf.psi*}
\hat\psi_{\mathrm{sph},0}^*(\sp)=\frac12\int_0^1\left(\frac1{\int_x^1\cL_\sp([0,u])\,\d u}-\frac1{1-x}\right)\,\d x.
\end{equation}
The nonnegative integral is allowed to be $+\infty$, with $1/0:=+\infty$. If $\sp>1$ on a set of positive Lebesgue measure, then $\hat\psi_{\mathrm{sph},0}^*(\sp)=+\infty$.
\end{lemma}

This transform appears in \cite[(1.11), Theorem~4.1, and Corollary~4.1]{tal.sph} and  in \cite[Equations~(2.1)--(2.3)]{bates2022crisanti}. 

\begin{proof}

Assume first that $0\le\sp\le1$ and $x_*:=\max\supp\cL_\sp<1$. We set $\rho=\cL_\sp$ and, inside this proof only, write
\begin{equation}\label{e.CS.Hopf.scalar-proof-Delta-G}
\Delta(x):=\int_x^1\rho([0,u])\,\d u,
\qquad
G(x):=\frac12\int_0^x\frac{\d u}{\Delta(u)^2},
\qquad 0\le x\le x_*.
\end{equation}
Let $\eta=G_\#\rho$, $T=G(x_*)$, and $b=(1-x_*)^{-1}$. Since $\Delta(x_*)=1-x_*$, the monotone change of variables $y=G(u)$ gives, for $0\le x\le x_*$,
\begin{align}
2\int_{G(x)}^T\eta([0,y])\,\d y
=2\int_x^{x_*}\rho([0,u])G'(u)\,\d u=\int_x^{x_*}\frac{\rho([0,u])}{\Delta(u)^2}\,\d u
=b-\frac1{\Delta(x)}.
\label{e.CS.Hopf.scalar-proof-inverse}
\end{align}
Here the last equality uses $\Delta'(u)=-\rho([0,u])$ for Lebesgue-a.e.\ $u$. Hence
\begin{equation}\label{e.CS.Hopf.scalar-proof-denominator}
b-2\int_{G(x)}^T\eta([0,y])\,\d y=\frac1{\Delta(x)}.
\end{equation}
For $h=0$, we can check that $b_{\eta,T} = b$. Then, Lemma~\ref{l.scalar-derivative}, \eqref{e.scalar-compact-denominator}--\eqref{e.scalar-c-compact}, \eqref{e.CS.Hopf.scalar-proof-denominator}, and \eqref{e.chi-prime} give $\chi_\eta'(G(x))=x$ for $0\le x\le x_*$. By~\cite[Proposition~2.8]{chen2026spherical} (see also (2.38) there, which matches~\eqref{e.chi-prime} by~\eqref{e.scalar-compact-denominator}--\eqref{e.scalar-c-compact}), for every $\sq,\sq'\in\mcl Q_\infty$, we have
\begin{equation*}
\frac{\d}{\d\eps}\Big|_{\eps=0^+}\hat\psi_{\mathrm{sph},0}\big(\sq+\eps(\sq'-\sq)\big)=\int_0^1\chi_{\cL_\sq}'(\sq(r))\,\big(\sq'(r)-\sq(r)\big)\,\d r.
\end{equation*}
Since $\cL_{G\circ\sp}=\eta$ and $\chi_\eta'\circ G\circ\sp=\sp$, this shows that $G\circ\sp$ is a critical point of the maximization problem in~\eqref{e.CS.Hopf.scalar-path-conjugate}. Since, according to Lemma~\ref{l.convex_hat_psi_sph}, $\hat\psi_{\mathrm{sph},0}$ is a convex function of $\sq$, we obtain that $G\circ\sp$ is an optimizer in~\eqref{e.CS.Hopf.scalar-path-conjugate} and
\begin{equation}\label{e.CS.Hopf.scalar-proof-Fenchel}
\hat\psi_{\mathrm{sph},0}^*(\sp)=\int_0^1G(\sp(r))\sp(r)\,\d r-\psi_{\mathrm{sph},0}(\eta).
\end{equation}
We evaluate the two terms in \eqref{e.CS.Hopf.scalar-proof-Fenchel}. Since $\Delta'(x)=-\rho([0,x])$ and $G'(x)=(2\Delta(x)^2)^{-1}$, integration by parts gives
\begin{align}
\int_0^1G(\sp(r))\sp(r)\,\d r
&=\int_{[0,x_*]}xG(x)\,\rho(\d x)=x_*G(x_*)-\int_0^{x_*}\rho([0,x])\frac{\d}{\d x}\Ll(xG(x)\Rr)\,\d x\notag\\
&=x_*T-\int_0^{x_*}\rho([0,x])G(x)\,\d x-\frac12\int_0^{x_*}\frac{x\rho([0,x])}{\Delta(x)^2}\,\d x.
\label{e.CS.Hopf.scalar-proof-pairing-first}
\end{align}
Moreover, by Fubini,
\begin{equation}\label{e.CS.Hopf.scalar-proof-Fubini}
\int_0^{x_*}\rho([0,x])G(x)\,\d x
=
-T+x_*T+\frac12\int_0^{x_*}\frac{1}{\Delta(x)}\,\d x.
\end{equation}
Using \eqref{e.CS.Hopf.scalar-proof-Fubini} in \eqref{e.CS.Hopf.scalar-proof-pairing-first} and then $\rho([0,x])=-\Delta'(x)$, we obtain
\begin{equation}\label{e.CS.Hopf.scalar-proof-pairing}
\int_0^1G(\sp(r))\sp(r)\,\d r
=
T-\frac{x_*}{2\Delta(x_*)}.
\end{equation}
On the other hand, by \eqref{e.scalar-psi}, \eqref{e.CS.Hopf.scalar-proof-denominator}, and the change of variables $y=G(x)$,
\begin{equation}\label{e.CS.Hopf.scalar-proof-psi-zero-field}
\psi_{\mathrm{sph},0}(\eta)
=
T-\frac12\left(b-1-\log b+\int_0^{x_*}\frac{\d x}{\Delta(x)}\right).
\end{equation}
Combining \eqref{e.CS.Hopf.scalar-proof-Fenchel}, \eqref{e.CS.Hopf.scalar-proof-pairing}, and \eqref{e.CS.Hopf.scalar-proof-psi-zero-field}, and using $b=1/\Delta(x_*)$ and $x_*=1-\Delta(x_*)$, gives
\begin{equation}\label{e.CS.Hopf.scalar-proof-final-zero-field}
\hat\psi_{\mathrm{sph},0}^*(\sp)
=
\frac12\left(\int_0^{x_*}\frac{\d x}{\Delta(x)}+\log\Delta(x_*)\right).
\end{equation}
Since $\rho([0,x])=1$ for $x\ge x_*$, the last display is~\eqref{e.CS.Hopf.psi*}. For general $0\le\sp\le1$, we set $\sp^\eps:=\sp\wedge(1-\eps)$. The defining supremum in~\eqref{e.CS.Hopf.scalar-path-conjugate} gives $\hat\psi_{\mathrm{sph},0}^*(\sp^\eps)\uparrow\hat\psi_{\mathrm{sph},0}^*(\sp)$ as $\eps\downarrow0$. The denominators in~\eqref{e.CS.Hopf.psi*} decrease pointwise to those for $\sp$, so monotone convergence proves the formula. If $\sp>1$ on a set of positive measure, the scalar Lipschitz estimate~\eqref{e.scalar-W1-Lipschitz}, tested on large multiples of a suitable terminal-interval indicator in the defining supremum, gives $\hat\psi_{\mathrm{sph},0}^*(\sp)=+\infty$.
\end{proof}

\begin{lemma}[Dual paths and admissible pairs]\label{l.CS.Hopf.path-pair}
For every $(\zeta,\Phi)\in\mcl A_{\lambda_\infty}$, we define
\begin{equation}\label{e.CS.Hopf.path-from-pair}
\sp_{\zeta,\Phi}(r):=\lambda_\infty\odot\Phi(Q_\zeta(r)),\qquad r\in[0,1).
\end{equation}
Then $\sp_{\zeta,\Phi}\in\mcl Q^D(\lambda_\infty)$. Conversely, for every $\sp\in\mcl Q^D(\lambda_\infty)$, there exists $(\zeta,\Phi)\in\mcl A_{\lambda_\infty}$ such that $\sp=\sp_{\zeta,\Phi}$ Lebesgue-a.e.\ on $[0,1)$.
\end{lemma}

\begin{proof}
The first assertion follows from Definition~\ref{d.cs.lambda_admissible_pair}. Conversely, for $\sp\in\mcl Q^D(\lambda_\infty)$, we set
\begin{equation}\label{e.CS.Hopf.total-path}
a(r):=\sum_{\s\in\sS}\sp_\s(r),\qquad \zeta:=\cL_a.
\end{equation}
If $r\le r'$ and $a(r)=a(r')$, then the nonnegative increments $\sp_\s(r')-\sp_\s(r)$ have sum zero, and therefore $\sp(r)=\sp(r')$. Thus $\sp_\s(r)/\lambda_{\infty,\s}$ is a well-defined nondecreasing function of $a(r)$. We define $\Phi_\s$ on the range of $a$ by
\begin{equation}\label{e.CS.Hopf.Phi-on-range}
\Phi_\s(a(r)):=\frac{\sp_\s(r)}{\lambda_{\infty,\s}}.
\end{equation}
For $r\le r'$, we have $0\le\sp_\s(r')-\sp_\s(r)\le a(r')-a(r)$. Thus the prescribed values of $\Phi_\s$ extend uniquely and continuously to the closure of the range of $a$, with Lipschitz constant $\lambda_{\infty,\s}^{-1}$. We include the endpoint values $\Phi(0)=0$ and $\Phi(1)=\mathbf 1$, which are consistent with these limits, and extend $\Phi$ linearly on each remaining complementary interval. This gives a continuous map $\Phi:[0,1]\to[0,1]^D$ with nondecreasing coordinates and $\sum_{\s\in\sS}\lambda_{\infty,\s}\Phi_\s(x)=x$ for all $x\in[0,1]$.
Since $Q_\zeta$ and $a$ are the two increasing rearrangements of the same random variable, $Q_\zeta(r)=a(r)$ for Lebesgue-a.e.\ $r\in[0,1)$. Combining this with~\eqref{e.CS.Hopf.Phi-on-range} gives $\sp=\sp_{\zeta,\Phi}$ Lebesgue-a.e.
\end{proof}

\begin{lemma}\label{l.CS.Hopf.multispecies-entropy}
Assume $h=0$. Let $(\zeta,\Phi)\in\mcl A_{\lambda_\infty}$ satisfy the terminal condition~\eqref{e.cs.terminal_condition}, and let $a_*:=\max\supp\zeta$. Then, we have $a_*\in[0,1)$, $\Phi_\s(a_*)<1$ for every $\s\in\sS$, and
\begin{equation}\label{e.CS.Hopf.entropy-identity}
\hat\psi^*(\sp_{\zeta,\Phi})=\sum_{\s\in\sS}\frac{\lambda_{\infty,\s}}2\left(\int_0^{a_*}\frac{(\Phi_\s)'(a)}{\Delta_{\zeta,\Phi}^\s(a)}\,\d a+\log\Delta_{\zeta,\Phi}^\s(a_*)\right).
\end{equation}
\end{lemma}

\begin{proof}
By the decomposition~\eqref{e.decomp.psi}, the definition~\eqref{e.cs.psi_conjugate}, and the scalar notation in~\eqref{e.CS.Hopf.scalar-path-conjugate}, for every $\sp\in\mcl Q^D(\lambda_\infty)$,
\begin{equation}\label{e.CS.Hopf.path-dual-decomp}
\hat\psi^*(\sp)=\sum_{\s\in\sS}\lambda_{\infty,\s}\hat\psi_{\mathrm{sph},0}^*\left(\frac{\sp_\s}{\lambda_{\infty,\s}}\right),
\end{equation}
where the scalar conjugates are those with $h=0$. Also, $\hat\psi^*(\sp)=+\infty$ if $\sp\notin\mcl Q^D(\lambda_\infty)$.

We fix $\s\in\sS$. The law of $\sp_{\zeta,\Phi,\s}(U)/\lambda_{\infty,\s}$ is $(\Phi_\s)_\#\zeta$. The change of variables for monotone absolutely continuous maps gives, for every $a\in[0,1]$,
\begin{equation}\label{e.CS.Hopf.change-a}
\int_{\Phi_\s(a)}^1(\Phi_\s)_\#\zeta([0,u])\,\d u=\int_a^1\zeta([0,b])(\Phi_\s)'(b)\,\d b=\Delta_{\zeta,\Phi}^\s(a).
\end{equation}
Applying Lemma~\ref{l.CS.Hopf.psi*} to the scalar path $\Phi_\s(Q_\zeta)$, and then using~\eqref{e.CS.Hopf.change-a} and the change of variables $x=\Phi_\s(a)$, gives
\begin{equation}\label{e.CS.Hopf.scalar-to-multi}
\hat\psi_{\mathrm{sph},0}^*(\Phi_\s(Q_\zeta))=\frac12\left(\int_0^{a_*}\frac{(\Phi_\s)'(a)}{\Delta_{\zeta,\Phi}^\s(a)}\,\d a+\log\Delta_{\zeta,\Phi}^\s(a_*)\right).
\end{equation}
Multiplying~\eqref{e.CS.Hopf.scalar-to-multi} by $\lambda_{\infty,\s}$ and summing over $\s\in\sS$ proves~\eqref{e.CS.Hopf.entropy-identity}.
\end{proof}

\begin{lemma}\label{l.CS.Hopf.energy}
For every $(\zeta,\Phi)\in\mcl A_{\lambda_\infty}$,
\begin{equation}\label{e.CS.Hopf.energy}
\xi(\lambda_\infty)-\int_0^1\xi(\sp_{\zeta,\Phi}(r))\,\d r=\int_0^1\zeta([0,a])(\xi_{\lambda_\infty}\circ\Phi)'(a)\,\d a.
\end{equation}
\end{lemma}

\begin{proof}
We set $G(a):=\xi_{\lambda_\infty}(\Phi(a))=\xi(\lambda_\infty\odot\Phi(a))$. By Definition~\ref{d.cs.lambda_admissible_pair}, $G(1)=\xi(\lambda_\infty)$. Since $Q_\zeta(U)$ has law $\zeta$ and $G$ is absolutely continuous, Fubini's theorem gives
\begin{align}
&\xi(\lambda_\infty)-\int_0^1\xi(\sp_{\zeta,\Phi}(r))\,\d r=G(1)-\int_{[0,1]}G(a)\,\zeta(\d a)\notag\\
&\qquad=\int_{[0,1]}\int_a^1G'(b)\,\d b\,\zeta(\d a)=\int_0^1\zeta([0,b])G'(b)\,\d b,
\end{align}
which is~\eqref{e.CS.Hopf.energy}.
\end{proof}

\begin{proof}[Proof of Theorem~\ref{t.CS=Hopf}]
We first assume $h=0$. By Lemma~\ref{l.CS.Hopf.psi*} and~\eqref{e.CS.Hopf.path-dual-decomp}, the supremum in~\eqref{e.Hopf} may be restricted to $\mcl Q^D(\lambda_\infty)$. Let $(\zeta,\Phi)\in\mcl A_{\lambda_\infty}$ satisfy~\eqref{e.cs.terminal_condition}. From~\eqref{e.CS.Hopf.path-from-pair} and~\eqref{e.cs.q_tilt_def},
\begin{equation}\label{e.CS.Hopf.L-identity}
\la\sq,\sp_{\zeta,\Phi}\ra_{L^2}=\mathscr L_\sq(\zeta,\Phi).
\end{equation}
Lemmas~\ref{l.CS.Hopf.multispecies-entropy} and~\ref{l.CS.Hopf.energy} imply
\begin{align}
&\la\sq,\sp_{\zeta,\Phi}\ra_{L^2}-\hat\psi^*(\sp_{\zeta,\Phi})+t\int_0^1\xi(\sp_{\zeta,\Phi}(r))\,\d r\notag\\
&\quad\stackrel{\eqref{e.CS.Hopf.L-identity},\,\mathrm{L.}\ref{l.CS.Hopf.multispecies-entropy}}{=}\mathscr L_\sq(\zeta,\Phi)-\mathscr B_t(\zeta,\Phi)+t\int_0^1\zeta([0,a])(\xi_{\lambda_\infty}\circ\Phi)'(a)\,\d a+t\int_0^1\xi(\sp_{\zeta,\Phi}(r))\,\d r\notag\\
&\quad\stackrel{\mathrm{L.}\ref{l.CS.Hopf.energy}}{=}t\xi(\lambda_\infty)-\mathscr B_t(\zeta,\Phi)+\mathscr L_\sq(\zeta,\Phi).
\label{e.CS.Hopf.objective-match}
\end{align}
This gives $\eqref{e.C-S}\le\eqref{e.Hopf}$, since pairs failing~\eqref{e.cs.terminal_condition} contribute $-\infty$ to~\eqref{e.C-S}. Conversely, we take $\sp\in\mcl Q^D(\lambda_\infty)$ with $\hat\psi^*(\sp)<+\infty$ and set $\sp^\eps:=(1-\eps)\sp$. Its representative from Lemma~\ref{l.CS.Hopf.path-pair} satisfies~\eqref{e.cs.terminal_condition}, since $\sp^\eps_\s\le(1-\eps)\lambda_{\infty,\s}$ for every $\s$. By the defining supremum~\eqref{e.cs.psi_conjugate}, $\hat\psi^*(\sp^\eps)\uparrow\hat\psi^*(\sp)$ as $\eps\downarrow0$. The linear and interaction terms also converge, so~\eqref{e.CS.Hopf.objective-match} gives the reverse inequality.

This proves the theorem for $h=0$. For general $h$, Lemma~\ref{l.spherical-field-absorption} gives
\begin{align*}
    \mathrm{CS}_h(t,\sq)
    &=\mathrm{CS}_0\left(t,\sq+\tfrac{h^{\odot 2}}{2}\right)
      -\tfrac12\lambda_\infty\cdot h^{\odot 2}=\mathrm{Hopf}_0\left(t,\sq+\tfrac{h^{\odot 2}}{2}\right)
      -\tfrac12\lambda_\infty\cdot h^{\odot 2}=\mathrm{Hopf}_h(t,\sq),
\end{align*}
which proves the result for arbitrary external field.
\end{proof}

\section{Relation between (H--L) and (Hopf): Proof of Theorem~\ref{t.Hopf-Lax=Hopf}}
\label{s.Hopf-Lax=Hopf-proof}

In order to connect~\eqref{e.Hopf-Lax} and~\eqref{e.Hopf}, we start with the following elementary identity.

\begin{lemma}
\label{l.HL-Hopf-Hamiltonian-duality}
Assume that $\xi$ is convex on $\R_+^D$, and let $t > 0$ and $\sq \in \mcl Q_\infty^D$. For every $\sp\in\mcl Q_\infty^D$, we have
\begin{equation}
\label{e.HL-Hopf-Hamiltonian-duality}
    \sup_{\sq''\in\mcl Q_\infty^D}\left\{\la\sq''-\sq,\sp\ra_{L^2}-\int_0^1(t\xi)^*(\sq''(r)-\sq(r))\,\d r\right\}=t\int_0^1\xi(\sp(r))\,\d r.
\end{equation}
\end{lemma}

\begin{proof}
For every $\sq''\in\mcl Q_\infty^D$, Fenchel's inequality for the convex function $t\xi$ gives
\begin{equation}
\label{e.HL-Hopf-Fenchel-upper}
    \sp(r)\cdot(\sq''(r)-\sq(r))\le (t\xi)^*(\sq''(r)-\sq(r))+t\xi(\sp(r))
\end{equation}
for a.e.\ $r\in[0,1)$. Integrating~\eqref{e.HL-Hopf-Fenchel-upper} gives the upper bound in~\eqref{e.HL-Hopf-Hamiltonian-duality}. For the reverse inequality, we take
\begin{equation}
\label{e.HL-Hopf-optimal-shift}
    \sq''=\sq+t\nabla\xi(\sp).
\end{equation}
By~\eqref{e.model-covariance-expansion}, the path in~\eqref{e.HL-Hopf-optimal-shift} belongs to $\mcl Q_\infty^D$. Since $\xi$ is differentiable and convex on $\R_+^D$, the identity~\eqref{e.ttheta-fenchel-proof} holds, and we apply it with $x=\sp(r)$ for each $r\in[0,1)$. Substituting~\eqref{e.HL-Hopf-optimal-shift} into the left side of~\eqref{e.HL-Hopf-Hamiltonian-duality} and using this identity gives the matching lower bound.
\end{proof}

\begin{proof}[Proof of Theorem~\ref{t.Hopf-Lax=Hopf}]
Throughout this proof, we use the assumptions of Theorem~\ref{t.Hopf-Lax=Hopf}: $\xi$ is convex on $\R_+^D$ and $\sq'\mapsto\hat\psi(\sq')$ is convex on $\mcl Q_\infty^D$. Using Lemma~\ref{l.HL-Hopf-biconjugate} in~\eqref{e.Hopf-Lax}, and then exchanging the two suprema, we obtain
\begin{align}
\eqref{e.Hopf-Lax}&=\sup_{\sq''\in\mcl Q_\infty^D}\left\{\sup_{\sp\in\mcl Q_\infty^D}\left(\la\sq'',\sp\ra_{L^2}-\hat\psi^*(\sp)\right)-\int_0^1(t\xi)^*(\sq''(r)-\sq(r))\,\d r\right\}\notag\\
&=\sup_{\sp\in\mcl Q_\infty^D}\left\{-\hat\psi^*(\sp)+\la\sq,\sp\ra_{L^2}+\sup_{\sq''\in\mcl Q_\infty^D}\left(\la\sq''-\sq,\sp\ra_{L^2}-\int_0^1(t\xi)^*(\sq''(r)-\sq(r))\,\d r\right)\right\}\notag\\
&\stackrel{\mathrm{L.}\ref{l.HL-Hopf-Hamiltonian-duality}}{=}\sup_{\sp\in\mcl Q_\infty^D}\left\{\la\sq,\sp\ra_{L^2}-\hat\psi^*(\sp)+t\int_0^1\xi(\sp(r))\,\d r\right\}=\eqref{e.Hopf}.
\label{e.HL-Hopf-proof-chain}
\end{align}
This proves the main part of the theorem.

For the consequence for~\eqref{e.spherical_P_N} in Theorem~\ref{t.Hopf-Lax=Hopf}, the decomposition~\eqref{e.decomp.psi} and Lemma~\ref{l.convex_hat_psi_sph} give the convexity of $\hat\psi$. 
Consequently, the main part of the theorem gives $\eqref{e.Hopf-Lax}=\eqref{e.Hopf}$ assuming the convexity of $\xi$. Proposition~\ref{p.sph-relaxed-parisi-unique} identifies \eqref{e.parisi} with \eqref{e.Hopf-Lax} for~\eqref{e.spherical_P_N}, and Theorem~\ref{t.CS=Hopf} gives $\eqref{e.Hopf}=\eqref{e.C-S}$.
\end{proof}

\section{Strict convexity of the dual of \texorpdfstring{$\psi_\s$}{ψ\_d}}
\label{s.scalar-dual-strict-convexity}

The goal of this section is to show that, for~\eqref{e.spherical_P_N} with $h=0$ and for~\eqref{e.Ising}, the dual $\psi_\s^*$ of $\psi_\s$ defined in~\eqref{e.scalar-dual-psi-star-def} below is strictly convex on the set of probability measures whose support is contained in $[0,1)$; see Theorem~\ref{t.scalar-dual-strict-convexity}. This is the main ingredient in the proof of Theorem~\ref{t.unique_max_hopf}, which is given in the next section. We stress that the convexity in question is with respect to convex combinations of probability measures, and not of the associated quantile paths: in the latter sense, the convexity of $\hat\psi^*$ is immediate from its definition~\eqref{e.cs.psi_conjugate}, but it is the former that combines well with the other terms in~\eqref{e.Hopf}, without any convexity assumption on~$\xi$.

For $\nu,\mu\in\mcl P_1(\R_+)$, we define
\begin{equation}
\label{e.scalar-dual-C-coupling}
    \mcl C(\nu,\mu):=\sup_{\pi\in\Pi(\nu,\mu)}\int_{\R_+^2}xy\,\d\pi(x,y).
\end{equation}
If $\sq_\nu$ and $\sq_\mu$ denote the scalar quantile paths of $\nu$ and $\mu$, then the one-dimensional rearrangement inequality gives
\begin{equation}
\label{e.scalar-dual-C-def}
    \mcl C(\nu,\mu)=\int_0^1\sq_\nu(r)\sq_\mu(r)\,\d r.
\end{equation}
Indeed, for every $\pi\in\Pi(\nu,\mu)$,
\begin{align*}
    \int_{\R_+^2}xy\,\d\pi(x,y)&=\int_0^\infty\int_0^\infty\pi([a,+\infty)\times[b,+\infty))\,\d a\,\d b \\
    &\le\int_0^\infty\int_0^\infty\min\{\nu([a,+\infty)),\mu([b,+\infty))\}\,\d a\,\d b,
\end{align*}
and the monotone coupling $(\sq_\nu(U),\sq_\mu(U))$, with $U$ uniform on $[0,1]$, attains equality.

For the rest of this section only, we fix one species $\s\in\sS$ and write
\begin{equation}
\label{e.scalar-dual-psi-circ-def}
    \psi_\circ:=\psi_\s.
\end{equation}
We define
\begin{equation}
\label{e.scalar-dual-psi-star-def}
    \psi^*_\circ(\nu):=\sup_{\mu\in\mcl P_1(\R_+)}\left\{\mcl C(\nu,\mu)-\psi_\circ(\mu)\right\},
    \qquad \nu\in\mcl P_1(\R_+).
\end{equation}
When the same construction is applied to a species $\s$ outside this section, we write $\psi_\s^*$ for the dual in \eqref{e.scalar-dual-psi-star-def} with $\psi_\circ=\psi_\s$.

For $\mu\in\mcl P_1(\R_+)$, let $\chi_\mu$ be the function given by Lemma~\ref{l.d/dpsi=} for~\eqref{e.Ising} and by Lemma~\ref{l.scalar-derivative} for~\eqref{e.spherical_P_N}. Thus $\chi_\mu(0)=0$, the function $\chi_\mu$ is increasing, convex, and $1$-Lipschitz, and
\begin{equation}
\label{e.scalar-dual-derivative-from-section-two}
    \frac{\d}{\d s}\psi_\circ((1-s)\mu+s\rho)\bigg|_{s=0}=\int_0^\infty\chi_\mu\,\d(\rho-\mu),
    \qquad \rho\in\mcl P_1(\R_+).
\end{equation}
For~\eqref{e.spherical_P_N}, the function $\chi_\mu$ is differentiable by~\eqref{e.chi-prime}. For~\eqref{e.Ising}, when $\mu$ is compactly supported, the differentiability of $\chi_\mu$ is part of the Parisi PDE regularity entering Lemma~\ref{l.d/dpsi=}.

\begin{lemma}[Endpoint estimates and the effective domain]
\label{l.scalar-dual-endpoint-effective-domain}
The following holds for both~\eqref{e.P_N_soft} and~\eqref{e.spherical_P_N}, with an arbitrary external field~$h$. For every $m\in[0,1]$ and $y\ge0$, we have
\begin{equation}
\label{e.scalar-dual-two-point-upper-bound}
    \psi_\circ((1-m)\delta_0+m\delta_y)\le\psi_\circ(\delta_0)+my.
\end{equation}
Consequently,
\begin{equation}
\label{e.scalar-dual-effective-domain}
    \psi^*_\circ(\nu)<+\infty
    \quad\Longrightarrow\quad
    \nu\in\mcl P([0,1]).
\end{equation}
Moreover, for~\eqref{e.spherical_P_N} with $h=0$ and for~\eqref{e.Ising}, there is a positive constant $c_\circ<+\infty$ such that
\begin{equation}
\label{e.scalar-dual-endpoint-lower-bound}
    \psi_\circ(\delta_y)\ge y-c_\circ\sqrt{1+y},
    \qquad y\ge0.
\end{equation}
\end{lemma}

\begin{proof}
We first prove \eqref{e.scalar-dual-two-point-upper-bound}. By~\eqref{e.scalar-W1-Lipschitz}, the function $\psi_\circ$ is $1$-Lipschitz on $\mcl P_1(\R_+)$ for the Wasserstein-$1$ distance. Since
\begin{equation*}
    W_1\left((1-m)\delta_0+m\delta_y,\delta_0\right)=my,
\end{equation*}
this gives \eqref{e.scalar-dual-two-point-upper-bound}.

We next prove \eqref{e.scalar-dual-effective-domain}. Suppose that $\nu((1+\eta,+\infty))=m>0$ for some $\eta>0$. For $y\ge0$, we write $\rho_{m,y}:=(1-m)\delta_0+m\delta_y$. The quantile formula \eqref{e.scalar-dual-C-def} gives
\begin{equation}
\label{e.scalar-dual-domain-C-growth}
    \mcl C(\nu,\rho_{m,y})=y\int_{1-m}^1\sq_\nu(r)\,\d r\ge m(1+\eta)y.
\end{equation}
Combining \eqref{e.scalar-dual-domain-C-growth} with \eqref{e.scalar-dual-two-point-upper-bound} yields
\begin{equation*}
    \mcl C(\nu,\rho_{m,y})-\psi_\circ(\rho_{m,y})\ge m\eta y-\psi_\circ(\delta_0).
\end{equation*}
Letting $y\to+\infty$ in \eqref{e.scalar-dual-psi-star-def} gives $\psi_\circ^*(\nu)=+\infty$. This proves \eqref{e.scalar-dual-effective-domain}.

It remains to prove \eqref{e.scalar-dual-endpoint-lower-bound}. In~\eqref{e.Ising}, for $\nu=\delta_y$, the equation \eqref{e.Phi_nu_eqn} has coefficient $0$ on $[0,y)$ and terminal condition \eqref{e.Psi_nu(nu^-1(1))=}. Hence, with $Z$ a standard Gaussian variable,
\begin{equation*}
    \Phi_{\delta_y}(0,0)=\E\log A_y(Z),
    \qquad
    A_y(z):=e^{-y}\cosh(\sqrt{2y}\,z).
\end{equation*}
Since $\log\cosh x\le |x|$,
\begin{equation*}
    \Phi_{\delta_y}(0,0)\le -y+\sqrt{2y}\,\E |Z|.
\end{equation*}
Using \eqref{e.hatpsi=Phi}, namely $\psi_\circ(\delta_y)=-\Phi_{\delta_y}(0,0)$, gives \eqref{e.scalar-dual-endpoint-lower-bound} in~\eqref{e.Ising}. In~\eqref{e.spherical_P_N} with $h=0$, applying \eqref{e.scalar-psi} with $h_\s=0$ to $\nu=\delta_y$ and $T=y$ yields
\begin{equation*}
    \psi_{\mathrm{sph},0}(\delta_y)=\sup_{b>0}\left\{y-\frac12\left(b-1-\log b+\frac{2y}{b}\right)\right\}.
\end{equation*}
Choosing $b=(1+2y)^{1/2}$ gives \eqref{e.scalar-dual-endpoint-lower-bound}.
\end{proof}

\begin{lemma}[Compact optimizers and the constrained graph relation]
\label{l.scalar-dual-compact-optimizer}
Assume~\eqref{e.spherical_P_N} with $h=0$ or~\eqref{e.Ising}. Let $\ep\in(0,1)$ and let $\nu\in\mcl P([0,1-\ep])$. Then the supremum in \eqref{e.scalar-dual-psi-star-def} is attained, and every optimizer is compactly supported. If $\mu$ is an optimizer and $\pi$ is the monotone coupling between $\nu$ and $\mu$, then
\begin{equation}
\label{e.scalar-dual-constrained-graph-relation}
    \pi\left(\{(x,y):y>0,\ x=\chi_\mu'(y)\}\cup\{(x,0):0\le x\le \chi_{\mu}'(0+)\}\right)=1,
\end{equation}
where $\chi_{\mu}'(0+)$ denotes the right derivative of the convex function $\chi_\mu$ at the origin.
\end{lemma}

\begin{proof}
By Lemma~\ref{l.psi is concave} in~\eqref{e.Ising} and Lemma~\ref{l.scalar-concavity} in~\eqref{e.spherical_P_N}, $\psi_\circ$ is concave on $\mcl P_1(\R_+)$. Combining concavity with \eqref{e.scalar-dual-endpoint-lower-bound}, for every $\mu\in\mcl P_1(\R_+)$,
\begin{align}
    \psi_\circ(\mu)&\ge\int_0^\infty\psi_\circ(\delta_y)\,\d\mu(y)
\ge \int_0^\infty y\,\d\mu(y)-c_\circ\int_0^\infty\sqrt{1+y}\,\d\mu(y)
\notag\\
    &\ge \int_0^\infty y\,\d\mu(y)-c_\circ\left(1+\int_0^\infty y\,\d\mu(y)\right)^{1/2}.
    \label{e.scalar-dual-psi-lower-moment}
\end{align}
Since $\supp\nu\subset[0,1-\ep]$, \eqref{e.scalar-dual-C-coupling} gives
\begin{equation}
\label{e.scalar-dual-C-upper-moment}
    \mcl C(\nu,\mu)\le(1-\ep)\int_0^\infty y\,\d\mu(y).
\end{equation}
Combining \eqref{e.scalar-dual-psi-lower-moment} and \eqref{e.scalar-dual-C-upper-moment}, we obtain
\begin{equation}
\label{e.scalar-dual-coercive-bound}
    \mcl C(\nu,\mu)-\psi_\circ(\mu)
    \le -\ep\int_0^\infty y\,\d\mu(y)+c_\circ\left(1+\int_0^\infty y\,\d\mu(y)\right)^{1/2}.
\end{equation}
Thus every maximizing sequence for \eqref{e.scalar-dual-psi-star-def} has uniformly bounded first moments.

Let $(\mu_n)_{n\ge1}$ be a maximizing sequence. Passing to a subsequence, we may assume that $\mu_n$ converges weakly to $\mu\in\mcl P_1(\R_+)$ and that
\begin{equation}
\label{e.scalar-dual-moment-limit}
    \lim_{n\to\infty}\int_0^\infty y\,\d\mu_n(y)=m<+\infty.
\end{equation}
We set
\begin{equation}
\label{e.scalar-dual-moment-defect}
    L:=m-\int_0^\infty y\,\d\mu(y)\ge0.
\end{equation}
We claim that
\begin{equation}
\label{e.scalar-dual-defect-final}
    \limsup_{n\to\infty}\left\{\mcl C(\nu,\mu_n)-\psi_\circ(\mu_n)\right\}
    \le \mcl C(\nu,\mu)-\psi_\circ(\mu)-\ep L.
\end{equation}
This proves attainment: since $(\mu_n)_{n\ge1}$ is maximizing, \eqref{e.scalar-dual-defect-final} forces $L=0$ and shows that $\mu$ attains the supremum in \eqref{e.scalar-dual-psi-star-def}.

It remains to prove \eqref{e.scalar-dual-defect-final}. Let $R>0$ be a continuity point of $\mu$, and let $\tau_R(y):=y\wedge R$. Since $\sq_\nu\le1-\ep$, \eqref{e.scalar-dual-C-def} gives
\begin{align}
    \mcl C(\nu,\mu_n)&=\mcl C(\nu,(\tau_R)_\#\mu_n)+\int_0^1\sq_\nu(r)\left(\sq_{\mu_n}(r)-\tau_R(\sq_{\mu_n}(r))\right)\,\d r
\notag\\
    &\le \mcl C(\nu,(\tau_R)_\#\mu_n)+(1-\ep)\int_{(R,+\infty)}(y-R)\,\d\mu_n(y).
    \label{e.scalar-dual-C-defect-R}
\end{align}
Taking $n\to\infty$ and then $R\to+\infty$ through continuity points of $\mu$, we obtain
\begin{equation}
\label{e.scalar-dual-C-defect}
    \limsup_{n\to\infty}\mcl C(\nu,\mu_n)\le \mcl C(\nu,\mu)+(1-\ep)L.
\end{equation}
Indeed, $(\tau_R)_\#\mu_n$ converges in $W_1$ to $(\tau_R)_\#\mu$, and the tail first moments in \eqref{e.scalar-dual-C-defect-R} converge to
\begin{equation*}
    L+\int_{(R,+\infty)}(y-R)\,\d\mu(y),
\end{equation*}
which tends to $L$ as $R\to+\infty$.

We next prove the matching lower bound for $\psi_\circ$. Let
\begin{equation*}
    a_{n,R}:=\mu_n((R,+\infty)),
    \qquad
    b_{n,R}:=\int_{(R,+\infty)}y\,\d\mu_n(y).
\end{equation*}
When $0<a_{n,R}<1$, let $\mu^0_{n,R}$ and $\mu^1_{n,R}$ be the normalized restrictions of $\mu_n$ to $[0,R]$ and $(R,+\infty)$ respectively; when $a_{n,R}=0$ or $a_{n,R}=1$, the corresponding term is omitted. By concavity and \eqref{e.scalar-dual-endpoint-lower-bound},
\begin{align}
    \psi_\circ(\mu_n)&\ge(1-a_{n,R})\psi_\circ(\mu^0_{n,R})+a_{n,R}\psi_\circ(\mu^1_{n,R})
\notag\\
    &\ge(1-a_{n,R})\psi_\circ(\mu^0_{n,R})+ b_{n,R}
      -c_\circ\int_{(R,+\infty)}\sqrt{1+y}\,\d\mu_n(y).
    \label{e.scalar-dual-psi-tail-splitting}
\end{align}
Taking the lower limit in \eqref{e.scalar-dual-psi-tail-splitting}, using the $W_1$-continuity obtained from Lemma~\ref{l.d/dpsi=} in~\eqref{e.Ising} and Lemma~\ref{l.scalar-derivative} in~\eqref{e.spherical_P_N}, and then letting $R\to+\infty$ through continuity points of $\mu$, gives
\begin{equation}
\label{e.scalar-dual-psi-defect}
    \liminf_{n\to\infty}\psi_\circ(\mu_n)\ge \psi_\circ(\mu)+L.
\end{equation}
The tail error in \eqref{e.scalar-dual-psi-tail-splitting} vanishes because
\begin{equation*}
    \sup_n\int_{(R,+\infty)}\sqrt{1+y}\,\d\mu_n(y)
    \le \frac{1}{\sqrt R}\sup_n\int_0^\infty(1+y)\,\d\mu_n(y).
\end{equation*}
Combining \eqref{e.scalar-dual-C-defect} and \eqref{e.scalar-dual-psi-defect} proves \eqref{e.scalar-dual-defect-final}.

Let $\mu$ be an optimizer. We first prove
\begin{equation}
\label{e.scalar-dual-chi-slope-endpoint}
    \liminf_{y\to+\infty}\frac{\chi_\mu(y)}{y}\ge1.
\end{equation}
For $s\in(0,1)$ and $y\ge0$, concavity gives
\begin{equation*}
    \psi_\circ((1-s)\mu+s\delta_y)\ge(1-s)\psi_\circ(\mu)+s\psi_\circ(\delta_y).
\end{equation*}
Subtracting $\psi_\circ(\mu)$, dividing by $s$, and sending $s\downarrow0$, using \eqref{e.scalar-dual-derivative-from-section-two}, gives
\begin{equation*}
    \chi_\mu(y)-\int_0^\infty\chi_\mu\,\d\mu\ge \psi_\circ(\delta_y)-\psi_\circ(\mu).
\end{equation*}
Combining this inequality with \eqref{e.scalar-dual-endpoint-lower-bound} proves \eqref{e.scalar-dual-chi-slope-endpoint}.

Let $\pi$ be the monotone coupling between $\nu$ and $\mu$. By concavity and differentiability of $\psi_\circ$ at $\mu$, for every $\rho\in\mcl P_1(\R_+)$,
\begin{equation}
\label{e.scalar-dual-tangent-ineq}
    \psi_\circ(\rho)-\psi_\circ(\mu)\le\int_0^\infty\chi_\mu\,\d(\rho-\mu).
\end{equation}
Optimality of $\mu$ gives
\begin{equation}
\label{e.scalar-dual-mu-optimality}
    \mcl C(\nu,\rho)-\psi_\circ(\rho)
    \le \mcl C(\nu,\mu)-\psi_\circ(\mu).
\end{equation}
Combining \eqref{e.scalar-dual-tangent-ineq} and \eqref{e.scalar-dual-mu-optimality}, we obtain
\begin{equation}
\label{e.scalar-dual-linearized-optimality}
    \mcl C(\nu,\rho)-\int_0^\infty\chi_\mu\,\d\rho
    \le \mcl C(\nu,\mu)-\int_0^\infty\chi_\mu\,\d\mu,
    \qquad \rho\in\mcl P_1(\R_+).
\end{equation}
By \eqref{e.scalar-dual-chi-slope-endpoint} and $\supp\nu\subset[0,1-\ep]$, the pointwise supremum
\begin{equation*}
    M(x):=\sup_{z\ge0}\{xz-\chi_\mu(z)\}
\end{equation*}
is finite and attained for every $x\in[0,1-\ep]$. The inequality $xy-\chi_\mu(y)\le M(x)$ holds for every $x,y\ge0$. Conversely, choosing a measurable maximizer $z=z(x)$ in the definition of $M(x)$ and taking $\rho=z_\#\nu$, or first truncating $z$ and then passing to the limit, the coupling formula \eqref{e.scalar-dual-C-coupling} gives
\begin{equation*}
    \mcl C(\nu,\rho)-\int\chi_\mu\,\d\rho\ge\int M(x)\,\d\nu(x).
\end{equation*}
Together with \eqref{e.scalar-dual-linearized-optimality} and equality at $\rho=\mu$, this yields
\begin{equation*}
    \int_{\R_+^2}\left(M(x)-xy+\chi_\mu(y)\right)\,\d\pi(x,y)=0.
\end{equation*}
The integrand is nonnegative, and hence
\begin{equation}
\label{e.scalar-dual-fenchel-contact}
    xy-\chi_\mu(y)=\sup_{z\ge0}\{xz-\chi_\mu(z)\}
    \qquad \pi\text{-a.s.}
\end{equation}

We now show that $\mu$ is compactly supported. Since $\chi_\mu$ is convex, its left derivative $y\mapsto\chi_\mu'(y-)$ is nondecreasing on $(0,+\infty)$, and by \eqref{e.scalar-dual-chi-slope-endpoint}, there is $R\in(0,+\infty)$ such that $\chi_\mu'(y-)>1-\ep/2$ for every $y\ge R$. If $(x,y)$ satisfies the identity in \eqref{e.scalar-dual-fenchel-contact} and $y>0$, then $y$ is an interior maximizer of the concave function $z\mapsto xz-\chi_\mu(z)$, and thus $x\ge\chi_\mu'(y-)$. Since $x\le1-\ep$ for $\nu$-a.e.\ $x$, we deduce from \eqref{e.scalar-dual-fenchel-contact} that
\begin{equation*}
    \pi(\R_+\times[R,+\infty))=0.
\end{equation*}
The second marginal of $\pi$ is $\mu$, so $\supp\mu\subset[0,R]$.

It remains to prove \eqref{e.scalar-dual-constrained-graph-relation}. Since $\mu$ is compactly supported, the function $\chi_\mu$ is differentiable on $(0,+\infty)$, as discussed below \eqref{e.scalar-dual-derivative-from-section-two}. Let $(x,y)$ satisfy the identity in \eqref{e.scalar-dual-fenchel-contact}. If $y>0$, then $y$ is an interior maximizer of the concave function $z\mapsto xz-\chi_\mu(z)$, so $x=\chi_\mu'(y)$. If $y=0$, then \eqref{e.scalar-dual-fenchel-contact} says $xz-\chi_\mu(z)\le0$ for every $z\ge0$. Since $\chi_\mu(0)=0$ and $\chi_\mu$ is convex, this is equivalent to $0\le x\le\chi_{\mu}'(0+)$. This proves \eqref{e.scalar-dual-constrained-graph-relation}.
\end{proof}

\begin{lemma}[No boundary term]
\label{l.scalar-dual-no-boundary-symmetric}
Assume either~\eqref{e.spherical_P_N} with $h=0$, or~\eqref{e.Ising}. Then every $\mu\in\mcl P_\infty(\R_+)$ satisfies
\begin{equation}
\label{e.scalar-dual-no-boundary-symmetric}
    \chi_{\mu}'(0+)=0.
\end{equation}
Consequently, if $\ep\in(0,1)$, if $\nu\in\mcl P([0,1-\ep])$, and if $\mu$ is an optimizer in the definition~\eqref{e.scalar-dual-psi-star-def} of $\psi_\circ^*(\nu)$, then
\begin{equation}
\label{e.scalar-dual-pushforward-symmetric}
    \nu=(g_\mu)_\#\mu,
    \qquad
    g_\mu(0):=0,
    \qquad
    g_\mu(y):=\chi_\mu'(y)\quad (y>0).
\end{equation}
\end{lemma}

\begin{proof}
For~\eqref{e.spherical_P_N} with $h=0$, \eqref{e.chi-prime} gives $\chi_{\mu}'(0+)=0$ directly.

We turn to~\eqref{e.Ising}. Let $\Phi_\mu$ be the Parisi PDE solution associated with $\mu$. By~\eqref{e.soft-boundary-derivative-adjoint}, we have $\chi_{\mu}'(0+)=(\partial_x\Phi_\mu(0,0))^2$. Since the centered Ising law is symmetric and the scalar external field is zero, the terminal condition
\begin{equation*}
    x\mapsto \log\cosh x-T
\end{equation*}
is even for every $T\ge\max\supp\mu$. The Parisi PDE is invariant under the transformation $x\mapsto -x$, and uniqueness of the solution gives $\Phi_\mu(t,x)=\Phi_\mu(t,-x)$. Thus $\partial_x\Phi_\mu(0,0)=0$, and \eqref{e.scalar-dual-no-boundary-symmetric} follows.

For the pushforward identity, let $\pi$ be the monotone coupling between $\nu$ and $\mu$. By Lemma~\ref{l.scalar-dual-compact-optimizer}, the measure $\mu$ is compactly supported, and the constrained graph relation \eqref{e.scalar-dual-constrained-graph-relation} holds. Combining it with \eqref{e.scalar-dual-no-boundary-symmetric} shows that $x=g_\mu(y)$ for $\pi$-a.e.\ $(x,y)$: on $\{y=0\}$ the first coordinate must also be zero, while on $\{y>0\}$ it equals $\chi_\mu'(y)$. Since the marginals of $\pi$ are $\nu$ and $\mu$, this proves \eqref{e.scalar-dual-pushforward-symmetric}.
\end{proof}

\begin{lemma}[Laws with a compactly supported optimizer]
\label{l.scalar-dual-compact-exposed-interior}
Assume~\eqref{e.spherical_P_N} with $h=0$ or~\eqref{e.Ising}. Let $\rho\in\mcl P_\infty(\R_+)$ and $\nu\in\mcl P([0,1])$. Assume that
\begin{equation}
\label{e.scalar-dual-compact-exposed-equality}
    \psi_\circ^*(\nu)=\mcl C(\nu,\rho)-\psi_\circ(\rho).
\end{equation}
Then there exists $\ep>0$ such that
\begin{equation}
\label{e.scalar-dual-compact-exposed-interior}
    \nu\in\mcl P([0,1-\ep]).
\end{equation}
\end{lemma}

\begin{proof}
Let $\sq_\nu$ and $\sq_\rho$ be the scalar quantile paths of $\nu$ and $\rho$. Since $\rho$ is compactly supported, it is enough to prove that
\begin{equation}
\label{e.scalar-dual-edge-estimate}
    A_\rho:=\sup_{y\in\supp\rho}\chi_{\rho}'(y+)<1,
\end{equation}
where $\chi_\rho'(y+)$ denotes the right derivative of the convex function $\chi_\rho$ at $y$. Indeed, once \eqref{e.scalar-dual-edge-estimate} is known, we claim that $\nu\in\mcl P([0,A_\rho])$. Suppose to the contrary that for some $\delta>0$ the set
\begin{equation*}
    E_\delta:=\{r\in[0,1):\sq_\nu(r)>A_\rho+\delta\}
\end{equation*}
has positive Lebesgue measure. Since $\sq_\nu$ is nondecreasing, $E_\delta$ is, up to a null set, a terminal interval. Hence for every $\theta>0$, the path
\begin{equation*}
    \sq_{\rho,\theta}:=\sq_\rho+\theta\1_{E_\delta}
\end{equation*}
is nondecreasing. Let $\rho_\theta$ be its law. By \eqref{e.scalar-dual-C-def},
\begin{equation}
\label{e.scalar-dual-terminal-variation-C}
    \mcl C(\nu,\rho_\theta)-\mcl C(\nu,\rho)=\theta\int_{E_\delta}\sq_\nu(r)\,\d r.
\end{equation}
On the other hand, the concavity tangent inequality at $\rho$ gives
\begin{equation}
\label{e.scalar-dual-terminal-variation-psi}
    \psi_\circ(\rho_\theta)-\psi_\circ(\rho)
    \le \int_{E_\delta}\left(\chi_\rho(\sq_\rho(r)+\theta)-\chi_\rho(\sq_\rho(r))\right)\,\d r.
\end{equation}
Since $\rho$ is an optimizer in \eqref{e.scalar-dual-compact-exposed-equality},
\begin{equation*}
    \mcl C(\nu,\rho_\theta)-\psi_\circ(\rho_\theta)
    \le \mcl C(\nu,\rho)-\psi_\circ(\rho).
\end{equation*}
Combining this inequality with \eqref{e.scalar-dual-terminal-variation-C} and \eqref{e.scalar-dual-terminal-variation-psi}, then dividing by $\theta$, yields
\begin{equation*}
    \int_{E_\delta}\sq_\nu(r)\,\d r
    \le \int_{E_\delta}\frac{\chi_\rho(\sq_\rho(r)+\theta)-\chi_\rho(\sq_\rho(r))}{\theta}\,\d r.
\end{equation*}
Letting $\theta\downarrow0$ and using dominated convergence, which is allowed since $\chi_\rho$ is $1$-Lipschitz, gives
\begin{equation*}
    \int_{E_\delta}\sq_\nu(r)\,\d r
    \le \int_{E_\delta}\chi_{\rho}'(\sq_\rho(r)+)\,\d r
    \le A_\rho |E_\delta|.
\end{equation*}
This contradicts the definition of $E_\delta$, which gives $\int_{E_\delta}\sq_\nu(r)\,\d r>(A_\rho+\delta)|E_\delta|$. Thus $\nu((A_\rho,+\infty))=0$. Since $A_\rho<1$, choosing any $\ep\in(0,1-A_\rho)$ proves \eqref{e.scalar-dual-compact-exposed-interior}.

It remains to prove \eqref{e.scalar-dual-edge-estimate}. In~\eqref{e.spherical_P_N}, let $T\ge\max\supp\rho$. By \eqref{e.scalar-compact-denominator}--\eqref{e.scalar-c-compact} and \eqref{e.chi-prime}, for $0\le y\le T$,
\begin{equation*}
    \chi_{\rho}'(y+)
    =2\int_0^y\frac{\d r}{\left(b_{\rho,T}-2\int_r^T\rho([0,u])\,\d u\right)^2}.
\end{equation*}
The first-order condition~\eqref{e.scalar-first-order} with $h=0$ therefore gives
\begin{align*}
    \sup_{y\in\supp\rho}\chi_{\rho}'(y+)&\le
    2\int_0^T\frac{\d r}{\left(b_{\rho,T}-2\int_r^T\rho([0,u])\,\d u\right)^2} \stackrel{\eqref{e.scalar-first-order}}{=}1-\frac1{b_{\rho,T}}<1.
\end{align*}
This proves~\eqref{e.scalar-dual-edge-estimate} for~\eqref{e.spherical_P_N} with $h=0$.

In~\eqref{e.Ising}, the terminal condition has derivative $\partial_x\log\cosh x=\tanh x$, whose absolute value is strictly smaller than $1$ at every finite $x$. The strict maximum principle applied to the equation for $\partial_x\Phi_\rho$ gives
\begin{equation*}
    |\partial_x\Phi_\rho(t,x)|<1
    \qquad\text{for every finite }(t,x).
\end{equation*}
Using the adjoint formula \eqref{e.soft-derivative-adjoint-representation}, we obtain $\chi_{\rho}'(y+)<1$ for every finite $y$. Since $\chi_\rho$ is convex, the function $y\mapsto\chi_{\rho}'(y+)$ is nondecreasing, so that $A_\rho\le\chi_\rho'(T+)<1$ with $T:=\max\supp\rho$. This proves \eqref{e.scalar-dual-edge-estimate} in~\eqref{e.Ising}.
\end{proof}

\begin{theorem}[Strict convexity of the scalar dual]
\label{t.scalar-dual-strict-convexity}
Assume~\eqref{e.spherical_P_N} with $h=0$ or~\eqref{e.Ising}. Let $\ep\in(0,1)$, let $\nu_0,\nu_1\in\mcl P([0,1-\ep])$, and let $\theta\in(0,1)$. If $\nu_0\ne\nu_1$, then
\begin{equation}
\label{e.scalar-dual-strict-convexity}
    \psi^*_\circ((1-\theta)\nu_0+\theta\nu_1)
    <(1-\theta)\psi^*_\circ(\nu_0)+\theta\psi^*_\circ(\nu_1).
\end{equation}
\end{theorem}

\begin{proof}

We set $\nu_\theta:=(1-\theta)\nu_0+\theta\nu_1$. By Lemma~\ref{l.scalar-dual-compact-optimizer}, we can choose an optimizer $\mu_\theta\in\mcl P_\infty(\R_+)$ in the definition~\eqref{e.scalar-dual-psi-star-def} of $\psi^*_\circ(\nu_\theta)$, and we let $\pi_\theta$ be the monotone coupling between $\nu_\theta$ and $\mu_\theta$. Letting $f_i:=\d\nu_i/\d\nu_\theta$, we define
\begin{equation*}
    \pi_i(\d x,\d y):=f_i(x)\pi_\theta(\d x,\d y),
    \qquad i\in\{0,1\}.
\end{equation*}
Let $\mu_i$ be the second marginal of $\pi_i$. Then $\pi_i\in\Pi(\nu_i,\mu_i)$, the support of $\pi_i$ is monotone because it is contained in the support of $\pi_\theta$, and
\begin{equation}
\label{e.scalar-dual-mu-decomposition}
    \mu_\theta=(1-\theta)\mu_0+\theta\mu_1.
\end{equation}
Moreover, $\mu_i\in\mcl P_\infty(\R_+)$ for $i\in\{0,1\}$. Therefore
\begin{align}
    \psi^*_\circ(\nu_\theta)&=\mcl C(\nu_\theta,\mu_\theta)-\psi_\circ(\mu_\theta)
\notag\\
    &=\int_{\R_+^2}xy\,\d\pi_\theta(x,y)-\psi_\circ((1-\theta)\mu_0+\theta\mu_1)
\notag\\
    &\le(1-\theta)\mcl C(\nu_0,\mu_0)+\theta\mcl C(\nu_1,\mu_1)
       -(1-\theta)\psi_\circ(\mu_0)-\theta\psi_\circ(\mu_1)
\notag\\
    &\le(1-\theta)\psi^*_\circ(\nu_0)+\theta\psi^*_\circ(\nu_1).
    \label{e.scalar-dual-convexity-chain}
\end{align}
The first inequality uses~\eqref{e.scalar-dual-C-coupling} and concavity of $\psi_\circ$, while the second uses~\eqref{e.scalar-dual-psi-star-def}. This proves convexity in the two cases.

Suppose that equality holds in \eqref{e.scalar-dual-convexity-chain}. Equality in the second inequality in \eqref{e.scalar-dual-convexity-chain} implies
\begin{equation}
\label{e.scalar-dual-mui-optimizer}
    \psi^*_\circ(\nu_i)=\mcl C(\nu_i,\mu_i)-\psi_\circ(\mu_i),
    \qquad i\in\{0,1\},
\end{equation}
so $\mu_i$ is an optimizer for $\psi^*_\circ(\nu_i)$. Equality in the first inequality in \eqref{e.scalar-dual-convexity-chain} and strict concavity of $\psi_\circ$ on $\mcl P_\infty(\R_+)$, from Lemma~\ref{l.psi is concave} in~\eqref{e.Ising} and Lemma~\ref{l.scalar-concavity} in~\eqref{e.spherical_P_N}, give
\begin{equation}
\label{e.scalar-dual-mu0-mu1}
    \mu_0=\mu_1.
\end{equation}
For each $i\in\{0,1\}$, the coupling $\pi_i$ is the monotone coupling between $\nu_i$ and $\mu_i$. Applying Lemma~\ref{l.scalar-dual-no-boundary-symmetric} to the compact optimizer $\mu_i$ in \eqref{e.scalar-dual-mui-optimizer} gives
\begin{equation}
\label{e.scalar-dual-nu-pushforward-symmetric}
    \nu_i=(g_{\mu_i})_\#\mu_i,
    \qquad i\in\{0,1\},
\end{equation}
where $g_{\mu_i}$ is defined by \eqref{e.scalar-dual-pushforward-symmetric}. Since \eqref{e.scalar-dual-mu0-mu1} implies $g_{\mu_0}=g_{\mu_1}$, \eqref{e.scalar-dual-nu-pushforward-symmetric} gives $\nu_0=\nu_1$, contradicting the assumption. Therefore equality in~\eqref{e.scalar-dual-convexity-chain} is impossible when $\nu_0\ne\nu_1$, and~\eqref{e.scalar-dual-strict-convexity} follows.
\end{proof}

\section{Uniqueness of optimizers: Proofs of Theorem~\ref{t.unique_max_hopf} and Corollary~\ref{c.unique_max_CS}}
\label{s.unique-max-hopf-proof}

The proof of Theorem~\ref{t.unique_max_hopf} uses the scalar coupling functional~$\mcl C$ in \eqref{e.scalar-dual-C-coupling} and the scalar dual $\psi_\s^*$ defined by \eqref{e.scalar-dual-psi-star-def} with $\psi_\circ=\psi_\s$.

For $\sp\in\mcl Q_\infty^D$, we define the scalar law of the rescaled $\s$-th coordinate by
\begin{equation}
\label{e.hopf-alpha-sp-def}
    \alpha_\s^\sp:=\left(x\mapsto \frac{x}{\lambda_{\infty,\s}}\right)_\#\cL_{\sp_\s},
    \qquad \s\in\sS.
\end{equation}
The next identity is the componentwise form of the conjugate \eqref{e.cs.psi_conjugate}.

\begin{lemma}[Factorization of the dual in~\eqref{e.Hopf}]
\label{l.hopf-dual-factorization}
The following holds for both~\eqref{e.P_N_soft} and~\eqref{e.spherical_P_N}, with an arbitrary external field~$h$. For every $\sp\in\mcl Q_\infty^D$,
\begin{equation}
\label{e.hopf-dual-factorization}
    \hat\psi^*(\sp)=\sum_{\s\in\sS}\lambda_{\infty,\s}\,\psi_\s^*(\alpha_\s^\sp).
\end{equation}
Consequently, if $\hat\psi^*(\sp)<+\infty$, then
\begin{equation}
\label{e.hopf-finite-domain-alpha}
    \alpha_\s^\sp\in\mcl P([0,1]),
    \qquad \s\in\sS.
\end{equation}
\end{lemma}

\begin{proof}
By \eqref{e.decomp.psi}, for every $\sq'\in\mcl Q_\infty^D$,
\begin{equation*}
    \hat\psi(\sq')=\sum_{\s\in\sS}\lambda_{\infty,\s}\psi_\s(\cL_{\sq'_\s}).
\end{equation*}
Since $\sq'_\s$ and $\sp_\s$ are increasing, the pairing of the two scalar coordinates is the monotone-coupling pairing:
\begin{equation*}
    \int_0^1\sq'_\s(r)\sp_\s(r)\,\d r
    =\lambda_{\infty,\s}\,\mcl C(\alpha_\s^\sp,\cL_{\sq'_\s}).
\end{equation*}
Taking the supremum in \eqref{e.cs.psi_conjugate} independently over the scalar paths $\sq'_\s$ gives \eqref{e.hopf-dual-factorization}. The domain statement \eqref{e.hopf-finite-domain-alpha} follows from \eqref{e.scalar-dual-effective-domain} applied componentwise.
\end{proof}

For $\alpha=(\alpha_\s)_{\s\in\sS}$ with $\alpha_\s\in\mcl P([0,1])$, let
\begin{equation}
\label{e.hopf-p-alpha-def}
    \sp^\alpha_\s(r):=\lambda_{\infty,\s}\sq_{\alpha_\s}(r),
    \qquad r\in[0,1),\quad \s\in\sS,
\end{equation}
where $\sq_{\alpha_\s}$ is the scalar quantile path of $\alpha_\s$. We also set
\begin{equation}
\label{e.hopf-Xi-alpha-def}
    \Xi(\alpha):=\int_0^1\xi(\sp^\alpha(r))\,\d r.
\end{equation}
If $\mu=\cL_\sq$, then the functional in \eqref{e.Hopf} can be written as
\begin{equation}
\label{e.hopf-reduced-functional}
    \mcl H_t(\alpha):=
    \sum_{\s\in\sS}\lambda_{\infty,\s}\,\mcl C(\cL_{\sq_\s},\alpha_\s)
    +t\Xi(\alpha)
    -\sum_{\s\in\sS}\lambda_{\infty,\s}\psi_\s^*(\alpha_\s).
\end{equation}
Indeed, if $\alpha_\s=\alpha_\s^\sp$ for every $\s$, then $\sp=\sp^\alpha$ a.e., and \eqref{e.Hopf} equals \eqref{e.hopf-reduced-functional}.

\begin{lemma}[Monotone rearrangement]
\label{l.hopf-monotone-rearrangement}
Let $\alpha^0=(\alpha_\s^0)_{\s\in\sS}$ and $\alpha^1=(\alpha_\s^1)_{\s\in\sS}$ with $\alpha_\s^i\in\mcl P([0,1])$. For $\theta\in(0,1)$, we set
\begin{equation*}
    \alpha_\s^\theta:=(1-\theta)\alpha_\s^0+\theta\alpha_\s^1,
    \qquad \s\in\sS.
\end{equation*}
Then
\begin{equation}
\label{e.hopf-C-superaffine}
    \mcl C(\cL_{\sq_\s},\alpha_\s^\theta)
    \ge (1-\theta)\mcl C(\cL_{\sq_\s},\alpha_\s^0)
        +\theta\mcl C(\cL_{\sq_\s},\alpha_\s^1),
    \qquad \s\in\sS,
\end{equation}
and
\begin{equation}
\label{e.hopf-Xi-superaffine}
    \Xi(\alpha^\theta)
    \ge (1-\theta)\Xi(\alpha^0)+\theta\Xi(\alpha^1).
\end{equation}
\end{lemma}

\begin{proof}
The inequality \eqref{e.hopf-C-superaffine} follows from the coupling definition \eqref{e.scalar-dual-C-coupling}: if $\pi_i$ is the monotone coupling of $\cL_{\sq_\s}$ and $\alpha_\s^i$, then $(1-\theta)\pi_0+\theta\pi_1$ is a coupling of $\cL_{\sq_\s}$ and $\alpha_\s^\theta$.

For \eqref{e.hopf-Xi-superaffine}, by the nonnegative-coefficient expansion~\eqref{e.model-covariance-expansion}, it is enough to prove the inequality for one product $x_{s_1}\cdots x_{s_k}$. The law of $(\sq_{\alpha_\s^\theta}(U))_{\s\in\sS}$ is the comonotone coupling of the marginal laws $(\alpha_\s^\theta)_{\s\in\sS}$. By the Hardy--Littlewood rearrangement inequality, this coupling maximizes the integral of $x_{s_1}\cdots x_{s_k}$ among all couplings with these marginals. The mixture
\begin{equation*}
    (1-\theta)\cL_{(\sq_{\alpha_\s^0}(U))_{\s\in\sS}}
    +\theta\cL_{(\sq_{\alpha_\s^1}(U))_{\s\in\sS}}
\end{equation*}
has marginals $(\alpha_\s^\theta)_{\s\in\sS}$. Therefore the product integral under the comonotone coupling with marginals $(\alpha_\s^\theta)_{\s\in\sS}$ is at least the corresponding convex combination of the two product integrals. Summing over~\eqref{e.model-covariance-expansion} gives~\eqref{e.hopf-Xi-superaffine}.
\end{proof}

\begin{lemma}[Maximizers of~\eqref{e.Hopf} stay in the scalar interior]
\label{l.hopf-maximizer-interior}
Assume~\eqref{e.spherical_P_N} with $h=0$ or~\eqref{e.Ising}. Let $\sp$ be a maximizer of \eqref{e.Hopf}, and let $\alpha_\s^\sp$ be defined by \eqref{e.hopf-alpha-sp-def}. For every $\s\in\sS$, there exists $\ep_\s>0$ such that
\begin{equation}
\label{e.hopf-maximizer-interior}
    \alpha_\s^\sp\in\mcl P([0,1-\ep_\s]).
\end{equation}
\end{lemma}

\begin{proof}
By Lemma~\ref{l.hopf-dual-factorization}, every maximizer satisfies $\alpha_\s^\sp\in\mcl P([0,1])$ for every $\s\in\sS$.

For both cases, we define
\begin{equation}
\label{e.hopf-tilde-q-def}
    \widetilde\sq(r):=\sq(r)+t\nabla\xi(\sp(r)),
    \qquad r\in[0,1).
\end{equation}
By \eqref{e.model-covariance-expansion}, we have $\widetilde\sq\in\mcl Q_\infty^D$.

We claim that $\widetilde\sq$ is a subgradient of $\hat\psi^*$ at $\sp$. Let $\sp'\in\mcl Q_\infty^D$ satisfy $\hat\psi^*(\sp')<+\infty$, and let $\sp_\varepsilon=(1-\varepsilon)\sp+\varepsilon\sp'$ for $\varepsilon\in(0,1)$. The maximality of $\sp$, the convexity of $\hat\psi^*$, and differentiability of the smooth term give
\begin{align*}
    0&\ge \left\langle \sq,\sp_\varepsilon-\sp\right\rangle_{L^2}-\left(\hat\psi^*(\sp_\varepsilon)-\hat\psi^*(\sp)\right)+t\int_0^1\left(\xi(\sp_\varepsilon(r))-\xi(\sp(r))\right)\,\d r \\
    &\ge \varepsilon\left\langle \sq,\sp'-\sp\right\rangle_{L^2}-\varepsilon\left(\hat\psi^*(\sp')-\hat\psi^*(\sp)\right)+\varepsilon t\int_0^1\nabla\xi(\sp(r))\cdot(\sp'(r)-\sp(r))\,\d r+o(\varepsilon).
\end{align*}
Dividing by $\varepsilon$ and sending $\varepsilon\downarrow0$ yields
\begin{equation}
\label{e.hopf-subgradient-hatpsi-star}
    \hat\psi^*(\sp')\ge \hat\psi^*(\sp)+\left\langle \widetilde\sq,\sp'-\sp\right\rangle_{L^2},
    \qquad \sp'\in\mcl Q_\infty^D.
\end{equation}
The convexity of $\hat\psi$ follows from Lemma~\ref{l.convex_hat_psi_sph} and~\eqref{e.decomp.psi} for~\eqref{e.spherical_P_N}, and from~\cite[Corollary~2.3]{chen2026ising} for~\eqref{e.Ising}. Lemma~\ref{l.HL-Hopf-biconjugate} therefore gives
\begin{equation*}
    \hat\psi(\widetilde\sq)=\sup_{\sp'\in\mcl Q_\infty^D}\left\{\left\langle \widetilde\sq,\sp'\right\rangle_{L^2}-\hat\psi^*(\sp')\right\}.
\end{equation*}
The subgradient inequality \eqref{e.hopf-subgradient-hatpsi-star} says precisely that the supremum in this display is attained at $\sp$. Hence
\begin{equation}
\label{e.hopf-fenchel-equality}
    \hat\psi^*(\sp)=\left\langle \widetilde\sq,\sp\right\rangle_{L^2}-\hat\psi(\widetilde\sq).
\end{equation}
Let $\rho_\s:=\cL_{\widetilde\sq_\s}$. Combining \eqref{e.hopf-fenchel-equality} with \eqref{e.hopf-dual-factorization} gives, for every $\s\in\sS$,
\begin{equation}
\label{e.hopf-coordinate-exposed}
    \psi_\s^*(\alpha_\s^\sp)=\mcl C(\alpha_\s^\sp,\rho_\s)-\psi_\s(\rho_\s).
\end{equation}
Indeed, each coordinate contribution on the right-hand side of \eqref{e.hopf-fenchel-equality} is bounded above by the corresponding scalar dual in \eqref{e.hopf-dual-factorization}, and the sum of the gaps is zero. Since $\widetilde\sq\in\mcl Q_\infty^D$, each $\rho_\s$ is compactly supported. Applying Lemma~\ref{l.scalar-dual-compact-exposed-interior} with $\psi_\circ=\psi_\s$ proves~\eqref{e.hopf-maximizer-interior} in both cases.
\end{proof}

\begin{proof}[Proof of Theorem~\ref{t.unique_max_hopf}]
We first prove existence. By Lemma~\ref{l.hopf-dual-factorization}, the functional in~\eqref{e.Hopf} is finite only if $\alpha_\s^\sp\in\mcl P([0,1])$ for every $\s\in\sS$. The product $\prod_{\s\in\sS}\mcl P([0,1])$ is compact for weak convergence. On this compact set, the first term in \eqref{e.hopf-reduced-functional} is continuous by \eqref{e.scalar-dual-C-def}, the term $\Xi$ is continuous by the continuity of $\xi$ on compact subsets of $\R_+^D$, and the last term is upper semicontinuous: for each fixed $\mu\in\mcl P_1(\R_+)$, the map $\alpha_\s\mapsto\mcl C(\alpha_\s,\mu)$ is continuous on $\mcl P([0,1])$ by the quantile representation and dominated convergence. Thus each $\psi_\s^*$ is lower semicontinuous as a supremum of continuous functions. Hence $\mcl H_t$ attains its maximum. The corresponding path $\sp^\alpha$ in \eqref{e.hopf-p-alpha-def} is a maximizer of \eqref{e.Hopf}.

We now prove uniqueness. Let $\sp^0$ and $\sp^1$ be two maximizers of \eqref{e.Hopf}, and let
\begin{equation*}
    \alpha_\s^i:=\alpha_\s^{\sp^i},
    \qquad i\in\{0,1\},\quad \s\in\sS.
\end{equation*}
By Lemma~\ref{l.hopf-maximizer-interior}, there exists $\ep>0$ such that
\begin{equation*}
    \alpha_\s^0,\,\alpha_\s^1\in\mcl P([0,1-\ep])
    \qquad\text{for every }\s\in\sS.
\end{equation*}
For $\theta\in(0,1)$, we set $\alpha_\s^\theta=(1-\theta)\alpha_\s^0+\theta\alpha_\s^1$. Theorem~\ref{t.scalar-dual-strict-convexity}, applied with $\psi_\circ=\psi_\s$, gives, for every $\s\in\sS$,
\begin{equation}
\label{e.hopf-strict-scalar-gap}
    \psi_\s^*(\alpha_\s^\theta)
    \le(1-\theta)\psi_\s^*(\alpha_\s^0)+\theta\psi_\s^*(\alpha_\s^1),
\end{equation}
and the inequality is strict if $\alpha_\s^0\ne\alpha_\s^1$ (if $\alpha_\s^0=\alpha_\s^1$, then \eqref{e.hopf-strict-scalar-gap} is trivially an equality). Combining these inequalities with \eqref{e.hopf-C-superaffine} and \eqref{e.hopf-Xi-superaffine}, we obtain
\begin{equation}
\label{e.hopf-uniqueness-concavity-chain}
    \mcl H_t(\alpha^\theta)
    \ge (1-\theta)\mcl H_t(\alpha^0)+\theta\mcl H_t(\alpha^1),
\end{equation}
and the inequality is strict if $\alpha_\s^0\ne\alpha_\s^1$ for some $\s\in\sS$. Since $\sp^0$ and $\sp^1$ are maximizers of \eqref{e.Hopf}, and since $\mcl H_t(\alpha^\theta)$ is the value of the functional in \eqref{e.Hopf} at the path $\sp^{\alpha^\theta}$ defined in \eqref{e.hopf-p-alpha-def}, the inequality in \eqref{e.hopf-uniqueness-concavity-chain} cannot be strict. Therefore $\alpha_\s^0=\alpha_\s^1$ for every $\s\in\sS$.

By \eqref{e.hopf-alpha-sp-def}, each coordinate path $\sp_\s^i$ is the càdlàg quantile path of the image of $\alpha_\s^i$ under the dilation $x\mapsto\lambda_{\infty,\s}x$. Hence the equality of all scalar laws implies that $\sp^0=\sp^1$. This proves that \eqref{e.Hopf} has a unique maximizer.
\end{proof}

\begin{proof}[Proof of Corollary~\ref{c.unique_max_CS}]
By the proof of Lemma~\ref{l.spherical-field-absorption}, for every admissible pair $(\zeta,\Phi)$, the objective in~\eqref{e.C-S} at external field $h$ and path $\sq$ is equal to the objective in~\eqref{e.C-S} with $h=0$ at the translated path $\sq+h^{\odot 2}/2$, minus the constant $\frac12\lambda_\infty\cdot h^{\odot 2}$. Hence the two problems in~\eqref{e.C-S} have exactly the same maximizing admissible pairs.

Let $\bar\sp$ be the unique maximizer of the problem in~\eqref{e.Hopf} with $h=0$ at $\sq+h^{\odot 2}/2$, given by Theorem~\ref{t.unique_max_hopf}. Lemma~\ref{l.hopf-maximizer-interior} bounds $\bar\sp$ strictly below each species endpoint, so every pair inducing $\bar\sp$ satisfies~\eqref{e.cs.terminal_condition}. For $h=0$, the objective identity~\eqref{e.CS.Hopf.objective-match} for such pairs and Theorem~\ref{t.CS=Hopf} show that a pair $(\zeta,\Phi)$ maximizes~\eqref{e.C-S} if and only if its induced path $\sp_{\zeta,\Phi}$ is equal to $\bar\sp$ Lebesgue-a.e. Therefore, the same characterization holds for the original problem at external field $h$.

We now show that, for every $(\zeta,\Phi)\in\mcl A_{\lambda_\infty}$, the path $\sp_{\zeta,\Phi}$ is equal to $\bar\sp$ Lebesgue-a.e.\ if and only if~\eqref{e.CS-unique-path-statement} holds. We first assume that $\sp_{\zeta,\Phi}=\bar\sp$ Lebesgue-a.e. Since both paths belong to $\mcl Q^D$, they are right-continuous, and thus they are equal everywhere on $[0,1)$. By~\eqref{e.cs.lambda_admissibility}, the sum of the coordinates of $\sp_{\zeta,\Phi}$ is $Q_\zeta$, so $Q_\zeta=\bar a$ on $[0,1)$. Since $Q_\zeta$ is the quantile function of $\zeta$, we have $\cL_{Q_\zeta}=\zeta$, and thus $\zeta=\cL_{\bar a}$; the identity $\sp_{\zeta,\Phi}=\bar\sp$ then becomes the second part of~\eqref{e.CS-unique-path-statement}. Conversely, we assume that~\eqref{e.CS-unique-path-statement} holds. Since $\cL_{Q_\zeta}=\zeta=\cL_{\bar a}$ and the mapping $\sq\mapsto\cL_\sq$ is injective on $\mcl Q$, we have $Q_\zeta=\bar a$, and the second part of~\eqref{e.CS-unique-path-statement} then states that $\sp_{\zeta,\Phi}=\bar\sp$.

Since $\bar\sp\in\mcl Q^D(\lambda_\infty)$, Lemma~\ref{l.CS.Hopf.path-pair} gives a pair $(\zeta,\Phi)\in\mcl A_{\lambda_\infty}$ such that $\sp_{\zeta,\Phi}=\bar\sp$ Lebesgue-a.e., so pairs satisfying~\eqref{e.CS-unique-path-statement} exist. Finally, since $\bar a$ is right-continuous, every point in the range of $\bar a$ belongs to the support of $\cL_{\bar a}$, and thus this support is the closure of the range of $\bar a$. Since $\Phi$ is continuous, the second part of~\eqref{e.CS-unique-path-statement} therefore determines $\Phi$ on the support of $\zeta$. On the other hand, \eqref{e.CS-unique-path-statement} does not involve the values of $\Phi$ outside of this support: for example, if the linear extension of $\Phi$ to the complementary intervals in the proof of Lemma~\ref{l.CS.Hopf.path-pair} is replaced by any other extension for which $\Phi$ remains $\lambda_\infty$-admissible, then the resulting pair still satisfies~\eqref{e.CS-unique-path-statement}.
\end{proof}

\appendix
\section{Enriched free energy}\label{s.def.enriched}

We give a brief definition of the enriched free energy using finite-step paths and discrete Poisson--Dirichlet cascades; see \cite[Section~3]{chen2025free} and \cite[Section~2.1]{chen2026spherical} for closely related constructions.

We fix $K\in\N\cup\{0\}$, real numbers $m_0,\dots,m_{K+1}$ and vectors $\sq_{-1},\dots,\sq_K$ in $\R^D_+$ satisfying
\begin{equation}\label{e.enriched-step-partition}
    0=m_0<m_1<\cdots<m_K<m_{K+1}=1\qquad\text{and}\qquad 0=\sq_{-1}\le \sq_0\le\cdots\le\sq_K
\end{equation}
where inequalities are understood coordinatewise. We consider the finite-step path
\begin{equation}\label{e.enriched-step-path}
    \sq(r):=\sum_{k=0}^K \sq_k\,\mathbf 1_{[m_k,m_{k+1})}(r),
    \qquad r\in[0,1).
\end{equation}
Let
\begin{equation*}
    \mcl A_K:=\N^0\cup\N^1\cup\cdots\cup\N^K,
    \qquad \N^0:=\{\varnothing\},
\end{equation*}
be the infinite-ary tree of depth $K$. For a leaf $\alpha=(n_1,\ldots,n_K)\in\N^K$, we write $\alpha|_k:=(n_1,\ldots,n_k)$ for its ancestor at depth $k$, and for $\alpha,\alpha'\in\N^K$, we set
\begin{equation*}
    \alpha\wedge\alpha':=\max\{k\in\{0,\ldots,K\}:\alpha|_k=\alpha'|_k\}.
\end{equation*}
Let $(v_\alpha)_{\alpha\in\N^K}$ be the discrete Poisson--Dirichlet cascade with parameters $(m_k)_{1\le k\le K}$. We refer to \cite[Section~3]{chen2025free} for its construction. In particular, if $\alpha,\alpha'$ are sampled independently from $(v_\alpha)$ and the cascade randomness is averaged out, then
\begin{equation}\label{e.enriched-cascade-overlap}
    \P(\alpha\wedge\alpha'=k)=m_{k+1}-m_k,
    \qquad k\in\{0,\ldots,K\}.
\end{equation}

For every $\s\in\sS$, $n\in I_{N,\s}$, and $\beta\in\mcl A_K$, let $z_{\beta,n}^{\s}$ be independent standard Gaussian random variables, independent also of $H_N$ and of the cascade. For $\alpha\in\N^K$, we define
\begin{equation}\label{e.enriched-discrete-field-coordinate}
    w_n^{\sq_\s}(\alpha)
    :=\sum_{k=0}^K
    \bigl(\sq_{k,\s}-\sq_{k-1,\s}\bigr)^{1/2}
    z_{\alpha|_k,n}^{\s}\qquad\text{and}\qquad W_N^{\sq}(\sigma,\alpha)
    :=\sum_{\s\in\sS}\sum_{n\in I_{N,\s}}w_n^{\sq_\s}(\alpha)\sigma_n.
\end{equation}
The covariance of the latter is given by
\begin{equation}\label{e.enriched-discrete-field-covariance}
    \E\left[W_N^{\sq}(\sigma,\alpha)W_N^{\sq}(\sigma',\alpha')\right]
    =N\sq_{\alpha\wedge\alpha'}\cdot R_N(\sigma,\sigma').
\end{equation}
For $t\ge0$, we set
\begin{align}\label{e.H^t,q_N=}
H_N^{t,\sq}(\sigma,\alpha)
:= {}& \sqrt{2t}\,H_N(\sigma)-tN\xi(R_N(\sigma,\sigma))
+\sqrt2\,W_N^{\sq}(\sigma,\alpha)-N\sq_K\cdot R_N(\sigma,\sigma)
+\sum_{\s\in\sS}h_\s\sum_{n\in I_{N,\s}}\sigma_n.
\end{align}
The enriched free energy associated with the finite-step path \eqref{e.enriched-step-path} is
\begin{equation}\label{e.F_N(t,q)=}
    \bar F_N(t,\sq)
    :=-\frac1N\E\log\int
    \sum_{\alpha\in\N^K}v_\alpha
    \exp\bigl(H_N^{t,\sq}(\sigma,\alpha)\bigr)\,\d P_N(\sigma).
\end{equation}
The expectation in \eqref{e.F_N(t,q)=} averages over the disorder, the Gaussian marks, and the cascade. Notice that \eqref{e.F_N(t,q)=} reduces to \eqref{e.def.FN.delta0} when $\sq=0$.

Recall from below~\eqref{e.decomp.psi} that $\hat\psi_d : \mcl Q_1 \to \R$ is the cascade transform of $\left( \bigotimes_{n \in I_{N,\s}} \spindist_d\right)_{N \geq 1}$ in~\eqref{e.P_N_soft}.
Hence, in~\eqref{e.P_N_soft}, if $\sq_d$ is the scalar finite-step path in~\eqref{e.enriched-step-path}, we have
\begin{equation}\label{e.soft-discrete-cascade}
\psi_d(\cL_{\sq_d})=\hat\psi_d(\sq_d)
=-\E\log\sum_{\alpha\in\N^K}v_\alpha
\int\exp\left(\sqrt2\,w^{\sq_d}(\alpha)\sigma-\sq_{K,d}\sigma^2+h_d\sigma\right)\d\spindist_d(\sigma),
\end{equation}
where $w^{\sq_d} = w^{\sq_d}_1$ from~\eqref{e.enriched-discrete-field-coordinate}.

For finite-step paths, the Lipschitz estimate
\begin{equation}\label{e.enriched-L1-Lipschitz}
    \left|\bar F_N(t,\sq)-\bar F_N(t,\sq')\right|
    \le \|\sq-\sq'\|_{L^1}
\end{equation}
holds in the setting of~\eqref{e.P_N_soft} by \cite[Proposition~3.1]{chen2025free} and in the setting of~\eqref{e.spherical_P_N} by \cite[Proposition~2.1]{chen2026spherical}. Since finite-step paths are dense in $\mcl Q_1^D$ for the $L^1$ norm, \eqref{e.F_N(t,q)=} extends uniquely and continuously to every $\sq\in\mcl Q_1^D$.

\section{\texorpdfstring{Optimizers at nonzero external field}{Optimizers at nonzero external field}}\label{s.hopf-field}

We consider~\eqref{e.spherical_P_N}. For fixed $t>0$ and $\sq\in\mcl Q_\infty^D$, we denote the objective in~\eqref{e.Hopf} by $\mcl J_h(\sp)$.

\begin{example}[Non-uniqueness]\label{ex.hopf-field}
We take $D=2$, $\lambda_\infty=(1/2,1/2)$, $h=(1,0)$, $\sq=0$, $t=1$, and $\xi(x_1,x_2)=x_1^2x_2^2$. Despite the interaction between the species, every constant path
\begin{align*}
    \sp^{\,c}(r)=\left(\tfrac c2,0\right),
    \qquad 0\le c\le\tfrac{3-\sqrt5}{2},
\end{align*}
maximizes~\eqref{e.Hopf}. To verify this, we write $G_j:=\hat\psi_{\mathrm{sph},j}^*$ for $j\in\{0,1\}$. For a scalar path $0\le\mathsf u<1$ bounded away from $1$, we set $F(x):=\cL_{\mathsf u}([0,x])$ and $\Delta(x):=\int_x^1 F(y)\,\d y$. Lemma~\ref{l.CS.Hopf.psi*}, $\Delta(x)\le1-x$, and Fubini give
\begin{align*}
    G_0(\mathsf u)
    =\frac12\int_0^1\left(\frac1{\Delta(x)}-\frac1{1-x}\right)\,\d x\ge\frac12\int_0^1\frac{x(1-F(x))}{1-x}\,\d x
    \ge\frac14\|\mathsf u\|_{L^2}^2.
\end{align*}
For $0\le\mathsf u\le1$, the definition of the conjugate gives $G_0(\mathsf u\wedge(1-\eps))\uparrow G_0(\mathsf u)$ as $\eps\downarrow0$, so the bound extends by monotone convergence. Also $G_1(\mathsf u)\ge-\hat\psi_{\mathrm{sph},1}(0)$, with equality for constant $\mathsf u=c\in[0,(3-\sqrt5)/2]$: convexity, the differentiability of $\hat\psi_{\mathrm{sph},1}$ along straight lines given by~\cite[Proposition~2.8]{chen2026spherical} (used as in the proof of Lemma~\ref{l.CS.Hopf.psi*}), and~\eqref{e.chi-prime} at $\delta_0$ give the supporting slope $(3-\sqrt5)/2$. The scalar $L^1$-Lipschitz estimate~\eqref{e.scalar-W1-Lipschitz}, tested on large multiples of terminal-interval indicators in the conjugate, restricts finite competitors to $0\le\sp_\s\le1/2$. Consequently,
\begin{align*}
    \mcl J_{(1,0)}(\sp)
    =\int_0^1\sp_1(r)^2\sp_2(r)^2\,\d r
      -\frac12G_1(2\sp_1)-\frac12G_0(2\sp_2)\le\frac12\hat\psi_{\mathrm{sph},1}(0)-\frac14\|\sp_2\|_{L^2}^2.
\end{align*}
Every $\sp^{\,c}$ above attains this upper bound, proving the claim.
\end{example}

\begin{proposition}\label{p.hopf-field}
Suppose either that
\textup{(i)} $\xi(x)<\xi(y)$ whenever $x,y\in\prod_{\s\in\sS}[0,\lambda_{\infty,\s}]$, $x\le y$, and $x\ne y$; or that
\textup{(ii)} $h_\s\ne0$ for every $\s\in\sS$ and $\xi$ depends on every coordinate.
Then~\eqref{e.Hopf} has a unique maximizer, equal to the maximizer of the translated problem with $h=0$ in~\eqref{e.hopf-field-translation-remark}. 

In particular, \textup{(i)} holds if $D=1$ and $\xi$ is nonconstant, or if~\eqref{e.model-covariance-expansion} contains a positive pure-species term $c_\s x_\s^{k_\s}$, with $c_\s>0$ and $k_\s\ge1$, for every $\s\in\sS$.
\end{proposition}

\begin{proof}
Taking $\mathsf r=\sp$ in~\eqref{e.field-conj} gives
\begin{align*}
    \hat\psi_h^*(\sp)
    \le \hat\psi_0^*(\sp)
    -\left\langle\tfrac{h^{\odot 2}}{2},\sp\right\rangle_{L^2}
    +\tfrac12\lambda_\infty\cdot h^{\odot 2}.
\end{align*}
Thus, for every $\sp\in\mcl Q_\infty^D$, the objective $\mcl J_h(\sp)$ is at least the value at $\sp$ of the objective of the translated problem on the right side of~\eqref{e.hopf-field-translation-remark}. Since their suprema agree by~\eqref{e.hopf-field-translation-remark}, the translated maximizer also maximizes $\mcl J_h$, proving existence.

Let $\sp$ be any maximizer, let $\mathsf u:=\sq+t\nabla\xi(\sp)\in\mcl Q_\infty^D$, and let $\mathsf v:=\partial_\sq\hat\psi_h(\mathsf u)$. By~\eqref{e.chi-prime} and~\cite[Corollary~2.10]{chen2026spherical}, $\mathsf v_\s=\lambda_{\infty,\s}\chi_{\cL_{\mathsf u_\s}}'(\mathsf u_\s)$, with the derivative taken at field $h_\s$. Convexity of $\hat\psi_h^*$ and maximality of $\sp$ give~\eqref{e.hopf-subgradient-hatpsi-star} with $\mathsf u$ in place of $\widetilde\sq$. Lemma~\ref{l.HL-Hopf-biconjugate}, applicable for every $h$ by Lemma~\ref{l.convex_hat_psi_sph}, therefore gives
\begin{align*}
    \hat\psi_h^*(\sp)=\la\mathsf u,\sp\ra_{L^2}-\hat\psi_h(\mathsf u).
\end{align*}
We now compare $\sp$ and $\mathsf v$. For fixed $\s$, let $\nu_\s:=\cL_{\sp_\s/\lambda_{\infty,\s}}$ and $\rho_\s:=\cL_{\mathsf u_\s}$. Factorization of the conjugate shows that $\rho_\s$ attains the scalar dual at $\nu_\s$. Scalar concavity and the tangent inequality from Lemmas~\ref{l.scalar-concavity} and~\ref{l.scalar-derivative} imply, for every $\eta\in\mcl P_\infty(\R_+)$,
\begin{align*}
    \mcl C(\nu_\s,\eta)-\int\chi_{\rho_\s}\,\d\eta
    \le\mcl C(\nu_\s,\rho_\s)-\int\chi_{\rho_\s}\,\d\rho_\s.
\end{align*}
Let $R>\|\mathsf u_\s\|_{L^\infty}$. Maximizing $xz-\chi_{\rho_\s}(z)$ over $z\in[0,R]$ and using the monotone coupling, as in the proof of~\eqref{e.scalar-dual-constrained-graph-relation}, shows that $z=\mathsf u_\s(r)$ attains this maximum at $x=\sp_\s(r)/\lambda_{\infty,\s}$ for a.e.\ $r$. Its interior and one-sided optimality conditions give
\begin{align*}
    0\le\sp\le\mathsf v\le\lambda_\infty,
    \qquad
    \mathsf u_\s(\mathsf v_\s-\sp_\s)=0\quad\text{a.e.,}\quad\forall\s\in\sS.
\end{align*}
Since $\mathsf v$ also satisfies Fenchel equality at $\mathsf u$, the two conjugate values agree. Therefore
\begin{align*}
    \mcl J_h(\mathsf v)-\mcl J_h(\sp)
    =\langle\sq,\mathsf v-\sp\rangle_{L^2}
      +t\int_0^1\bigl(\xi(\mathsf v(r))-\xi(\sp(r))\bigr)\,\d r.
\end{align*}
Under \textup{(i)}, this is positive unless $\sp=\mathsf v$ a.e. Under \textup{(ii)}, every coordinate of $\mathsf v$ is positive by~\eqref{e.chi-prime}; the nonnegative-coefficient expansion then gives the same conclusion. Maximality forces $\sp=\mathsf v$. The translation of $\hat\psi_h$ now gives
$\sp=\partial_\sq\hat\psi_0(\mathsf u+\tfrac{h^{\odot 2}}{2})$.
The two Fenchel equalities thus identify $\mcl J_h(\sp)$ with the objective at $\sp$ on the right side of~\eqref{e.hopf-field-translation-remark}. Hence $\sp$ maximizes the translated problem, and Theorem~\ref{t.unique_max_hopf} proves uniqueness.
\end{proof}

\small
\bibliographystyle{plain}
\bibliography{ref}
\end{document}